\pdfoutput=1
\documentclass[mnsc,nonblindrev,copyedit]{informs3a}

\usepackage[utf8]{inputenc}
\usepackage[letterpaper,margin=1in]{geometry}
\let\OriginalManuscriptNormalSize\normalsizeXIyesCE
\renewcommand\normalsizeXIyesCE{\OriginalManuscriptNormalSize\fontsize{11}{19.71}\selectfont\abovedisplayskip=5pt plus 2pt minus 1pt\belowdisplayskip=5pt plus 2pt minus 1pt\abovedisplayshortskip=2pt plus 1pt minus 1pt\belowdisplayshortskip=4pt plus 1pt minus 1pt}
\let\OriginalManuscriptSmallSize\smallXyesCE
\renewcommand\smallXyesCE{\OriginalManuscriptSmallSize\fontsize{10}{15}\selectfont}
\let\OriginalManuscriptFootnoteSize\footnotesizeIXyesCE
\renewcommand\footnotesizeIXyesCE{\OriginalManuscriptFootnoteSize\fontsize{9}{13.5}\selectfont}
\renewcommand\ABSfont{\fontsize{9}{18.75}\selectfont}
\AtBeginDocument{\newgeometry{margin=1in,hoffset=0pt,voffset=0pt}\normalsize\raggedbottom\predisplaypenalty=10000}

\usepackage{amsmath,amssymb,mathtools,booktabs,array}
\usepackage[dvipsnames]{xcolor}
\usepackage{tikz,pgfplots,needspace}
\DeclareMathSizes{8.5}{8.5}{5.95}{5}
\pgfplotsset{compat=1.13}
\usepackage{natbib}
\definecolor{DarkBlue}{rgb}{0,0.08,0.45}
\usepackage[backref=false,bookmarks,breaklinks=true,colorlinks=true,hypertexnames=false,plainpages=false,citecolor=DarkBlue,urlcolor=DarkBlue,filecolor=DarkBlue,linkcolor=DarkBlue,pdftitle={A 1.543 Guarantee for Base-Stock Policies in Perishable Inventory Systems},pdfauthor={},pdfkeywords={perishable inventory, base-stock policies, approximation guarantees, lost sales}]{hyperref}
\urldef{\provemeurl}\url{https://prove2.me/missions/A_%241.543%24_Guarantee_for_Base-Stock_Policies_in_Perishable_Inventory_Systems}
\bibpunct[, ]{(}{)}{,}{a}{}{,}
\def\bibfont{\normalsize}

\setlength{\floatsep}{12pt}
\setlength{\textfloatsep}{10pt}
\setlength{\intextsep}{10pt}
\usepackage{etoolbox}
\makeatletter
\patchcmd{\@addtocurcol}{\vskip\intextsep\ifnum}{\vskip\intextsep\vskip-7.3pt\ifnum}{}{}
\makeatother
\TheoremsNumberedThrough
\EquationsNumberedThrough
\MANUSCRIPTNO{}
\renewcommand{\Halmos}{\unskip\nobreak\mbox{\quad$\square$}}

\newcommand{\E}{\mathbb E}
\newcommand{\Prb}{\mathbb P}

\newcommand{\xfix}{x_\star}
\newcommand{\Rfix}{\gamma_\star}
\allowdisplaybreaks

\begin{document}
\RUNAUTHOR{Hu}\RUNTITLE{A 1.543 Guarantee for Base-Stock Policies}
\TITLE{\Large A 1.543 Guarantee for Base-Stock Policies\\in Perishable Inventory Systems}
\ARTICLEAUTHORS{\AUTHOR{Ming Hu$^{*}$} \AFF{Rotman School of Management, University of Toronto, Toronto, Ontario M5S 3E6, Canada\\\EMAIL{ming.hu@rotman.utoronto.ca}}}

\ABSTRACT{\looseness=-1 A retailer selling a perishable product can restock each period to the same level, called a base stock, without checking the ages of the units on hand. Earlier work proves a factor of 2 for balancing policies, which use these ages and allow time-varying demand. For i.i.d.\ demand, we show that the best base stock already costs at most 1.543 times the unrestricted optimum, i.e., the lowest long-run average cost of any policy, including those that use the age of every unit. The bound holds with immediate replenishment, lost sales or backlogging, and the oldest units sold first, for any finite shelf life, any nonnegative demand with finite mean, positive holding and shortage costs, and nonnegative expiry cost. Every policy incurs at least the one-period newsvendor cost, the minimum expected holding and shortage cost in one period. Unrestricted ordering can save at most $35.16\%$ of the best base stock's cost above this benchmark. With costs fixed, the worst-case relative extra cost of the best base stock vanishes exponentially as the shelf life grows, and a target computed from demand distributions matches its leading term. When the retailer uses ages to choose among preset levels, we bound the cost of rounding an adaptive stock choice to one of those levels. Doubling a menu of two or more levels at least halves this rounding bound. With a three-period shelf life, it falls from about $25\%$ of the optimal cost above the newsvendor benchmark with four levels to $11\%$ with eight. For 1,000 grocery series from the Chinese retailer Dingdong with a three-day shelf life and unit holding, shortage, and expiry costs of 1, 8, and 3, the best fixed target costs only $0.014\%$ more than unrestricted ordering on average when demand is fitted on an integer grid. A fixed target attains the unrestricted optimum for 935 of these 1,000 series.}
\begingroup
\renewcommand{\thefootnote}{\fnsymbol{footnote}}%
\footnotetext[1]{The author used AI tools (such as ChatGPT, Claude, and Refine.ink) to assist with derivations, numerical verification, and editing. The author developed and verified the substantive research questions, theoretical framework, analysis, and results. The author takes sole responsibility for the paper's content. Every \mbox{theorem}, proposition and lemma in this paper is verified in the Lean~4 proof assistant, with statements and proofs on Prove2Me at \provemeurl. Their formal statements, including the definitions of the model and of the policies,~match those of the paper, and these proofs rely only on Lean's three standard axioms.}%
\endgroup
% Operations Research submission fields, omitted in the owmr_25 format:

% \SUBJECTCLASS{Inventory/production: ordering policies for perishable stock.}
% \AREAOFREVIEW{Operations \& Supply Chains.}

% Slightly tighter first-page spacing, so the abstract and the first paragraph fit on page 1.
\def\HOOKtop{\vspace*{-36pt}}
\def\HOOKb{\vspace*{-6.5pt}}
\ARTICLERULE{%
  \begin{Center}
  \vspace*{6pt}
  \VRHDW{1pt}{0pt}{\textwidth}
  \vspace*{4pt}
  \HOOKc
  \end{Center}}
\maketitle
\setlength{\abovedisplayskip}{5pt plus 2pt minus 1pt}
\setlength{\belowdisplayskip}{5pt plus 2pt minus 1pt}
\setlength{\abovedisplayshortskip}{2pt plus 1pt minus 1pt}
\setlength{\belowdisplayshortskip}{4pt plus 1pt minus 1pt}
\vspace{-2.6em}

\section{Introduction}\label{sec:introduction}

Two grocery stores open with the same number of units on the shelf. In one, the units will keep for several more days. In the other, they expire tonight. A retailer that tallies its units by expiration date may place different orders at the two stores. In contrast, a fixed base-stock policy is simple: each store sells its oldest units first, and the retailer counts only the units on hand and orders up to the same target at both stores. How much can this simpler decision cost?

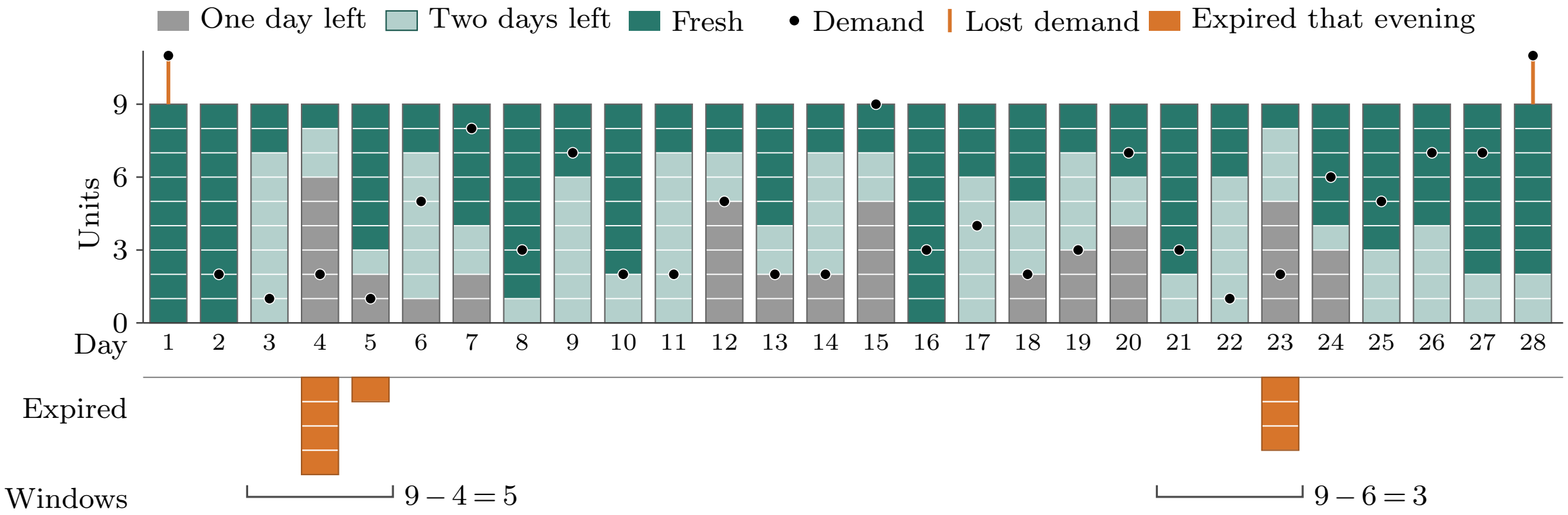
\begin{figure}[htbp]
\SingleSpaced
\centering
\begin{tikzpicture}[x=1cm,y=1cm,font=\fontsize{8.5}{10}\selectfont,inner sep=1.4pt]
\definecolor{shelfTeal}{rgb}{.1567,.4717,.4234}
\definecolor{shelfOrange}{rgb}{.8436,.4582,.1704}
% Morning shelf by remaining life. Each tuple gives day, units with one day
% left, units with two days left, and demand. The rest of the nine units are fresh.
\foreach \k/\a/\b/\d in {1/0/0/11,2/0/0/2,3/0/7/1,4/6/2/2,5/2/1/1,6/1/6/5,7/2/2/8,8/0/1/3,9/0/6/7,10/0/2/2,11/0/7/2,12/5/2/5,13/2/2/2,14/2/5/2,15/5/2/9,16/0/0/3,17/0/6/4,18/2/3/2,19/3/4/3,20/4/2/7,21/0/2/3,22/0/6/1,23/5/3/2,24/3/1/6,25/0/3/5,26/0/4/7,27/0/2/7,28/0/2/11}{
  \pgfmathsetmacro{\x}{(\k-.5)*0.52}
  \fill[shelfTeal] (\x-0.19,0) rectangle (\x+0.19,2.25);
  \fill[black!40] (\x-0.19,0) rectangle (\x+0.19,\a*0.25);
  \fill[shelfTeal!35] (\x-0.19,\a*0.25) rectangle (\x+0.19,{(\a+\b)*0.25});
  \foreach \j in {1,...,8}{
    \draw[white,line width=.35pt] (\x-0.19,\j*0.25)--(\x+0.19,\j*0.25);}
  \draw[black!60,line width=.4pt] (\x-0.19,0) rectangle (\x+0.19,2.25);
  \ifnum\d>9 \draw[shelfOrange,line width=1.1pt] (\x,2.25)--(\x,\d*0.25);\fi
  \filldraw[black,draw=white,line width=.3pt] (\x,\d*0.25) circle[radius=1.55pt];
  \node[anchor=north,font=\fontsize{7}{8}\selectfont] at (\x,-.06) {\k};
}
\draw[black!75,line width=.45pt] (0,0)--(14.61,0);
\draw[black!75,line width=.45pt] (0,0)--(0,2.80);
\foreach \y in {0,3,6,9}{
  \draw[black!75,line width=.45pt] (0,\y*0.25)--(-.07,\y*0.25);
  \node[anchor=east] at (-.1,\y*0.25) {\y};
}
\node[anchor=east] at (-.1,-.24) {Day};
\node[rotate=90] at (-.56,1.12) {Units};
% Units that expire at the end of each day, stacked downward.
\draw[black!45,line width=.4pt] (0,-.56)--(14.61,-.56);
\node[anchor=east] at (-.1,-.9) {Expired};
\foreach \k/\e in {4/4,5/1,23/3}{
  \pgfmathsetmacro{\x}{(\k-.5)*0.52}
  \fill[shelfOrange] (\x-0.19,-.56) rectangle (\x+0.19,-.56-\e*0.25);
  \foreach \j in {1,...,\e}{
    \draw[white,line width=.4pt] (\x-0.19,-.56-\j*0.25)--(\x+0.19,-.56-\j*0.25);}
  \draw[shelfOrange!75!black,line width=.4pt] (\x-0.19,-.56) rectangle (\x+0.19,-.56-\e*0.25);
}
% Disjoint lifetime windows whose surpluses equal total expiry.
\node[anchor=east] at (-.1,-1.8) {Windows};
\draw[black!70,line width=.6pt] (1.070,-1.67)--(1.070,-1.79)--(2.570,-1.79)--(2.570,-1.67);
\node[anchor=west] at (2.630,-1.79) {$9-4=5$};
\draw[black!70,line width=.6pt] (10.430,-1.67)--(10.430,-1.79)--(11.930,-1.79)--(11.930,-1.67);
\node[anchor=west] at (11.990,-1.79) {$9-6=3$};
% Legend.
\begin{scope}[shift={(.15,3.11)}]
  \fill[black!40] (0,-.1) rectangle (.32,.1);
  \node[anchor=west] at (.38,0) {One day left};
  \fill[shelfTeal!35] (2.35,-.1) rectangle (2.67,.1);
  \draw[shelfTeal!75!black,line width=.4pt] (2.35,-.1) rectangle (2.67,.1);
  \node[anchor=west] at (2.73,0) {Two days left};
  \fill[shelfTeal] (4.85,-.1) rectangle (5.17,.1);
  \node[anchor=west] at (5.23,0) {Fresh};
  \filldraw[black,draw=white,line width=.3pt] (6.55,0) circle[radius=1.55pt];
  \node[anchor=west] at (6.68,0) {Demand};
  \draw[shelfOrange,line width=1.1pt] (8.15,-.12)--(8.15,.12);
  \node[anchor=west] at (8.25,0) {Lost demand};
  \fill[shelfOrange] (10.2,-.1) rectangle (10.52,.1);
  \node[anchor=west] at (10.58,0) {Expired that evening};
\end{scope}
\end{tikzpicture}
\caption{Shelf ages under a fixed base stock on four weeks of grocery demand.}
\label{fig:grocery-shelf}
\vspace{4pt}
\begin{minipage}{.98\linewidth}
\SingleSpaced\footnotesize\emph{Notes.} Store 213 and product 404 in the 1,000 series of Section~\ref{sec:scaled-retail}, May 27 to June 23, 2024. One unit is one fifth of the item's average daily demand in the fitting period. A sellout empties the shelf before day 1. Each morning, the retailer restocks to nine units, the best fixed target under this item's fitted distribution, with a three-day shelf life and $(h,p,w)=(1,8,3)$. Each bracket gives a window's surplus, nine minus its demand, which must expire.
\end{minipage}
\end{figure}

The two stores can be the same store a few days apart. Figure~\ref{fig:grocery-shelf} follows four weeks of estimated demand for one grocery item when the retailer restocks to nine units each morning. On day 2, all nine units are fresh, as in the first store. On day 4, six of the nine are in their last selling day, much as in the second store, and four of them expire that evening. The retailer orders nine units on day 2 and one on day 4, but its order-up-to level, the base stock, is nine on both mornings.

% Page 2 runs slightly long, so the pages after it keep their breaks.
\enlargethispage{1.5\baselineskip}

We study a single perishable item with immediate replenishment, lost sales, and the oldest units sold first. The results also hold when unmet demand is backlogged, because with immediate replenishment the next order fills the backlog and leaves only fresh units, as under lost sales. We compare the best fixed base stock with the unrestricted optimum, i.e., the lowest long-run average cost of any policy, including policies that use the age of every unit on hand. The best base stock costs at most 1.543 times the unrestricted optimum for every finite shelf life, all nonnegative i.i.d.\ demands with finite mean, all positive holding and shortage costs, and all nonnegative expiry costs. Our bound is stronger than this ratio: every policy incurs at least the one-period newsvendor cost, the smallest expected holding and lost-sales cost of a single period when expiry is ignored. Allowing the retailer to vary its target, even using the full inventory age profile, saves at most $35.16\%$ of the best base stock's cost above this benchmark. Hence, as the benchmark is nonnegative, the best base stock costs at most $1/(1-0.3516)<1.543$ times the optimum. The guarantee is much tighter when the newsvendor cost makes up most of the optimal cost. If it is $90\%$ of the optimum, the best base stock costs at most $5.43\%$ more than the optimum, while the ratio bound gives $54.3\%$.

How quickly does this extra cost fall as shelf life grows? Fix the holding, shortage, and expiry costs $h,p,w>0$. For a shelf life of $m$ periods, the largest relative extra cost of the best base stock over all demand distributions is asymptotic to
\[
 \frac{w}{mh}\left(\frac{p}{p+h}\right)^m .
\]
Ordering up to an adjusted target every period attains the same leading term. The adjusted target lowers the newsvendor target, the stock level that attains the one-period newsvendor cost, to account for units that may expire, and the retailer computes it before operations from the distributions of demand over one day and over one shelf life, without simulating inventory.

% Page 3 runs one line long, so the pages after it keep their breaks.
\enlargethispage{\baselineskip}%
Computing the cost of a base stock from the long-run distribution of inventory ages becomes harder as the shelf life grows. We give an explicit procedure that avoids this calculation. It uses two quantiles of the known demand distribution and independent simulated demands. A sufficiently large demand empties the shelf at every base stock under consideration, so the simulated demands split into independent cycles. We run each cycle backward and use the change in cost on the original first day to estimate the effect of a small increase in the base stock. We then adjust the base stock using this estimate. The resulting base stock keeps the 1.543 guarantee in expectation over the simulated demands. For fixed holding, shortage, and expiry costs, the expected number of simulated demands stays bounded as the shelf life grows. During operations, the retailer needs only the total inventory on hand, not a count of the units of each age. Selling the oldest units first requires no such count either: the store separates deliveries by pallet or color label and shelves a newer delivery only when the older one is gone, so customers cannot pick fresher units.

A retailer already counts the units on hand to calculate its order. When can it save more by using that count to choose between two targets? With a bounded demand density, a shelf life of at least two periods, and a positive expiry cost, the answer depends on whether daily demand can fall below the newsvendor target divided by the shelf life. If it can, two targets and a single cutoff on the count strictly improve on the best fixed target. Otherwise, a second target cannot lower the cost. We then study how closely a retailer can approach the unrestricted optimum when it observes inventory ages and can choose among several base-stock levels. For two or more levels, doubling their number at least halves our bound on the extra cost of rounding an adaptive stock choice to a preset level. Four levels keep the cost within a factor $4/3$ of the optimum when the shelf life is three periods, and nine levels do so when it is ninety periods. The retailer sets the levels in advance and tracks, from realized demand, a nearly optimal reference policy, whose orders can depend on the age of every unit, to choose among them each day, although this policy can be costly to compute.

The cost factors for a single fixed target and for several levels selected using ages hold for every demand distribution and all costs in our model. The number of levels sufficient for a given factor depends only on the shelf life. For a particular item, the retailer may not need to track ages at all, despite costly expiry. We show that ordering up to the newsvendor target every period is exactly optimal, even among policies that track the age of every unit, if and only if the shortage cost saved by its last unit, net of holding cost, is at least the expiry cost times the fraction of days on which some units expire under this policy. Units expire only when demand during their shelf life falls below the target, so this fraction is at most the probability that demand over a shelf life is below the target. Hence, the target is optimal whenever the net saving of its last unit is at least the expiry cost times this probability. This condition needs only the daily demand distribution, so the retailer can check it before operations, but the target can be optimal even when this condition fails.

% Page 4 runs one line long, so the pages after it keep their breaks.
\enlargethispage{\baselineskip}%
We compare these policies on demand fitted to sales at Dingdong, a Chinese grocery retailer. With a three-day shelf life at the benchmark costs, the best fixed target costs only $0.014\%$ more than unrestricted ordering on average across 1,000 store-product series on an integer grid. The fixed target is exactly optimal for 935 of these series, but for only 50 once we instead fit a density to the same data. Across the 12,000 problems formed by these series, three shelf lives, and four expiry costs, the newsvendor target costs $4.464\%$ more than unrestricted ordering on average, the adjusted target costs $0.171\%$ more, and the best fixed target costs $0.070\%$ more. At a three-day shelf life and the largest expiry cost, two, three, and four levels chosen using the ages of the units on hand numerically attain the unrestricted optimum for 894, 987, and 999 of 1,000 series, respectively. We then run these policies on the next 27 days, which are held out from the fit, taking recorded sales as demand except in hours when the item is out of stock, where we estimate demand. Although more levels lower expected cost under the fitted distribution, on those days even the policy attaining the unrestricted optimum can cost more on average than the best fixed target.

Our guarantees rest on one identity for expired units. We call the periods in which a newly ordered unit can be sold its lifetime window. Stock available in a period must sell or expire within the lifetime window that starts then, so at least the stock minus the demand in that window, which we call the window's surplus, must expire. Disjoint windows never count the same expired unit twice, so their total surplus is a lower bound on the total expiry. We show that, if the store starts empty and the oldest units sell first, the largest total surplus over disjoint windows equals the total expiry. In Figure~\ref{fig:grocery-shelf}, the windows from day 3 to day 5 and from day 21 to day 23 have surpluses of five and three, matching the eight units that expire in total: five on days 4 and 5 and three on day 23. This identity lets us compare expiry under different policies on the same demands, without tracking the ages of individual units. A key technical contribution is to view the system in reverse. For a fixed target, reversing the order of the demands preserves every window's surplus and hence the total expiry. We therefore imagine a second store, the reversed store, that orders up to the same target and faces these demands in reverse order. Unlike expiry in the original retailer's store, the reversed store's expiry, when it faces a given day's demand, depends only on that day's and later demands, so this expiry is independent of the retailer's stock, which depends only on the past. This independence lets us compare the fixed target with a policy that uses the entire age profile.

\section{Literature Review}\label{sec:literature}

% Page 5 runs one line long, so the pages after it keep their breaks.
\enlargethispage{\baselineskip}%
Policies for perishable inventory range from optimal ones that track the age of every unit to simple rules, such as base stocks, that ignore ages. We review both, together with worst-case guarantees.

\indent\textbf{Age-dependent optimal policies.} \citet{fries1975} and \citet{nahmias1975} formulate optimal replenishment in terms of the remaining lives of the units on hand. The number of ages the retailer must track grows with shelf life, which makes the optimal policy hard to compute. \citet{chen2026agentic} use large language models to search over simple symbolic rules. With a positive lead time, their five-parameter rule adjusts orders for stock about to expire and for orders arriving late in the pipeline, and it performs best among 15 benchmarks in their simulations for eight of nine lead-time and shelf-life configurations, although no guarantee is proved for it.

\indent\textbf{Base-stock policies.} \citet{chazan1977} show that expected expiry is convex in the base-stock level. \citet{zhang2018} extend this convexity to the total cost and develop learning algorithms under censored demand. \citet{cooper2001} gives sample-path bounds on long-run expiry under a base stock. \citet{bu2023} bound the optimal and base-stock costs and show that base-stock policies are asymptotically optimal as the product lifetime, demand population, shortage cost, or expiry cost becomes large. They use two facts: stock available at the start of a lifetime window sells or expires within it, and under FIFO, the window's expiry equals that stock minus its demand if units expire at its end. Our identity turns these facts into an exact formula for the total expiry, the largest total surplus over disjoint windows, which solves the base-stock recursion of \citet[eq.~11]{cooper2001}. \citet{bu2024} also obtain exact optimality at sufficiently large shortage costs for bounded integer-valued i.i.d.\ demand with lost sales. In contrast, we compare a single base stock with unrestricted age-dependent ordering at every finite value of these parameters. For a fixed demand distribution, \citet[Theorem~1]{bu2023} give an exponentially decreasing bound as shelf life grows. We identify the leading term of the worst relative loss, allowing the demand distribution to vary with shelf life. To attain this term, we replace the weight $1/m$ on expected lifetime surplus in their equation~(4) by a weight that accounts for overlapping windows.

\indent\textbf{Policies with worst-case guarantees.} \citet{chao2015} develop balancing policies for finite-horizon perishable inventory. They establish a factor of 2 for dual balancing under independent, stochastically nondecreasing demands, and extend the result to lost sales. They also give a proportional-balancing policy for correlated demand. \citet{zhang2023} establish a factor of 2 for a truncated balancing policy under conditions that make selling the oldest units first (FIFO) optimal. In contrast, our guarantee concerns long-run average cost under i.i.d.\ demand and zero lead time, for a policy that replenishes to the same base stock each period and ignores ages.

\indent\textbf{Guarantees for lost-sales systems.} Without perishability, lost sales with a positive lead time raise a similar difficulty, since the optimal order depends on every outstanding order. \citet{levi2008} give a dual-balancing policy with a factor of 2. The best base stock is asymptotically optimal as the shortage cost grows \citep{huh2009}, and a constant order is asymptotically optimal as the lead time grows \citep{goldberg2016}, with a gap decaying exponentially in the lead time \citep{xin2016}. \citet{xin2021} combines the two into capped base-stock policies, and \citet{xin2022} proves an asymptotic factor of 1.79 for them under continuous review with Poisson demand, as the shortage cost and lead time grow. In that model, \citet{hu2026} proves a tight factor of $\sqrt2$ for the best base stock at every parameter value, which extends to capped base-stock policies, and a factor of 1.932 with fixed ordering costs for an $(r,Q)$ policy or never ordering. \citet{chen2026agentic} prove that, for a three-period lead time and under conditions on demand and costs, capping the combined size of two consecutive orders beats the best capped base-stock policy. There, units never expire and the lead time creates the difficulty. In our model, replenishment is immediate, but the difficulty comes from a finite shelf life, which makes the ages of units on hand the state.

\section{Model and an Identity for Expiry}\label{sec:model}

A retailer reviews inventory at a single store in periods $t=1,2,\ldots$. The store starts empty. Before ordering in period $t$, the retailer observes inventory by age and all past orders and demands. It orders a divisible nonnegative quantity, which arrives immediately. Write $I_t$ for the total usable inventory at the start of the period and $Y_t\ge I_t$ for the available stock. Demand $D_t$ then occurs. Demands are independent across periods, with the same known distribution function $F$ as a nonnegative random variable $D$ of finite mean. The retailer serves demand from the oldest stock first and loses any demand it cannot fill. Each new unit is available for $m\ge1$ consecutive periods including its arrival period, and expires if it remains after demand in the last of those periods. The retailer cannot dispose of inventory voluntarily. As is common in the perishable inventory literature \citep[see, e.g.,][]{fries1975,nahmias1975,chao2015,zhang2018,bu2023}, it pays no fixed ordering cost, which fits a store restocked by scheduled deliveries of many products, whose cost does not depend on the order for any one product. We set unit procurement cost to zero. Online Appendix~\ref{app:cost-conventions} gives the adjustment for a positive unit procurement cost below the shortage cost.

The retailer pays a shortage cost $p>0$ for each unit of demand it loses and a holding cost $h>0$ for each unit left after demand. A unit expiring at the end of the period incurs both this holding cost and an additional expiry cost $w\ge0$. Thus, the realized cost in period $t$ and the expected holding and lost-sales cost at stock level $y$ are, respectively,
\[
 c_t=h(Y_t-D_t)^++p(D_t-Y_t)^++wE_t,\qquad
 g(y)=h\E(y-D)^++p\E(D-y)^+,
\]
where $E_t$ is the quantity that expires at the end of period $t$. A policy $\pi$ chooses each order before observing $D_t$, and it may use the inventory age profile, past demands, and independent randomization. Write $C(\pi):=\limsup_{n\to\infty}\E_\pi[\sum_{t=1}^n c_t]/n$ for its expected long-run average cost and $C^*:=\inf_\pi C(\pi)$ for the optimal average cost, which we call the unrestricted optimum. By unrestricted ordering, we mean following a policy whose cost attains or approaches $C^*$. Our results also hold if the retailer instead backlogs unmet demand, at cost $p$ per unit per period, and fills it from the next order, as \citet{bu2023} note for their results with immediate replenishment.

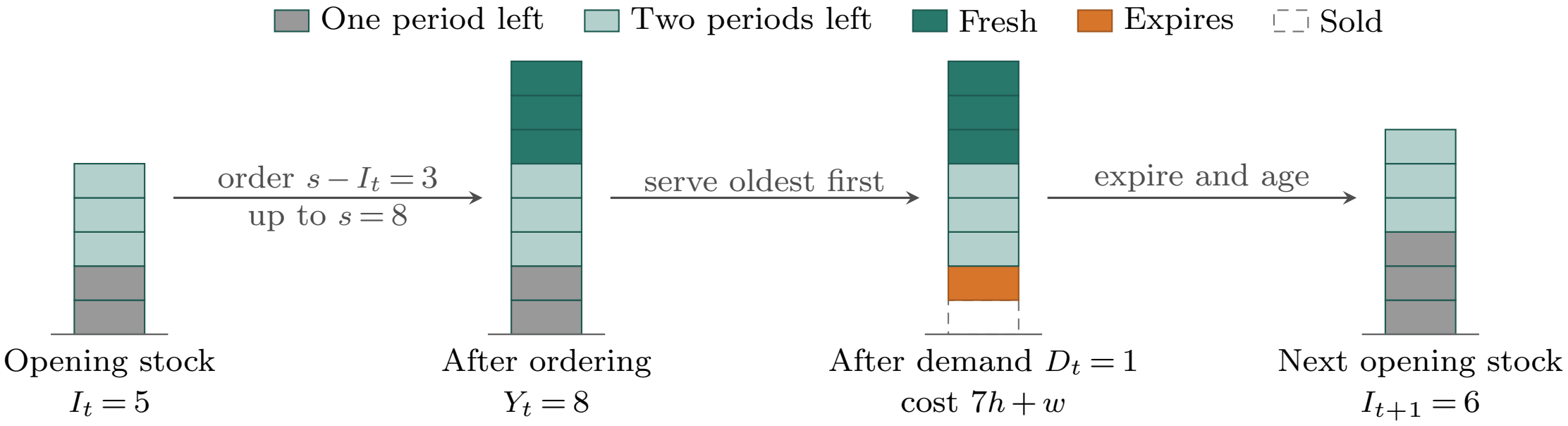
\begin{figure}[t]
\SingleSpaced
\centering
\begin{tikzpicture}[x=1cm,y=1cm,font=\fontsize{8.5}{10}\selectfont,
                    >=stealth,inner sep=1.4pt]
\definecolor{eventTeal}{rgb}{.1567,.4717,.4234}
\definecolor{eventOrange}{rgb}{.8436,.4582,.1704}
\tikzset{unit/.style={draw=eventTeal!75!black,line width=.4pt,minimum width=.66cm,
                      minimum height=0.320cm,inner sep=0pt,outer sep=0pt}}
% Codes: 1 = one period left, 2 = two periods left, 3 = fresh,
% 0 = sold this period, 9 = expires at the end of this period.
\foreach \x/\list in {0/{1,1,2,2,2},4.1/{1,1,2,2,2,3,3,3},
                      8.2/{0,9,2,2,2,3,3,3},12.3/{1,1,1,2,2,2}}{
  \foreach \c [count=\j] in \list{
    \pgfmathsetmacro{\y}{(\j-.5)*0.320}
    \ifcase\c
      \node[unit,draw=black!55,densely dashed] at (\x,\y) {};
    \or\node[unit,fill=black!40] at (\x,\y) {};
    \or\node[unit,fill=eventTeal!35] at (\x,\y) {};
    \or\node[unit,fill=eventTeal] at (\x,\y) {};
    \else\node[unit,fill=eventOrange,draw=eventOrange!75!black] at (\x,\y) {};
    \fi
  }
}
\foreach \x in {0,4.1,8.2,12.3}{\draw[black!60,line width=.45pt] (\x-.55,0)--(\x+.55,0);}
\node[anchor=north,align=center] at (0,-.08) {Opening stock\\[1pt]$I_t=5$};
\node[anchor=north,align=center] at (4.1,-.08) {After ordering\\[1pt]$Y_t=8$};
\node[anchor=north,align=center] at (8.2,-.08) {After demand $D_t=1$\\[1pt]cost $7h+w$};
\node[anchor=north,align=center] at (12.3,-.08) {Next opening stock\\[1pt]$I_{t+1}=6$};
\draw[->,black!70,line width=.6pt] (.6,1.280)--(3.5,1.280)
  node[midway,above] {order $s-I_t=3$} node[midway,below] {up to $s=8$};
\draw[->,black!70,line width=.6pt] (4.7,1.280)--(7.6,1.280)
  node[midway,above] {serve oldest first};
\draw[->,black!70,line width=.6pt] (8.8,1.280)--(11.7,1.280)
  node[midway,above] {expire and age};
% Legend, with each entry placed after the previous label.
\tikzset{key/.style={unit,minimum width=.32cm,minimum height=.2cm}}
\node[key,fill=black!40,anchor=west] (k1) at (1.55,2.940) {};
\node[anchor=west,xshift=1.5pt] (t1) at (k1.east) {One period left};
\node[key,fill=eventTeal!35,anchor=west,xshift=9pt] (k2) at (t1.east) {};
\node[anchor=west,xshift=1.5pt] (t2) at (k2.east) {Two periods left};
\node[key,fill=eventTeal,anchor=west,xshift=9pt] (k3) at (t2.east) {};
\node[anchor=west,xshift=1.5pt] (t3) at (k3.east) {Fresh};
\node[key,fill=eventOrange,draw=eventOrange!75!black,anchor=west,xshift=9pt] (k4) at (t3.east) {};
\node[anchor=west,xshift=1.5pt] (t4) at (k4.east) {Expires};
\node[key,draw=black!55,densely dashed,anchor=west,xshift=9pt] (k5) at (t4.east) {};
\node[anchor=west,xshift=1.5pt] at (k5.east) {Sold};
\end{tikzpicture}
\caption{The sequence of events in one period under a base stock.}
\label{fig:sequence}
\vspace{4pt}
\begin{minipage}{.98\linewidth}
\SingleSpaced\footnotesize\emph{Notes.} Shelf life is three periods, and the base stock is eight units. The base stock orders three units because five are on hand, whatever their ages. Demand takes the oldest unit, and the other unit in its last period expires at the end of the period. All seven units left after demand incur holding cost, including the one that expires.
\end{minipage}
\end{figure}

The smallest base stock minimizing $g(\cdot)$ is the newsvendor quantile $z^*:=\inf\{y\ge0:\Prb(D\le y)\ge p/(p+h)\}$. We call it the newsvendor target and $B:=g(z^*)$ the one-period newsvendor cost. Because $D_t$ is independent of the stock chosen before it, every policy incurs expected holding and lost-sales cost of at least $B$ per period. We call $C-B\le\gamma(C^*-B)$ a centered guarantee for a policy of average cost $C$ and factor $\gamma\ge1$. It compares only costs above the unavoidable cost $B$. It implies the ratio guarantee $C\le\gamma C^*$ because $B\ge0$, and $C=C^*$ whenever $C^*=B$, as when $w=0$.

A target $y_t$ instructs the retailer to order $(y_t-I_t)^+$, so the available stock is $\max\{I_t,y_t\}$. The retailer selects a set of at most $K$ target values before operations and may choose among them each period using the full observed history. Let $C_K$ be the infimum average cost over all such choices of levels and ordering rules. With $K=1$, the retailer orders up to the same base stock each period. Figure~\ref{fig:sequence} traces one period under a base stock of eight units with a three-period shelf life. Its order depends only on the total on hand, although the ages of those units affect how many expire. With the same five units on hand, more expire when more of them are in their last period. With $m=1$, every leftover unit expires before the following period, so the optimal decision is the single-period newsvendor decision with overage cost $h+w$. When $w=0$, the fixed target $z^*$ is optimal for any $m$, as we now show. The carryover never exceeds the target, so ordering up to $z^*$ restores the stock $z^*$ in every period, and as an expiring unit incurs only the holding cost counted in $g(\cdot)$, each period costs $g(z^*)=B$ in expectation, which is the lower bound for every policy.

\subsection{Disjoint Lifetime Windows and the Total Expiry}

% Page 8 runs one line long, so the pages after it keep their breaks.
\enlargethispage{\baselineskip}%
Write $D_i^{(j)}:=D_i+\cdots+D_{i+j-1}$ for total demand over the $j$ periods starting with period $i$. Any stock available in period $i$ must sell or expire by the end of period $i+m-1$. At most $D_i^{(m)}$ units can sell during these $m$ periods. Thus, a target of $y_i$ forces at least $y_i-D_i^{(m)}$ units to expire in this window, and we call $y_i-D_i^{(m)}$ the minimum surplus of the window, or simply its surplus. Each unit expires in at most one of any set of disjoint windows, so adding the surpluses over those windows gives a lower bound on total expiry. For requests $\boldsymbol y=(y_i)$, the largest such bound is
\begin{equation}\label{eq:packing}
       P_n(\boldsymbol y):=\max_{J\in\mathcal J_n}\sum_{i\in J}(y_i-D_i^{(m)}),
\end{equation}
where $\mathcal J_n$ contains the sets of starting periods of disjoint complete $m$-period windows in periods $1,\ldots,n$. The windows in a collection cannot overlap but need not be adjacent or cover every period. The empty collection is included, so we may omit windows with negative surpluses.

\begin{proposition}[{\mdseries\scshape FIFO Expiry}]\label{prop:packing}
From an empty store, following requests $\boldsymbol y$ gives $\sum_{t=1}^n E_t=P_n(\boldsymbol y)$ on each demand sequence. For a fixed target $s$, write $P_n(s)$ for $P_n(\boldsymbol y)$ with every $y_i=s$. Then mean expiry per period is $W(s):=\lim_{n\to\infty}\E P_n(s)/n$, and the average cost is $g(s)+wW(s)$.
\end{proposition}

Whichever units sell first, at least $P_n(\boldsymbol y)$ units expire, so selling the oldest first minimizes expiry. Proposition~\ref{prop:packing} gives a recursion for cumulative expiry. With fewer than $m$ periods, no complete window fits. For $n\ge m$, a collection either includes or omits the window ending at $n$, so
\begin{equation}\label{eq:pack-recurrence}
       P_n(\boldsymbol y)=\max\{P_{n-1}(\boldsymbol y),\,P_{n-m}(\boldsymbol y)+y_{n-m+1}-D_{n-m+1}^{(m)}\},
       \qquad P_0(\boldsymbol y)=\cdots=P_{m-1}(\boldsymbol y)=0.
\end{equation}
The recursion computes cumulative expiry in one pass through the requests and demands. Under a fixed target, $W(s)$ is convex and nondecreasing, and a unit increase in $s$ adds at most $1/m$ to mean expiry per period. Online Appendix~\ref{app:fifo} proves the identity, recursion, and sensitivity bound.

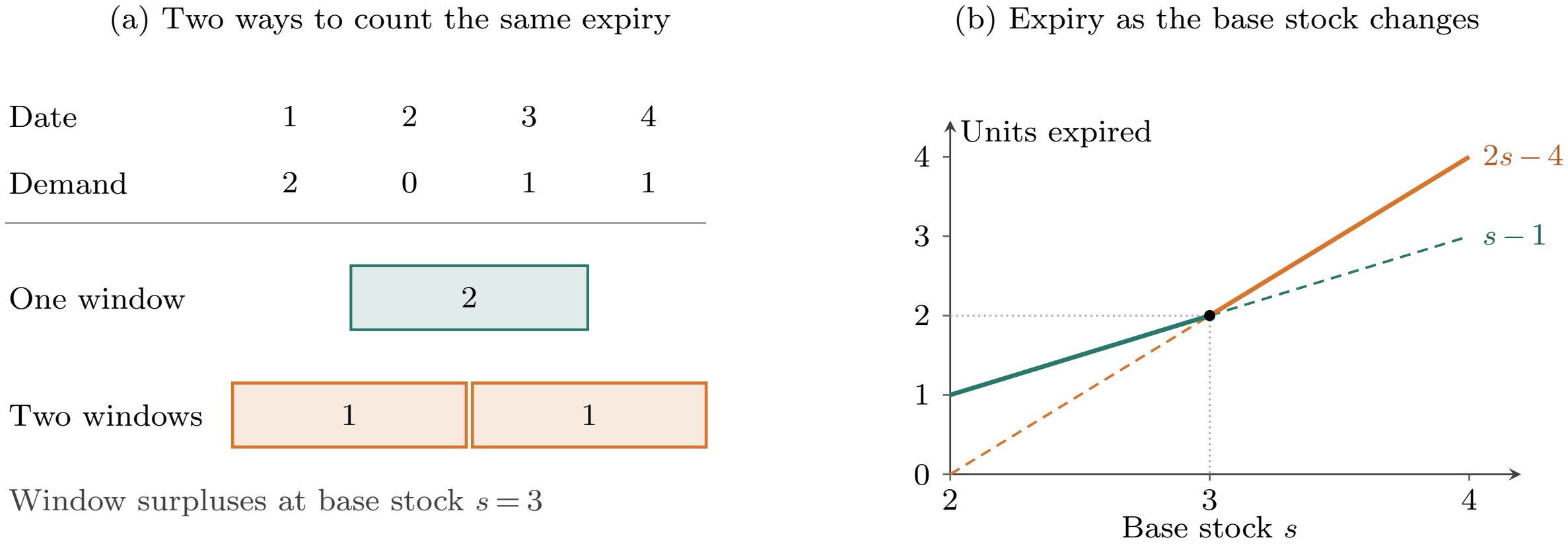
\begin{figure}[htbp]
\SingleSpaced
\centering
\resizebox{.99\linewidth}{!}{%
\begin{tikzpicture}[x=1cm,y=1.15cm,font=\fontsize{8.5}{10}\selectfont,
                    >=stealth,inner sep=1.4pt]
\definecolor{packingTeal}{rgb}{.1567,.4717,.4234}
\definecolor{packingOrange}{rgb}{.8436,.4582,.1704}
\path[use as bounding box] (0,-.04) rectangle (15.85,4.75);
\node at (3.83,4.55) {(a) Two ways to count the same expiry};
\node at (11.86,4.55) {(b) Expiry as the base stock changes};
% Four equal date columns. Each highlighted bar covers its two whole dates.
\node[anchor=west] at (.07,3.74) {Date};
\node[anchor=west] at (.07,3.18) {Demand};
\foreach \i/\x/\d in {1/2.86/2,2/4.02/0,3/5.18/1,4/6.34/1}{
  \node at (\x,3.74) {$\i$};
  \node at (\x,3.18) {$\d$};
}
\draw[black!45,line width=.45pt] (.09,2.84)--(6.90,2.84);
\node[anchor=west] at (.07,2.21) {One window};
\node[anchor=west] at (.07,1.22) {Two windows};
\path[draw=packingTeal,fill=packingTeal!14,line width=.75pt]
  (3.45,1.94) rectangle (5.75,2.48);
\node at (4.60,2.21) {$2$};
\path[draw=packingOrange,fill=packingOrange!15,line width=.85pt]
  (2.30,.95) rectangle (4.57,1.49)
  (4.63,.95) rectangle (6.90,1.49);
\node at (3.435,1.22) {$1$};
\node at (5.765,1.22) {$1$};
\node[anchor=west,text=black!75] at (.07,.48) {Window surpluses at base stock $s=3$};
% Coordinates of the right panel are s and total expired units.
\begin{scope}[shift={(9.27,.72)},x=2.52cm,y=.77cm]
  \draw[->,black!75,line width=.5pt] (0,0)--(2.20,0);
  \draw[->,black!75,line width=.5pt] (0,0)--(0,4.46);
  \node[anchor=west] at (.015,4.29) {Units expired};
  \foreach \x/\s in {0/2,1/3,2/4}{
    \draw[black!65,line width=.45pt] (\x,0)--(\x,-.08);
    \node[anchor=north] at (\x,-.12) {$\s$};
  }
  \foreach \y in {0,1,2,3,4}{
    \draw[black!65,line width=.45pt] (0,\y)--(-.028,\y);
    \node[anchor=east] at (-.055,\y) {$\y$};
  }
  \node[anchor=north] at (1,-.45) {Base stock $s$};
  \draw[black!32,densely dotted,line width=.55pt] (0,2)--(1,2)--(1,0);
  \draw[packingOrange,densely dashed,line width=.7pt] (0,0)--(1,2);
  \draw[packingTeal,densely dashed,line width=.7pt] (1,2)--(2,3);
  \draw[packingTeal,line width=1.25pt] (0,1)--(1,2);
  \draw[packingOrange,line width=1.25pt] (1,2)--(2,4);
  \fill[black] (1,2) circle[radius=1.55pt];
  \node[anchor=west,text=packingTeal!80!black] at (2.03,3) {$s-1$};
  \node[anchor=west,text=packingOrange!80!black] at (2.03,4) {$2s-4$};
\end{scope}
\end{tikzpicture}%
}
\caption{Disjoint windows that count FIFO expiry on a four-day demand path.}
\label{fig:window-packing}
\vspace{4pt}
\begin{minipage}{.98\linewidth}
\SingleSpaced\footnotesize\emph{Notes.} Shelf life is two days. Each bar in panel (a) spans one lifetime window and gives its surplus at base stock $s=3$. In panel (b), the middle window has surplus $s-1$, and the total surplus of the two outer windows is $2s-4$. The solid segments give actual expiry. Its slope increases from one to two at the tie at $s=3$.
\end{minipage}
\end{figure}

Figure~\ref{fig:window-packing}(a) illustrates why the disjointness requirement matters. With $m=2$, fixed target $s=3$, and successive demands $(2,0,1,1)$, the three complete windows have surpluses $1,2,1$. The middle window alone gives two units of expiry, as do the first and third windows together. Adding all three surpluses would give four units, counting some expiry twice. In Figure~\ref{fig:window-packing}(b), the fixed target is $3+v$. For small $|v|$, the middle window gives $2+v$ while the outer pair of windows gives $2+2v$. Expiry is the larger of the two, so it equals $2+v$ after a small decrease ($v<0$) and $2+2v$ after a small increase ($v>0$). Its slope jumps from one to two at $s=3$, where the collections tie.

\subsection{The Newsvendor Cap and Clearing Cycles}

It suffices to restrict available stock to $[0,z^*]$, because capping the available stock at $z^*$ can only reduce expiry, and stock above $z^*$ cannot lower holding and lost-sales cost. A best fixed target exists in this interval, as the cost of a fixed target varies continuously with the target.

Ordering zero is optimal if $z^*=0$, as it then attains the lower bound $B$ with no expiry. For $z^*>0$, a demand of at least $z^*$ clears the store under every capped policy. Its probability is $\alpha:=\Prb(D\ge z^*)$, which is at least $h/(p+h)>0$ by the definition of $z^*$. A clearing cycle starts empty after one such demand and ends with the next. Its length $N$ is geometric with mean $1/\alpha$.

The next lemma uses clearing cycles to show that our guarantees can be proved against a stationary policy, whose stock and expiry have the same distribution in every period. Such a policy runs on demands over all past periods, so it need not start empty, but after the first clearing demand, it coincides with one that does. Let $C_{\mathrm{cyc}}^*$ be the infimum, over policies whose stock is at most $z^*$, of the expected total cost from an empty store through the first clearing demand.

\begin{lemma}[{\mdseries\scshape Clearing Cycles}]\label{lem:cycles}
Suppose $z^*>0$. Then $C^*=\alpha C_{\mathrm{cyc}}^*$, and for every $\epsilon>0$ some stationary policy with stock in $[0,z^*]$ has long-run average cost at most $C^*+\epsilon$.
\end{lemma}

Online Appendix~\ref{app:cycles} establishes the cap and proves the lemma. The proof restarts a nearly optimal policy after each clearing demand, which makes the successive cycles i.i.d.

\section{A Guarantee for One Base-Stock Level}\label{sec:fixed}

The retailer chooses $s$ to minimize the average cost $C(s)=g(s)+wW(s)$ over $[0,z^*]$ and orders $(s-I_t)^+$ each period. Ordering then requires observing only the total usable inventory $I_t$.

\begin{theorem}[{\mdseries\scshape One Base-Stock Level}]\label{thm:fixed}
Suppose daily demands are i.i.d., nonnegative, and have finite mean. For every shelf life $m$, all $h,p>0$, and all $w\ge0$,
\begin{equation}\label{eq:fixed-guarantee}
 C_1-C^*\le \xfix(C_1-B),\qquad
 C_1-B\le \Rfix(C^*-B),
\end{equation}
where $\xfix=0.351580\ldots$ uniquely solves $\psi(\xfix)=1$ on $(0,1)$ and
\begin{equation}\label{eq:root-fixed}
 \psi(x):=e(1-x)x^{x/(1-x)},\quad 0<x<1,\qquad
 \Rfix:=1/(1-\xfix)=1.542211\ldots<1.543.
\end{equation}
\end{theorem}

In particular, $C_1\le\Rfix C^*$, as $C_1\le B+\Rfix(C^*-B)=\Rfix C^*-(\Rfix-1)B$ and $B\ge0$. The first inequality in~\eqref{eq:fixed-guarantee} also gives the retailer a daily dollar bound without requiring the cost of the optimal policy. For example, if the best base stock costs \$100 per day and the newsvendor cost is \$90, the retailer can save at most \$3.52 a day by varying orders, even with complete age information.

An adaptive policy can reduce today's shortage cost by holding more stock, but the extra units must sell or expire within one shelf life. By Lemma~\ref{lem:cycles}, it suffices to compare the best base stock with a stationary policy whose cost $\E g(Y_0)+wV$ is arbitrarily close to $C^*$, where $Y_0\in[0,z^*]$ is its available stock in a given period and $V$ is its expected expiry per period. To bound $V$ from below, imagine a second store that starts empty, orders up to $s$ each period, and faces the same block of demands in reverse order. We assign each expiry in the reversed store to the original date of the demand it just faced. The reversed store's expiry on date $t$ then depends only on $D_t$ and later demands, so it is independent of the stock $Y_t$ the retailer chose before seeing $D_t$. This store runs the recursion of \citet[eq.~10]{cooper2001} backward. Counting the reversed store's expiry on days when the retailer holds at least $s$ units,\footnote{If the reversed store expires units on a day when the retailer holds at least $s$, its expiries in that day's lifetime window sum to the window's surplus at stock $s$, and the retailer expires at least this surplus there, as its sales cannot exceed the window's demand. Adding over disjoint windows shows that the retailer expires at least this quantity.} we show in Online Appendix~\ref{app:one-target} that the stationary adaptive policy's expiry $V$ is at least the expiry $W(s)$ of the base stock $s$ times the fraction of these days:
\begin{equation}\label{eq:simple-charge}
 V\ \ge\ W(s)\Prb(Y_0\ge s),\qquad 0\le s\le z^*.
\end{equation}

\begin{figure}[htbp]
\SingleSpaced
\centering
\begingroup
\definecolor{chargeTeal}{rgb}{.1567,.4717,.4234}
\definecolor{chargeOrange}{rgb}{.8436,.4582,.1704}
\definecolor{chargeBand}{rgb}{.9550,.8924,.7724}
\colorlet{chargeLine}{chargeTeal}
\begin{tikzpicture}[x=6.4cm,y=.63cm,font=\footnotesize,>=stealth,inner sep=1.2pt]
\def\chargeCut{0.351580472559}
\def\chargeK{1.612099280284}
\def\chargeTangent{0.620309190774}
\def\chargeInvE{0.367879441171}
% Panel (a): the bound from the first term alone
\node at (.53,5.1) {(a) Bound~\eqref{eq:simple-saving} at $x=1/e$};
\fill[black!13] (\chargeInvE,0) --
  plot[domain=\chargeInvE:1,samples=90,variable=\u] (\u,{1/\u})
  -- (1,0) -- cycle;
\draw[black!60,line width=.8pt,dashed] (\chargeInvE,0)--(\chargeInvE,2.718281828);
\draw[black!55,line width=.5pt] (1,0)--(1,1);
\draw[->,black!75,line width=.55pt] (0,0)--(1.08,0);
\draw[->,black!75,line width=.55pt] (0,0)--(0,4.77);
\foreach \u/\lab in {0/0,\chargeInvE/{1/e},1/1}{
  \draw[black!72,line width=.45pt] (\u,0)--(\u,-.08);
  \node[anchor=north] at (\u,-.11) {$\lab$};
}
\foreach \v in {1,2,3,4}{
  \draw[black!72,line width=.45pt] (0,\v)--(-.011,\v);
  \node[anchor=east] at (-.018,\v) {$\v$};
}
\draw[black!65,dashed,line width=.8pt,->]
  plot[domain=1:.216,samples=110,variable=\u] (\u,{1/\u});
\node[anchor=west,text=black!75] at (.264,4.16) {$1/u$};
\node[anchor=south] at (.74,2.71)
  {$\displaystyle \int_{1/e}^{1} \frac{du}{u}=1$};
\draw[->,black!65,line width=.55pt] (.74,2.61)--(.74,.94);
\node[anchor=north] at (.53,-.62) {Gross saving as a fraction $u$ of $C_1-B$};
% Panel (b): the bound from both terms
\begin{scope}[xshift=7.95cm]
\node at (.53,5.1) {(b) Bound~\eqref{eq:joint-saving} at $x=\xfix$};
\fill[chargeBand] (\chargeCut,0) --
  plot[domain=\chargeCut:1,samples=100,variable=\u] (\u,{\chargeK*exp(1-\chargeK*\u)})
  -- (1,0) -- cycle;
\draw[chargeOrange!90!black,dashed,line width=.8pt]
  (\chargeCut,0)--(\chargeCut,{\chargeK*exp(1-\chargeK*\chargeCut)});
\draw[chargeLine!70!black,line width=.5pt] (1,0)--(1,{\chargeK*exp(1-\chargeK)});
\draw[black!48,densely dotted,line width=.65pt]
  (0,\chargeK)--(\chargeTangent,\chargeK)--(\chargeTangent,0);
\draw[->,black!75,line width=.55pt] (0,0)--(1.08,0);
\draw[->,black!75,line width=.55pt] (0,0)--(0,4.77);
\foreach \u/\lab in {0/0,\chargeCut/{\xfix<1/e},\chargeTangent/{1/\theta},1/1}{
  \draw[black!72,line width=.45pt] (\u,0)--(\u,-.08);
  \node[anchor=north] at (\u,-.11) {$\lab$};
}
\foreach \v/\lab in {1/1,\chargeK/{\theta},3/3,4/4}{
  \draw[black!72,line width=.45pt] (0,\v)--(-.011,\v);
  \node[anchor=east] at (-.018,\v) {$\lab$};
}
\draw[black!65,dashed,line width=.8pt,->]
  plot[domain=1:.216,samples=110,variable=\u] (\u,{1/\u});
\node[anchor=west,text=black!75] at (.264,4.16) {$1/u$};
\draw[chargeLine,line width=1.1pt]
  plot[domain=0:1,samples=110,variable=\u] (\u,{\chargeK*exp(1-\chargeK*\u)});
\node[text=chargeLine] at (.13,2.62) {$\theta e^{1-\theta u}$};
\fill[chargeLine] (\chargeTangent,\chargeK) circle[radius=1.6pt];
\node[anchor=south] at (.74,2.71)
  {$\displaystyle \int_{\xfix}^{1} \theta e^{1-\theta u}\,du=1$};
\draw[->,black!65,line width=.55pt] (.74,2.61)--(.74,.94);
\node[anchor=north] at (.53,-.62) {Gross saving as a fraction $u$ of $C_1-B$};
\end{scope}
\end{tikzpicture}
\endgroup
\caption{Areas that limit the gross saving from adjusting the stock.}
\label{fig:quantile-charge}
\vspace{4pt}
\begin{minipage}{.98\linewidth}
\SingleSpaced\footnotesize\emph{Notes.}
Panel (a) shades the region under $1/u$ from $1/e$ to one, which has area one. Panel (b) shades the region under $\theta e^{1-\theta u}$ from $\xfix$ to one for $\theta=-\log(\xfix)/(1-\xfix)$. This area also equals one, its largest value over $\theta\ge1$.
\end{minipage}
\end{figure}
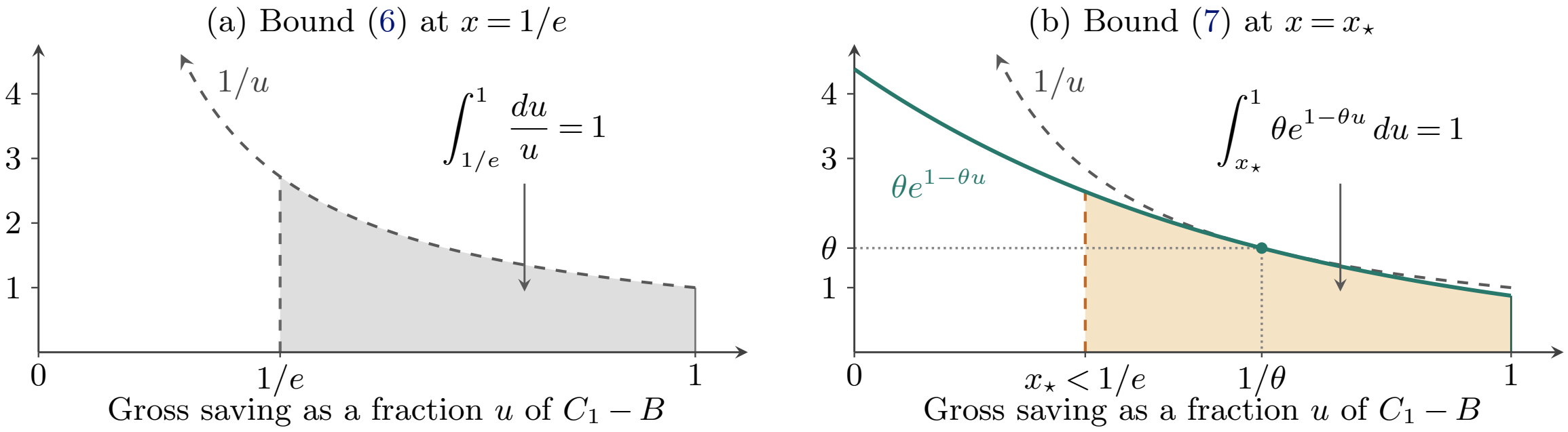

Bound~\eqref{eq:simple-charge} already yields a guarantee. Write $\Delta=C_1-B>0$, and call $C_1-g(Y_0)$ the retailer's gross saving at stock $Y_0$: this difference compares the retailer's holding and shortage cost with the best base stock's total cost, and the retailer's expiry cost $wV$ is subtracted later. For $0<u\le1$, a gross saving of at least $u\Delta$ requires reaching the smallest stock $s$ with $g(s)=C_1-u\Delta$. Because $C_1$ is the lowest cost of a fixed target, ordering up to this $s$ every day costs $C(s)=g(s)+wW(s)\ge C_1$, so $wW(s)\ge C_1-g(s)=u\Delta$. By~\eqref{eq:simple-charge}, the fraction of days with a gross saving of at least $u\Delta$ is therefore at most $\Prb(Y_0\ge s)\le V/W(s)\le wV/(u\Delta)$. For $0<x<1$, integrating these fractions over $u$ from $x$ to one gives
\begin{equation}\label{eq:simple-saving}
 \E(C_1-g(Y_0)-x\Delta)^+\ =\ \Delta\int_x^1\Prb\big(C_1-g(Y_0)\ge u\Delta\big)\,du\ \le\ wV\int_x^1\frac{du}{u}\ =\ -wV\log x,
\end{equation}
where the first equality integrates tail probabilities, which vanish for $u>1$ because the gross saving never exceeds $\Delta$, the inequality bounds each fraction by $wV/(u\Delta)$, and the last equality evaluates the integral. The retailer also pays its expiry cost $wV$, so its net saving per period, $C_1-\E g(Y_0)-wV$, is at most $x\Delta-wV(1+\log x)$.\footnote{As $C_1-g(Y_0)\le x\Delta+(C_1-g(Y_0)-x\Delta)^+$, bound~\eqref{eq:simple-saving} gives $\E(C_1-g(Y_0))\le x\Delta-wV\log x$.} The integral of $1/u$ from $1/e$ to one equals one, as Figure~\ref{fig:quantile-charge}(a) shows, so at $x=1/e$ the expiry cost $wV$ pays for the whole expected gross saving beyond $\Delta/e$. The net saving is therefore at most $\Delta/e$, which gives $C_1-C^*\le(C_1-B)/e$ and thus the guarantee factor $e/(e-1)\approx1.582$, weaker than the factor $\Rfix<1.543$ of Theorem~\ref{thm:fixed}.

Bound~\eqref{eq:simple-saving} applies~\eqref{eq:simple-charge} separately for each $u$, using only the days on which the retailer holds at least the stock $s$ for that $u$ and charging those days the expiry of the base stock $s$. It thus ignores that on days with a larger saving, the retailer holds even more stock. Online Appendix~\ref{app:one-target} links these bounds through a level $r\ge s$, charging the expiry of the base stock $s$ only on days with stock at least $r$, and stock above $s$, up to $r-s$, at the rate at which $W$ rises. This gives, for $0<x<1$,
\begin{equation}\label{eq:joint-saving}
 \E(C_1-g(Y_0)-x\Delta)^+\ \le\ wV\max_{\theta\ge1}\int_x^1 \theta e^{1-\theta u}\,du\ =\ wV\psi(x),
\end{equation}
where $\psi$ is the function in~\eqref{eq:root-fixed}. For each fixed $\theta$, the curve $\theta e^{1-\theta u}$ lies below $1/u$ and touches it only at $u=1/\theta$, so the area $\psi(x)$ is smaller than the area $-\log x$ in~\eqref{eq:simple-saving}. This curve comes from capping the relative rate at which the expiry cost of the stock needed for a gross saving of $u\Delta$ grows in $u$. The area $\psi(x)$ equals one at $x=\xfix\approx0.352$, below $1/e\approx0.368$, as Figure~\ref{fig:quantile-charge}(b) shows. Taking $x=\xfix$, the expiry cost $wV$ pays for the whole expected gross saving beyond $\xfix\Delta$, so the net saving is at most $\xfix\Delta$, which gives the first inequality of Theorem~\ref{thm:fixed}. Whether the factor $\Rfix$ is tight remains open: the fourteen-day example in Section~\ref{sec:menus} gives only $C_1/C^*>1.136$, but Online Appendix~\ref{app:fourteen-day} shows that the inequalities used to derive~\eqref{eq:joint-saving} cannot give a smaller factor.

\subsection{Computing the Base-Stock Level}\label{sec:calibration}

Computing $W(s)$ from the stationary distribution of inventory ages becomes harder as shelf life grows. The retailer can instead run the store backward on each simulated clearing cycle. Mark a date if a small increase in the target would raise expiry on that date. We need only the mark on the first date of the cycle, which the reversed store processes last, to estimate the slope of $W$.\footnote{At target $s$, the reversed store's expiry on the first date has mean $W(s)$ by stationarity and rises one for one with the target on a marked date and not at all otherwise, so a mark has probability equal to the right slope of $W$ at $s$.}

\begin{proposition}[{\mdseries\scshape Computing a Base Stock}]\label{prop:calibrated-stock}
Let $z_w^*=F^{-1}(p/(p+h+w))$ be the newsvendor quantile with overage cost $h+w$, where $F^{-1}(u)=\inf\{y\ge0:F(y)\ge u\}$. With $\widehat n=\lceil[\max\{p,h+w\}(p+h+w)/(hp(\Rfix-1))]^2\rceil$ iterations, the procedure below returns a target $\widehat s$ with $\E_{\rm train}C(\widehat s)\le\Rfix C^*$. The expectation is over the simulated demands, whose expected number is at most $\widehat n(p+h)/h$.
\end{proposition}

Start at $s_1=z_w^*$. If $z_w^*=z^*$, return that target. Otherwise, set $\eta=(z^*-z_w^*)/(\max\{p,h+w\}\sqrt{\widehat n})$. In iteration $j$, draw independent demands until one is at least $z^*$. Run the recursion in Online Appendix~\ref{app:one-target} backward at $s_j$ and let $Z_1$ indicate a mark on the original first date. Project
\[
 s_j-\eta\big[(p+h){\bf1}_{\{D_1\le s_j\}}-p+wZ_1\big]
\]
onto $[z_w^*,z^*]$ to obtain $s_{j+1}$. At $s_j=z^*$ use the left slope, replacing $\le$ by $<$ in the indicator and marking a date only if the expression inside the positive part is strictly positive and has left slope one. Return the average of $s_1,\ldots,s_{\widehat n}$. Online Appendix~\ref{app:base-cal} proves the guarantee. With $n\ge\widehat n$ iterations and $n$ in place of $\widehat n$ in $\eta$, the same proof gives $\E_{\rm train}C(\widehat s)\le C_1+(\Rfix-1)B\sqrt{\widehat n/n}$.

\textbf{A calculation using blocks of a fixed length.} The retailer can also choose a target without simulation if it can compute expected expiry over a block of $L\ge m$ demands. Here $k=L-m+1$ counts the possible starting dates of a complete lifetime window. Define
\begin{equation}\label{eq:fixed-block-objective}
 C_L^{\mathrm{blk}}(s)=g(s)+\frac{w}{k}\E P_L(s),\qquad 0\le s\le z^*.
\end{equation}
Let $s_L^{\rm blk}$ minimize this cost and let $x_L$ solve $\psi(x_L)=k/L$ in $(0,1)$, with $\psi$ from~\eqref{eq:root-fixed}. We show in Online Appendix~\ref{app:one-target} that the block cost bounds the operating cost of this target and that both satisfy
\begin{equation}\label{eq:fixed-block-guarantee}
C(s_L^{\mathrm{blk}})-B\le C_L^{\mathrm{blk}}(s_L^{\mathrm{blk}})-B\le\frac{C^*-B}{1-x_L}.
\end{equation}
For a three-day item, a twelve-day block has ten possible starting dates, so $k/L=10/12$ and the factor is less than $1.736$. As the block grows, $k/L$ approaches one and the factor decreases to $\Rfix$. Since the best base stock costs at most $C(s_L^{\mathrm{blk}})$, letting the block grow in~\eqref{eq:fixed-block-guarantee} proves Theorem~\ref{thm:fixed}: the calculation that sets a target on a finite block also yields the guarantee for the best base stock.

\subsection{The Extra Cost of One Target as Shelf Life Grows}\label{sec:sharp-rate}

Theorem~\ref{thm:fixed} allows expiry cost to grow with shelf life. With unit costs fixed, we can say how quickly the worst relative extra cost of a fixed target falls. Write $D^{(m)}$ for demand over one shelf life and $\rho=p/(p+h)$ for the critical ratio. Consecutive lifetime windows overlap, so charging the full expected surplus $\E(s-D^{(m)})^+$ every period can count an expired unit several times. We therefore give this surplus weight
\[
 \lambda_m=\frac{1-\rho}{1-\rho^m}=\frac{1}{1+\rho+\cdots+\rho^{m-1}} .
\]
The adjusted target is the smallest minimizer of $g(s)+\lambda_m w\E(s-D^{(m)})^+$, given by
\begin{equation}\label{eq:weighted-target}
 s_{\rm adj}=\inf\{s\ge0:(p+h)F(s)+\lambda_m w\Prb(D^{(m)}\le s)\ge p\}.
\end{equation}
It never exceeds $z^*$, because the inequality in~\eqref{eq:weighted-target} already holds at $s=z^*$, where $(p+h)F(z^*)\ge p$. For $m=1$, we have $\lambda_1=1$ and $\Prb(D^{(1)}\le s)=F(s)$, so the inequality becomes $(p+h+w)F(s)\ge p$, and $s_{\rm adj}$ is the optimal newsvendor quantile with underage cost $p$ and overage cost $h+w$.

\begin{theorem}[{\mdseries\scshape Extra Cost as Shelf Life Grows}]\label{thm:sharp-rate}
Suppose the assumptions of Theorem~\ref{thm:fixed} hold. For every shelf life $m$, the adjusted target satisfies
\begin{equation}\label{eq:sharp-finite}
 0\le C_1-C^*\le C(s_{\rm adj})-C^*
 \le \frac{wB}{mh}\,\rho^m\,\frac{1-\rho^{m-1}}{1-\rho^m}.
\end{equation}
Moreover, for fixed $h,p,w>0$, as $m\to\infty$,
\begin{equation}\label{eq:sharp-asym}
 \sup_D\left(\frac{C_1}{C^*}-1\right)
 \ \sim\ \sup_D\left(\frac{C(s_{\rm adj})}{C^*}-1\right)
 \ \sim\ \frac{w}{mh}\,\rho^m ,
\end{equation}
where each supremum is taken over all demand distributions with $C^*>0$, which may depend on $m$, and $\sim$ means that the ratio of the two sides of the relation tends to one.
\end{theorem}

For example, at $(h,p,w)=(1,8,3)$, the adjusted target costs at most $4.00\%$ more than unrestricted ordering for a 14-day item and $0.291\%$ more for a 30-day item, since $B\le C^*$. The adjusted target shares the sharp asymptote of the best fixed target. The uniform guarantee in Theorem~\ref{thm:fixed} applies to the best fixed target, which may differ from $s_{\rm adj}$, so Theorem~\ref{thm:fixed} does not cover $s_{\rm adj}$.

To understand the weight $\lambda_m$, first suppose demand has a continuous distribution. Call a day low if its demand is below $z^*$, which occurs with probability $\rho$. At a fixed target $s\le z^*$, a day with demand of at least $z^*$ sells all $s$ units in stock, so a unit expires only if every day of its lifetime window is low. In each run of consecutive low days, select disjoint lifetime windows starting from the end of the run. A window of low days is selected if the run continues for a multiple of $m$ more days, including zero. Since each later day is low with probability $\rho$, independently of earlier days, this window is selected with probability $(1-\rho)(1+\rho^m+\rho^{2m}+\cdots)=\lambda_m$. Selection depends only on present and future demands, so the retailer cannot anticipate it when ordering. Each selected window forces at least its positive surplus to expire. Using the smaller of the available stock and $z^*$ to bound both this surplus and the holding and shortage cost from below gives
\[
 C^*\ge \min_{0\le s\le z^*}\{g(s)+\lambda_m w\E(s-D^{(m)})^+\}.
\]
For demand with atoms, demand below $z^*$ may occur with probability less than $\rho$. We then use an independent random draw to call some days with demand equal to $z^*$ low, just enough that each day is low with probability $\rho$. A window with positive surplus at a target $s\le z^*$ still contains only low days and is selected with probability $\lambda_m$, so the lower bound on $C^*$ still holds.

For a fixed target, a different collection of windows may give a larger total surplus. Moving a window by one day replaces just one of its $m$ demands. We use the symmetry of these demands to bound the expected gain from the move, which provides the factor $1/m$ in~\eqref{eq:sharp-finite}. To show that the leading term cannot be reduced, we construct in Online Appendix~\ref{app:sharp-rate} a three-point demand distribution under which raising the stock saves as much holding and shortage cost as it adds to the expected surplus cost of the last window in a run of low days. An adaptive policy can raise its stock during any run of $m$ to $m+\sqrt m$ low days so that the run's expiry is its last window's positive surplus, and longer runs are rare. A fixed target can give an earlier window a larger surplus than the last, and this extra expiry gives the leading term $w\rho^m/(mh)$ of the extra cost in~\eqref{eq:sharp-asym}.

\subsection{The Expiry Cost and the Guarantee}

Theorems~\ref{thm:fixed} and~\ref{thm:sharp-rate} bound the same extra cost $C_1-C^*$ in terms of the two parts of the optimal cost, which splits as $C^*=(C^*-B)+B$. The first gives a multiple of $C^*-B$, the second a multiple of $B$. We can use both bounds even when the retailer knows neither $B$ nor $C^*$.

\begin{proposition}[{\mdseries\scshape Expiry Cost and Shelf Life}]\label{prop:lifetime-cost}
Under the assumptions of Theorem~\ref{thm:fixed}, let
\[
 \tau_m=\frac{w}{mh}\min\left\{\xfix,\rho^m\frac{1-\rho^{m-1}}{1-\rho^m}\right\}.
\]
The best base stock satisfies
\begin{equation}\label{eq:combined-guarantee}
 C_1\ \le\ \left(1+\frac{(\Rfix-1)\tau_m}{\Rfix-1+\tau_m}\right) C^*
 \ \le\ \frac{mh+w}{mh+(1-\xfix)w}\,C^* .
\end{equation}
\end{proposition}

To see why combining the bounds helps, suppose $m=14$ and $(h,p,w)=(1,8,24)$. Every unit that expires has incurred all fourteen holding charges. Using this fact with Theorem~\ref{thm:fixed} gives the last factor in~\eqref{eq:combined-guarantee}, about $1.2854$. Theorem~\ref{thm:sharp-rate} alone gives a factor of about $1.3198$ because $B\le C^*$. For the extra cost to approach this latter bound, $B$ would have to be close to $C^*$, leaving little room for savings under Theorem~\ref{thm:fixed}. Using the same $B$ in both comparisons gives a factor below $1.2012$. Online Appendix~\ref{app:expiry-cost} gives the calculation for all shelf lives and costs.

The last bound in~\eqref{eq:combined-guarantee} requires only $w/(mh)$, the cost of writing off a unit relative to holding it throughout its life. When these costs are equal, the factor is $2/(2-\xfix)<1.214$. The factor stays at or below $3/2$ for $w/(mh)\le 1/(3\xfix-1)=18.2677\ldots$ and increases to $\Rfix$ as $w/(mh)$ grows.

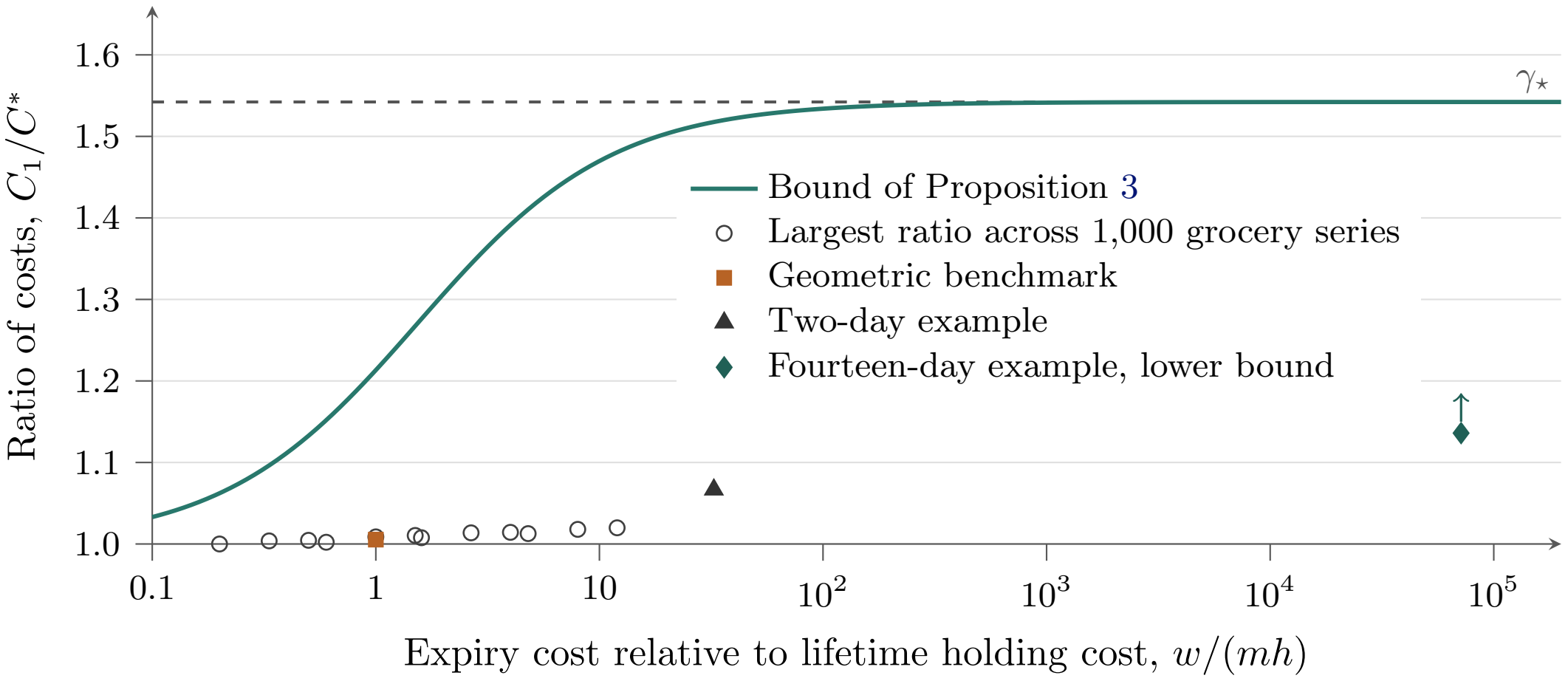
\begin{figure}[htbp]
\SingleSpaced
\centering
\begingroup
\definecolor{boundTeal}{rgb}{.1567,.4717,.4234}
\definecolor{boundOrange}{rgb}{.8436,.4582,.1704}
\colorlet{boundCurve}{boundTeal}\colorlet{boundLimit}{black!67}
\begin{tikzpicture}
\begin{axis}[
    width=.86\linewidth, height=6.4cm,
    xmode=log, xminorticks=false, xmin=.1, xmax=200000, ymin=1, ymax=1.66,
    xtick={.1,1,10,100,1000,10000,100000},
    xticklabels={$0.1$,$1$,$10$,$10^2$,$10^3$,$10^4$,$10^5$},
    ytick={1,1.1,1.2,1.3,1.4,1.5,1.6},
    yticklabels={$1.0$,$1.1$,$1.2$,$1.3$,$1.4$,$1.5$,$1.6$},
    axis lines=left, axis line style={black!65,thin},
    tick align=outside, tick style={black!65,thin},
    tick label style={font=\footnotesize},
    label style={font=\small},
    xlabel={Expiry cost relative to lifetime holding cost, $w/(mh)$},
    ylabel={Ratio of costs, $C_1/C^*$},
    ymajorgrids, grid style={black!12,thin},
    legend style={at={(axis cs:22,1.475)},anchor=north west,draw=none,fill=white,
                  font=\footnotesize,row sep=-.5pt},
    legend cell align=left,
    clip=false,
]
\addplot[boundLimit,dashed,line width=.75pt,forget plot] coordinates {(.1,1.54221141974) (200000,1.54221141974)}
    node[pos=1,above left,font=\footnotesize,inner sep=2pt] {$\Rfix$};
\addplot[boundCurve,line width=1.1pt] coordinates {(0.1,1.0330171507) (0.10839411958,1.0356066474) (0.11749285159,1.038383926) (0.12735534205,1.0413601435) (0.13804570175,1.0445467274) (0.14963342302,1.047955314) (0.16219383148,1.0515976747) (0.17580857564,1.0554856274) (0.1905661577,1.0596309349) (0.2,1.0622440438) (0.20656250885,1.0640451858) (0.22390161285,1.0687396611) (0.24269618197,1.073725184) (0.26306838969,1.0790119539) (0.28515066489,1.0846093657) (0.30908655268,1.0905258154) (0.33503164751,1.0967684944) (0.36315460462,1.1033431746) (0.39363823638,1.1102539892) (0.42668070064,1.1175032121) (0.46249678887,1.1250910429) (0.50131932237,1.1330154012) (0.54340066575,1.1412717391) (0.58901436742,1.1498528773) (0.63845693774,1.1587488723) (0.69204977655,1.1679469225) (0.75014126232,1.1774313185) (0.81310901688,1.1871834454) (0.88136236005,1.1971818397) (0.95534497046,1.2074023052) (1,1.2132833703) (1.0355377697,1.2178180897) (1.1224620483,1.2284001204) (1.2166828549,1.2391172957) (1.3188126686,1.2499368294) (1.429515381,1.2608246371) (1.5495106114,1.2717457585) (1.679578385,1.2826648031) (1.820564203,1.2935464069) (1.9733845392,1.3043556897) (2.1390327971,1.3150586979) (2.3185857679,1.3256228234) (2.5132106298,1.3360171856) (2.7241725353,1.3462129695) (2.9528428354,1.3561837111) (3.2007079939,1.3659055266) (3.4693792502,1.3753572813) (3.7606030931,1.3845206988) (4.0762726135,1.3933804115) (4.418439811,1.401923956) (4.7893289322,1.4101417184) (5.1913509297,1.4180268351) (5.6271191344,1.4255750564) (6.0994662433,1.4327845792) (6.6114627333,1.4396558567) (7.166436821,1.4461913923) (7.7679960972,1.4523955223) (8.4200509783,1.4582741964) (9.1268401259,1.4638347581) (9.8929579997,1.4690857307) (10.723384724,1.4740366133) (11.62351846,1.4786976874) (12,1.480463407) (12.599210499,1.4830798382) (13.656803294,1.4871943901) (14.803171693,1.4910529588) (16.045767626,1.4946673192) (17.392668548,1.4980492891) (18.267703732,1.5) (18.852629943,1.501210628) (20.435142244,1.5041629515) (22.15049252,1.5069176582) (24.009831349,1.5094858701) (26.025245303,1.5118783842) (28.209835513,1.5141056344) (30.577802839,1.5161776628) (33.144540173,1.5181040991) (35.926732509,1.5198941469) (38.942465396,1.5215565767) (42.211342507,1.5230997232) (45.754613073,1.5245314877) (49.595310006,1.5258593436) (53.758399633,1.5270903455) (58.270943981,1.52823114) (63.162276697,1.5292879786) (68.464193731,1.5302667321) (74.21116002,1.5311729058) (80.440533532,1.5320116558) (87.192808105,1.5327878049) (94.51187668,1.5335058596) (102.44531662,1.5341700261) (111.044699,1.5347842274) (120.36592382,1.5353521183) (130.4695834,1.5358771021) (141.42135624,1.5363623446) (153.29243399,1.5368107897) (166.1599842,1.5372251723) (180.10765196,1.5376080326) (195.22610364,1.5379617282) (211.61361622,1.5382884463) (229.37671621,1.5385902153) (248.63087205,1.5388689153) (269.50124475,1.5391262885) (292.1235015,1.5393639486) (316.64469753,1.53958339) (343.22423207,1.5397859962) (372.03488453,1.5399730474) (403.26393761,1.5401457282) (437.11439474,1.5403051344) (473.80629973,1.5404522796) (513.57816709,1.5405881008) (556.68853256,1.5407134645) (603.41763365,1.5408291716) (654.06923137,1.5409359621) (708.97258477,1.54103452) (768.48459131,1.5411254775) (832.99210683,1.5412094182) (902.91446035,1.5412868816) (978.70617983,1.5413583659) (1060.8599469,1.5414243311) (1149.9097994,1.5414852022) (1246.434603,1.5415413715) (1351.061814,1.5415932014) (1464.4715582,1.5416410263) (1587.401052,1.5416851551) (1720.6493944,1.5417258729) (1865.0827621,1.541763443) (2021.6400394,1.5417981082) (2191.3389217,1.5418300928) (2375.2825311,1.5418596039) (2574.6665871,1.5418868324) (2790.7871791,1.5419119548) (3025.0491921,1.5419351338) (3278.9754385,1.5419565195) (3554.2165578,1.5419762506) (3852.5617456,1.541994455) (4175.9503854,1.5420112507) (4526.4846542,1.5420267467) (4906.4431887,1.5420410434) (5318.2958969,1.5420542336) (5764.720014,1.542066403) (6248.6175053,1.5420776304) (6773.1339306,1.5420879888) (7341.6788918,1.5420975454) (7957.948197,1.5421063622) (8625.9478845,1.5421144965) (9350.0202646,1.542122001) (10134.872146,1.5421289246) (10985.605433,1.5421353122) (11907.750289,1.5421412053) (12907.301088,1.5421466421) (13990.755375,1.542151658) (15165.156111,1.5421562855) (16438.137449,1.5421605547) (17817.974363,1.5421644934) (19313.636437,1.5421681271) (20934.846174,1.5421714795) (22692.142195,1.5421745723) (24596.947746,1.5421774256) (26661.644952,1.542180058) (28899.655311,1.5421824865) (31325.526935,1.542184727) (33955.029124,1.542186794) (36805.254871,1.542188701) (39894.731976,1.5421904603) (43243.543483,1.5421920833) (46873.458232,1.5421935807) (50808.072366,1.5421949621) (55072.962715,1.5421962366) (59695.85306,1.5421974123) (64706.794348,1.5421984971) (70138.360041,1.5421994978) (71428.571429,1.5421997131) (76025.857852,1.542200421) (82407.55927,1.5422012727) (89324.948335,1.5422020585) (96822.991311,1.5422027834) (104950.42898,1.5422034522) (113760.09348,1.5422040692) (123309.25176,1.5422046385) (133659.97781,1.5422051636) (144879.55617,1.5422056481) (157040.91936,1.542206095) (170223.12191,1.5422065074) (184511.85431,1.5422068878) (200000,1.5422072387)};
\addlegendentry{Bound of Proposition~\ref{prop:lifetime-cost}}
\addplot[only marks,mark=o,mark size=1.9pt,black!75,line width=.5pt] coordinates {(0.5,1.00452) (1.5,1.01046) (4,1.01429) (12,1.01985) (0.333333,1.00380) (1,1.00872) (2.66667,1.01367) (8,1.01794) (0.2,1.00000) (0.6,1.00212) (1.6,1.00770) (4.8,1.01272)};
\addlegendentry{Largest ratio across 1,000 grocery series}
\addplot[only marks,mark=square*,mark size=1.8pt,boundOrange!85!black] coordinates {(1,1.00538)};
\addlegendentry{Geometric benchmark}
\addplot[only marks,mark=triangle*,mark size=2.6pt,black!80] coordinates {(32.5,1.06667)};
\addlegendentry{Two-day example}
\addplot[only marks,mark=diamond*,mark size=2.6pt,boundTeal!80!black] coordinates {(71428.6,1.136)};
\addlegendentry{Fourteen-day example, lower bound}
\draw[->,boundTeal!80!black,line width=.6pt] (axis cs:71428.6,1.150)--(axis cs:71428.6,1.185);
\end{axis}
\end{tikzpicture}
\endgroup
\caption{The expiry cost and the ratio of the best base-stock cost to the unrestricted optimum.}
\label{fig:lifetime-bound}
\vspace{4pt}
\begin{minipage}{.98\linewidth}
\SingleSpaced\footnotesize\emph{Notes.} The solid curve gives the last bound in~\eqref{eq:combined-guarantee}, $(mh+w)/[mh+(1-\xfix)w]$, as a function of $w/(mh)$. The dashed line marks its limit $\Rfix$. The horizontal axis is logarithmic. Circles show the largest ratio across the 1,000 grocery series in Section~\ref{sec:scaled-retail} for each shelf life and expiry cost, with $h=1$ and $p=8$. The triangle gives the two-day ratio from Section~\ref{sec:count-levels}, and the arrow marks a lower bound for the fourteen-day example in Section~\ref{sec:menus}.
\end{minipage}
\end{figure}

Figure~\ref{fig:lifetime-bound} compares the bound based on $w/(mh)$ with the cost ratios in our examples and grocery study. The twelve combinations of shelf life and expiry cost in Section~\ref{sec:scaled-retail} give bounds ranging from about $1.06$ to $1.48$. Across the 1,000 store-product pairs in each setting, the largest ratio under fitted demand is less than $1.02$. In the fourteen-day example of Section~\ref{sec:menus}, the ratio exceeds $1.136$. Writing off a unit there costs about 71,000 times as much as holding it throughout its life, as $w/(mh)=10^6/14$, so the bound, which increases to $\Rfix$ as $w/(mh)$ grows, is within $10^{-4}$ of $\Rfix$.

\subsection{Exact Optimality of One Target}\label{sec:exact-target}

This subsection identifies when ordering up to one fixed target is optimal among all policies, including those that track inventory ages. We proceed in four steps: an exact condition for the newsvendor target to be optimal, two conditions that every optimal fixed target satisfies, a bound on the extra cost of a fixed target that, unlike Theorem~\ref{thm:fixed}, the retailer computes from its own costs and demand distributions, and examples with Poisson and geometric demand.

\subsubsection*{An exact condition.}
First, we give an exact condition under which the newsvendor target $z^*$ attains the unrestricted optimum, with a sufficient condition that needs only the distributions of daily and lifetime demand, so the retailer can check it before operations, without any inventory simulation. Since no policy needs stock above $z^*$, a policy can improve on the fixed target $z^*$ only by sometimes holding less. Removing a small amount of stock from $z^*$ raises the expected holding and lost-sales cost at the rate $p-(p+h)\Prb(D<z^*)=p\Prb(D\ge z^*)-h\Prb(D<z^*)$ per unit, as the last unit stocked to reach $z^*$ sells when $D\ge z^*$ and remains when $D<z^*$. This rate is the net saving of that last unit, the shortage cost it saves minus its holding cost. Let $b(z^*)$ be the long-run fraction of days on which some units expire under the fixed target $z^*$. The next theorem shows that $z^*$ attains the unrestricted optimum if and only if this net saving is at least $wb(z^*)$, the expiry cost times this fraction. Thus, an item can expire regularly and still have an optimal fixed target, provided this net saving covers $wb(z^*)>0$, which requires a probability mass of demand at $z^*$.

\begin{theorem}[{\mdseries\scshape Optimality of the Newsvendor Target}]\label{thm:exact-target}
Suppose $z^*>0$. The fixed target $z^*$ attains the unrestricted optimum if and only if $p-(p+h)\Prb(D<z^*)\ge w b(z^*)$. A sufficient condition is
\begin{equation}\label{eq:inventory-screen}
 p-(p+h)\Prb(D<z^*)\ \ge\ w\Prb(D^{(m)}<z^*).
\end{equation}
\end{theorem}

When $z^*=0$, ordering zero is optimal, as Section~\ref{sec:model} shows. A probability mass at $z^*$ can make the net saving of the last unit positive, since $\Prb(D<z^*)$ can then fall strictly below $p/(p+h)$. If instead daily demand is continuous at $z^*>0$, then ${\Prb(D<z^*)=p/(p+h)}$ and this net saving is zero, so with $w>0$, the newsvendor target is optimal precisely when no inventory expires under it. However, the condition of Theorem~\ref{thm:exact-target} tells only whether some policy costs less than the fixed target $z^*$, and the size of that saving requires a cost comparison, as in the example of Section~\ref{sec:count-levels}.

Condition~\eqref{eq:inventory-screen} asks whether the net shortage saving of the last unit covers the expiry cost times the probability that demand over one shelf life falls below $z^*$. It needs only the distributions of daily and lifetime demand, with no inventory simulation. If it holds, the newsvendor target is optimal; if it fails, the exact condition in Theorem~\ref{thm:exact-target} decides. For Poisson or negative binomial daily demand, $D^{(m)}$ again has a distribution in the same family, so $\Prb(D^{(m)}<z^*)$ is as easy to evaluate as $\Prb(D<z^*)$. The distribution of demand over one shelf life has long been used to approximate expiry \citep{nahmias1976}. \citet[Proposition~5(b)]{bu2024} give a sufficient condition for an optimal fixed target at the maximum of a bounded, integer-valued demand distribution when the shortage cost is high. In contrast, here the retailer can check its own newsvendor target for any demand distribution and costs, including targets that lie strictly below the maximum possible demand.

\subsubsection*{Other fixed targets.}
Second, we show in the next lemma that $z^*$ is the target to examine, as every optimal fixed target in $[0,z^*]$ satisfies two conditions, and under continuous demand and a shelf life of at least two days, no target below $z^*$ satisfies both, which leaves $z^*$ as the only candidate. For a fixed target $s$, let $b(s)$ be the long-run fraction of days on which some units expire, as $b(z^*)$ is for $z^*$ in Theorem~\ref{thm:exact-target}, and let $W'_+(s)$ be the rate at which mean expiry grows as the target rises from $s$, the right derivative of $W$ at $s$, which exists because $W$ is convex in the target.

\begin{lemma}[{\mdseries\scshape Necessary Conditions for an Optimal Fixed Target}]\label{lem:target-necessary}
Suppose $z^*>0$. If a fixed target $s\in[0,z^*]$ attains the unrestricted optimum, then
\[
 p-(p+h)\Prb(D\le s)\ \le\ wW'_+(s)\qquad\text{and}\qquad p-(p+h)\Prb(D<s)\ \ge\ wb(s).
\]
If, in addition, $m\ge2$ and daily demand is continuous, then no target below $z^*$ satisfies both conditions, and $z^*$ attains the unrestricted optimum whenever some fixed target does.
\end{lemma}

The first condition says that raising the target does not pay, because its left side is the marginal saving from a small increase, while $wW'_+(s)$ is the cost of the expiry it adds. The second says that lowering the target on the first day of each clearing cycle does not pay either. On that day, the store starts empty, and a marginal reduction saves expiry with probability $b(s)$, as Online Appendix~\ref{app:fixed-optimality} shows. Below $z^*$, the net saving of the last unit is positive, and continuous demand makes the two left sides equal. If no units can expire under $s$, then $W'_+(s)=0$, so the first condition fails, as raising the target then has a positive marginal saving and adds no expiry to first order. Otherwise, the two conditions together require $w>0$ and $b(s)\le W'_+(s)$, which fails for $m\ge2$ for the following reasons. With continuous demand, a marked date in the reversed store has positive expiry with probability one. Such marks occur on a fraction $W'_+(s)$ of days and are at least $m$ days apart. In contrast, expiry occurs on a fraction $b(s)$ of days and, with positive probability, occurs on two consecutive days. Thus, some days with expiry have no mark. In sum, with continuous demand, $m\ge2$ and $w>0$, the lemma and Theorem~\ref{thm:exact-target} show that some fixed target attains the unrestricted optimum if and only if no inventory expires under $z^*$, which rarely holds in practice. For integer-valued demand, however, a probability mass at $z^*$ lets the newsvendor target be exactly optimal even when units expire regularly, as its last unit then has a positive net saving that can cover expiry.

\subsubsection*{The extra cost.}

Third, when condition~\eqref{eq:inventory-screen} fails, the retailer can still use the same two demand distributions to choose a fixed target and bound the most it could save by switching to unrestricted ordering, that is, to any policy, including one that uses the age of every unit on hand. This largest saving is the extra cost of the target over the unrestricted optimum, which the next proposition bounds by a difference in daily cost. This comparison uses the full surplus cost, or weight one in~\eqref{eq:weighted-target}, and gives a dollar bound without computing $C_1$ from the distribution of inventory ages.

\begin{proposition}[{\mdseries\scshape A Daily Cost Bound for a Fixed Target}]\label{prop:additive-target}
Choose the smallest minimizer $s_0$ of $g(s)+w\E(s-D^{(m)})^+$ over $s\ge0$, equivalently
\[
 s_0=\inf\{s\ge0:(p+h)\Prb(D\le s)+w\Prb(D^{(m)}\le s)\ge p\}.
\]
The average cost of ordering up to $s_0$ every period satisfies
\[
 C(s_0)-C^*\ \le\ g(s_0)-g(z^*).
\]
\end{proposition}

The bound is the increase in expected daily holding and lost-sales cost from lowering the newsvendor target $z^*$ to $s_0$. Both the target and the bound can be computed before operations, using only the costs and the distributions of daily and lifetime demand, with no inventory simulation. Online Appendix~\ref{app:fixed-optimality} contains the proofs of Theorem~\ref{thm:exact-target}, Lemma~\ref{lem:target-necessary}, and Proposition~\ref{prop:additive-target}.

\subsubsection*{Poisson and geometric demand.}
\begin{figure}[htbp]
\SingleSpaced
\centering
\begingroup
\definecolor{testTeal}{rgb}{.1567,.4717,.4234}
\definecolor{testBand}{rgb}{.9550,.8924,.7724}
\definecolor{exactBand}{rgb}{.8436,.4582,.1704}
\begin{tikzpicture}
\begin{axis}[
    width=.485\linewidth, height=4.6cm,
    xmode=log, ymode=log, log basis x=2, xminorticks=false, yminorticks=false,
    xmin=1, xmax=40, ymin=.01, ymax=1000,
    xtick={1,2,4,8,16,32}, xticklabels={$1$,$2$,$4$,$8$,$16$,$32$},
    ytick={.01,.1,1,10,100,1000},
    yticklabels={$0.01$,$0.1$,$1$,$10$,$100$,$1000$},
    axis lines=left, axis line style={black!65,thin},
    tick align=outside, tick style={black!65,thin},
    tick label style={font=\footnotesize},
    label style={font=\small},
    title style={font=\small,yshift=-2pt},
    title={(a) Poisson demand},
    xlabel={Shortage cost $p$},
    ylabel={Expiry cost $w$},
    clip=false,
]
\fill[exactBand] (axis cs:1,0.01) -- (axis cs:1,151.02) -- (axis cs:1.0208,165.75) -- (axis cs:1.0419,180.79) -- (axis cs:1.0636,196.15) -- (axis cs:1.0856,211.82) -- (axis cs:1.1082,227.81) -- (axis cs:1.1312,244.14) -- (axis cs:1.1546,260.81) -- (axis cs:1.1786,277.82) -- (axis cs:1.2031,295.19) -- (axis cs:1.228,312.91) -- (axis cs:1.2535,331.01) -- (axis cs:1.2795,349.48) -- (axis cs:1.3061,368.33) -- (axis cs:1.3332,387.57) -- (axis cs:1.3609,407.22) -- (axis cs:1.3891,427.27) -- (axis cs:1.4179,447.74) -- (axis cs:1.4473,468.63) -- (axis cs:1.4774,489.95) -- (axis cs:1.508,511.72) -- (axis cs:1.5393,533.94) -- (axis cs:1.5713,556.62) -- (axis cs:1.6039,579.78) -- (axis cs:1.6039,0.01) -- (axis cs:1.604,0.01) -- (axis cs:1.604,0.01) -- (axis cs:1.653,7.5926) -- (axis cs:1.7035,15.407) -- (axis cs:1.7555,23.46) -- (axis cs:1.8092,31.759) -- (axis cs:1.8644,40.312) -- (axis cs:1.9214,49.126) -- (axis cs:1.9801,58.209) -- (axis cs:2.0406,67.57) -- (axis cs:2.103,77.217) -- (axis cs:2.1672,87.158) -- (axis cs:2.2334,97.403) -- (axis cs:2.3017,107.96) -- (axis cs:2.372,118.84) -- (axis cs:2.4445,130.06) -- (axis cs:2.5191,141.61) -- (axis cs:2.5961,153.52) -- (axis cs:2.6754,165.79) -- (axis cs:2.7572,178.44) -- (axis cs:2.8414,191.48) -- (axis cs:2.9282,204.91) -- (axis cs:3.0177,218.75) -- (axis cs:3.1099,233.02) -- (axis cs:3.2049,247.72) -- (axis cs:3.2049,0.01) -- (axis cs:3.2052,0.01) -- (axis cs:3.2052,0.01) -- (axis cs:3.3052,3.6605) -- (axis cs:3.4083,7.4249) -- (axis cs:3.5147,11.307) -- (axis cs:3.6244,15.31) -- (axis cs:3.7374,19.438) -- (axis cs:3.8541,23.694) -- (axis cs:3.9743,28.084) -- (axis cs:4.0983,32.61) -- (axis cs:4.2262,37.278) -- (axis cs:4.3581,42.091) -- (axis cs:4.4941,47.055) -- (axis cs:4.6343,52.173) -- (axis cs:4.7789,57.452) -- (axis cs:4.928,62.894) -- (axis cs:5.0818,68.507) -- (axis cs:5.2404,74.295) -- (axis cs:5.4039,80.263) -- (axis cs:5.5725,86.418) -- (axis cs:5.7464,92.765) -- (axis cs:5.9257,99.309) -- (axis cs:6.1106,106.06) -- (axis cs:6.3012,113.02) -- (axis cs:6.4978,120.19) -- (axis cs:6.4978,0.01) -- (axis cs:6.4989,0.01) -- (axis cs:6.4989,0.01) -- (axis cs:6.7128,1.952) -- (axis cs:6.9337,3.958) -- (axis cs:7.1619,6.0299) -- (axis cs:7.3976,8.1701) -- (axis cs:7.641,10.381) -- (axis cs:7.8925,12.664) -- (axis cs:8.1522,15.022) -- (axis cs:8.4205,17.459) -- (axis cs:8.6976,19.975) -- (axis cs:8.9838,22.574) -- (axis cs:9.2795,25.258) -- (axis cs:9.5848,28.031) -- (axis cs:9.9003,30.895) -- (axis cs:10.226,33.854) -- (axis cs:10.563,36.91) -- (axis cs:10.91,40.066) -- (axis cs:11.269,43.326) -- (axis cs:11.64,46.694) -- (axis cs:12.023,50.172) -- (axis cs:12.419,53.765) -- (axis cs:12.828,57.476) -- (axis cs:13.25,61.309) -- (axis cs:13.686,65.268) -- (axis cs:13.686,0.01) -- (axis cs:13.69,0.01) -- (axis cs:13.69,0.01) -- (axis cs:14.173,1.1412) -- (axis cs:14.674,2.3124) -- (axis cs:15.192,3.5249) -- (axis cs:15.729,4.7803) -- (axis cs:16.285,6.08) -- (axis cs:16.86,7.4257) -- (axis cs:17.455,8.8188) -- (axis cs:18.072,10.261) -- (axis cs:18.71,11.755) -- (axis cs:19.371,13.301) -- (axis cs:20.056,14.901) -- (axis cs:20.764,16.559) -- (axis cs:21.497,18.274) -- (axis cs:22.257,20.051) -- (axis cs:23.043,21.89) -- (axis cs:23.857,23.794) -- (axis cs:24.7,25.765) -- (axis cs:25.572,27.806) -- (axis cs:26.475,29.919) -- (axis cs:27.41,32.107) -- (axis cs:28.379,34.372) -- (axis cs:29.381,36.717) -- (axis cs:30.419,39.145) -- (axis cs:30.419,0.01) -- (axis cs:30.435,0.01) -- (axis cs:30.435,0.01) -- (axis cs:30.799,0.23394) -- (axis cs:31.167,0.46055) -- (axis cs:31.54,0.68988) -- (axis cs:31.916,0.92194) -- (axis cs:32.298,1.1568) -- (axis cs:32.684,1.3944) -- (axis cs:33.075,1.6349) -- (axis cs:33.47,1.8783) -- (axis cs:33.87,2.1245) -- (axis cs:34.275,2.3738) -- (axis cs:34.685,2.6259) -- (axis cs:35.099,2.8812) -- (axis cs:35.519,3.1394) -- (axis cs:35.943,3.4008) -- (axis cs:36.373,3.6652) -- (axis cs:36.808,3.9329) -- (axis cs:37.248,4.2037) -- (axis cs:37.693,4.4777) -- (axis cs:38.143,4.7551) -- (axis cs:38.599,5.0357) -- (axis cs:39.061,5.3197) -- (axis cs:39.528,5.6072) -- (axis cs:40,5.898) -- (axis cs:40,0.01) -- cycle;
\fill[testBand] (axis cs:1,0.01) -- (axis cs:1,0.01) -- (axis cs:1,138.93) -- (axis cs:1.0208,152.49) -- (axis cs:1.0419,166.32) -- (axis cs:1.0636,180.44) -- (axis cs:1.0856,194.86) -- (axis cs:1.1082,209.58) -- (axis cs:1.1312,224.6) -- (axis cs:1.1546,239.93) -- (axis cs:1.1786,255.58) -- (axis cs:1.2031,271.56) -- (axis cs:1.228,287.86) -- (axis cs:1.2535,304.51) -- (axis cs:1.2795,321.5) -- (axis cs:1.3061,338.84) -- (axis cs:1.3332,356.55) -- (axis cs:1.3609,374.62) -- (axis cs:1.3891,393.06) -- (axis cs:1.4179,411.89) -- (axis cs:1.4473,431.11) -- (axis cs:1.4774,450.73) -- (axis cs:1.508,470.76) -- (axis cs:1.5393,491.2) -- (axis cs:1.5713,512.06) -- (axis cs:1.6039,533.36) -- (axis cs:1.6039,0.01) -- (axis cs:1.604,0.01) -- (axis cs:1.604,0.01) -- (axis cs:1.653,6.7498) -- (axis cs:1.7035,13.696) -- (axis cs:1.7555,20.854) -- (axis cs:1.8092,28.23) -- (axis cs:1.8644,35.832) -- (axis cs:1.9214,43.667) -- (axis cs:1.9801,51.74) -- (axis cs:2.0406,60.061) -- (axis cs:2.103,68.635) -- (axis cs:2.1672,77.472) -- (axis cs:2.2334,86.578) -- (axis cs:2.3017,95.963) -- (axis cs:2.372,105.63) -- (axis cs:2.4445,115.6) -- (axis cs:2.5191,125.87) -- (axis cs:2.5961,136.46) -- (axis cs:2.6754,147.37) -- (axis cs:2.7572,158.61) -- (axis cs:2.8414,170.19) -- (axis cs:2.9282,182.13) -- (axis cs:3.0177,194.44) -- (axis cs:3.1099,207.12) -- (axis cs:3.2049,220.19) -- (axis cs:3.2049,0.01) -- (axis cs:3.2052,0.01) -- (axis cs:3.2052,0.01) -- (axis cs:3.3053,3.1264) -- (axis cs:3.4084,6.3401) -- (axis cs:3.5147,9.654) -- (axis cs:3.6244,13.071) -- (axis cs:3.7375,16.595) -- (axis cs:3.8541,20.229) -- (axis cs:3.9744,23.977) -- (axis cs:4.0984,27.841) -- (axis cs:4.2263,31.826) -- (axis cs:4.3581,35.935) -- (axis cs:4.4941,40.172) -- (axis cs:4.6343,44.542) -- (axis cs:4.7789,49.048) -- (axis cs:4.928,53.694) -- (axis cs:5.0818,58.485) -- (axis cs:5.2404,63.426) -- (axis cs:5.4039,68.522) -- (axis cs:5.5725,73.776) -- (axis cs:5.7464,79.194) -- (axis cs:5.9257,84.781) -- (axis cs:6.1106,90.542) -- (axis cs:6.3012,96.484) -- (axis cs:6.4978,102.61) -- (axis cs:6.4978,0.01) -- (axis cs:6.4992,0.01) -- (axis cs:6.4992,0.01) -- (axis cs:6.7131,1.5945) -- (axis cs:6.934,3.2311) -- (axis cs:7.1621,4.9215) -- (axis cs:7.3978,6.6676) -- (axis cs:7.6413,8.4712) -- (axis cs:7.8927,10.334) -- (axis cs:8.1524,12.258) -- (axis cs:8.4207,14.246) -- (axis cs:8.6978,16.299) -- (axis cs:8.984,18.419) -- (axis cs:9.2797,20.609) -- (axis cs:9.585,22.872) -- (axis cs:9.9004,25.209) -- (axis cs:10.226,27.622) -- (axis cs:10.563,30.115) -- (axis cs:10.91,32.69) -- (axis cs:11.269,35.35) -- (axis cs:11.64,38.098) -- (axis cs:12.023,40.936) -- (axis cs:12.419,43.867) -- (axis cs:12.828,46.894) -- (axis cs:13.25,50.022) -- (axis cs:13.686,53.252) -- (axis cs:13.686,0.01) -- (axis cs:13.691,0.01) -- (axis cs:13.691,0.01) -- (axis cs:14.175,0.8893) -- (axis cs:14.675,1.7997) -- (axis cs:15.194,2.7422) -- (axis cs:15.73,3.718) -- (axis cs:16.286,4.7282) -- (axis cs:16.861,5.7742) -- (axis cs:17.457,6.8571) -- (axis cs:18.073,7.9782) -- (axis cs:18.711,9.1389) -- (axis cs:19.372,10.341) -- (axis cs:20.056,11.585) -- (axis cs:20.765,12.873) -- (axis cs:21.498,14.207) -- (axis cs:22.257,15.587) -- (axis cs:23.044,17.017) -- (axis cs:23.857,18.497) -- (axis cs:24.7,20.029) -- (axis cs:25.572,21.615) -- (axis cs:26.476,23.258) -- (axis cs:27.411,24.958) -- (axis cs:28.379,26.718) -- (axis cs:29.381,28.541) -- (axis cs:30.419,30.428) -- (axis cs:30.419,0.01) -- (axis cs:30.441,0.01) -- (axis cs:30.441,0.01) -- (axis cs:30.804,0.17567) -- (axis cs:31.172,0.34332) -- (axis cs:31.545,0.51297) -- (axis cs:31.921,0.68465) -- (axis cs:32.303,0.85838) -- (axis cs:32.689,1.0342) -- (axis cs:33.079,1.2121) -- (axis cs:33.474,1.3921) -- (axis cs:33.874,1.5743) -- (axis cs:34.279,1.7587) -- (axis cs:34.688,1.9452) -- (axis cs:35.102,2.134) -- (axis cs:35.522,2.325) -- (axis cs:35.946,2.5184) -- (axis cs:36.375,2.714) -- (axis cs:36.81,2.912) -- (axis cs:37.249,3.1123) -- (axis cs:37.694,3.315) -- (axis cs:38.145,3.5202) -- (axis cs:38.6,3.7278) -- (axis cs:39.061,3.9378) -- (axis cs:39.528,4.1504) -- (axis cs:40,4.3656) -- (axis cs:40,0.01) -- (axis cs:40,0.01) -- cycle;
\addplot[testTeal,line width=.95pt] coordinates {(1,151.02) (1.0208,165.75) (1.0419,180.79) (1.0636,196.15) (1.0856,211.82) (1.1082,227.81) (1.1312,244.14) (1.1546,260.81) (1.1786,277.82) (1.2031,295.19) (1.228,312.91) (1.2535,331.01) (1.2795,349.48) (1.3061,368.33) (1.3332,387.57) (1.3609,407.22) (1.3891,427.27) (1.4179,447.74) (1.4473,468.63) (1.4774,489.95) (1.508,511.72) (1.5393,533.94) (1.5713,556.62) (1.6039,579.78) (1.6039,0.01) (1.604,0.01) (1.604,0.01) (1.653,7.5926) (1.7035,15.407) (1.7555,23.46) (1.8092,31.759) (1.8644,40.312) (1.9214,49.126) (1.9801,58.209) (2.0406,67.57) (2.103,77.217) (2.1672,87.158) (2.2334,97.403) (2.3017,107.96) (2.372,118.84) (2.4445,130.06) (2.5191,141.61) (2.5961,153.52) (2.6754,165.79) (2.7572,178.44) (2.8414,191.48) (2.9282,204.91) (3.0177,218.75) (3.1099,233.02) (3.2049,247.72) (3.2049,0.01) (3.2052,0.01) (3.2052,0.01) (3.3052,3.6605) (3.4083,7.4249) (3.5147,11.307) (3.6244,15.31) (3.7374,19.438) (3.8541,23.694) (3.9743,28.084) (4.0983,32.61) (4.2262,37.278) (4.3581,42.091) (4.4941,47.055) (4.6343,52.173) (4.7789,57.452) (4.928,62.894) (5.0818,68.507) (5.2404,74.295) (5.4039,80.263) (5.5725,86.418) (5.7464,92.765) (5.9257,99.309) (6.1106,106.06) (6.3012,113.02) (6.4978,120.19) (6.4978,0.01) (6.4989,0.01) (6.4989,0.01) (6.7128,1.952) (6.9337,3.958) (7.1619,6.0299) (7.3976,8.1701) (7.641,10.381) (7.8925,12.664) (8.1522,15.022) (8.4205,17.459) (8.6976,19.975) (8.9838,22.574) (9.2795,25.258) (9.5848,28.031) (9.9003,30.895) (10.226,33.854) (10.563,36.91) (10.91,40.066) (11.269,43.326) (11.64,46.694) (12.023,50.172) (12.419,53.765) (12.828,57.476) (13.25,61.309) (13.686,65.268) (13.686,0.01) (13.69,0.01) (13.69,0.01) (14.173,1.1412) (14.674,2.3124) (15.192,3.5249) (15.729,4.7803) (16.285,6.08) (16.86,7.4257) (17.455,8.8188) (18.072,10.261) (18.71,11.755) (19.371,13.301) (20.056,14.901) (20.764,16.559) (21.497,18.274) (22.257,20.051) (23.043,21.89) (23.857,23.794) (24.7,25.765) (25.572,27.806) (26.475,29.919) (27.41,32.107) (28.379,34.372) (29.381,36.717) (30.419,39.145) (30.419,0.01) (30.435,0.01) (30.435,0.01) (30.799,0.23394) (31.167,0.46055) (31.54,0.68988) (31.916,0.92194) (32.298,1.1568) (32.684,1.3944) (33.075,1.6349) (33.47,1.8783) (33.87,2.1245) (34.275,2.3738) (34.685,2.6259) (35.099,2.8812) (35.519,3.1394) (35.943,3.4008) (36.373,3.6652) (36.808,3.9329) (37.248,4.2037) (37.693,4.4777) (38.143,4.7551) (38.599,5.0357) (39.061,5.3197) (39.528,5.6072) (40,5.898)};
\addplot[only marks,mark=*,mark size=2.1pt,black,mark options={draw=white,line width=.3pt}] coordinates {(8,3)};
\end{axis}
\begin{axis}[xshift=.505\linewidth,
    width=.485\linewidth, height=4.6cm,
    xmode=log, ymode=log, log basis x=2, xminorticks=false, yminorticks=false,
    xmin=1, xmax=40, ymin=.01, ymax=1000,
    xtick={1,2,4,8,16,32}, xticklabels={$1$,$2$,$4$,$8$,$16$,$32$},
    ytick={.01,.1,1,10,100,1000},
    yticklabels={$0.01$,$0.1$,$1$,$10$,$100$,$1000$},
    axis lines=left, axis line style={black!65,thin},
    tick align=outside, tick style={black!65,thin},
    tick label style={font=\footnotesize},
    label style={font=\small},
    title style={font=\small,yshift=-2pt},
    title={(b) Geometric demand},
    xlabel={Shortage cost $p$},
    clip=false,
]
\fill[exactBand] (axis cs:1,0.01) -- (axis cs:1,5.7177) -- (axis cs:1.0031,5.7827) -- (axis cs:1.0062,5.8479) -- (axis cs:1.0093,5.9133) -- (axis cs:1.0124,5.9789) -- (axis cs:1.0156,6.0447) -- (axis cs:1.0187,6.1108) -- (axis cs:1.0218,6.177) -- (axis cs:1.025,6.2434) -- (axis cs:1.0282,6.31) -- (axis cs:1.0314,6.3769) -- (axis cs:1.0345,6.4439) -- (axis cs:1.0377,6.5112) -- (axis cs:1.041,6.5786) -- (axis cs:1.0442,6.6463) -- (axis cs:1.0474,6.7142) -- (axis cs:1.0506,6.7823) -- (axis cs:1.0539,6.8506) -- (axis cs:1.0572,6.9191) -- (axis cs:1.0604,6.9878) -- (axis cs:1.0637,7.0567) -- (axis cs:1.067,7.1259) -- (axis cs:1.0703,7.1952) -- (axis cs:1.0736,7.2648) -- (axis cs:1.0736,0.01) -- (axis cs:1.0746,0.01) -- (axis cs:1.0746,0.01) -- (axis cs:1.0899,0.16795) -- (axis cs:1.1054,0.32816) -- (axis cs:1.1212,0.49064) -- (axis cs:1.1372,0.65545) -- (axis cs:1.1534,0.82261) -- (axis cs:1.1699,0.99215) -- (axis cs:1.1866,1.1641) -- (axis cs:1.2035,1.3385) -- (axis cs:1.2206,1.5154) -- (axis cs:1.2381,1.6948) -- (axis cs:1.2557,1.8768) -- (axis cs:1.2736,2.0614) -- (axis cs:1.2918,2.2486) -- (axis cs:1.3102,2.4385) -- (axis cs:1.3289,2.6311) -- (axis cs:1.3479,2.8264) -- (axis cs:1.3671,3.0245) -- (axis cs:1.3866,3.2255) -- (axis cs:1.4064,3.4293) -- (axis cs:1.4264,3.636) -- (axis cs:1.4468,3.8457) -- (axis cs:1.4674,4.0583) -- (axis cs:1.4883,4.274) -- (axis cs:1.4883,0.01) -- (axis cs:1.4901,0.01) -- (axis cs:1.4901,0.01) -- (axis cs:1.5088,0.11752) -- (axis cs:1.5278,0.2264) -- (axis cs:1.547,0.33664) -- (axis cs:1.5664,0.44827) -- (axis cs:1.5861,0.5613) -- (axis cs:1.606,0.67575) -- (axis cs:1.6262,0.79164) -- (axis cs:1.6467,0.90899) -- (axis cs:1.6674,1.0278) -- (axis cs:1.6883,1.1481) -- (axis cs:1.7095,1.27) -- (axis cs:1.731,1.3933) -- (axis cs:1.7528,1.5182) -- (axis cs:1.7748,1.6447) -- (axis cs:1.7971,1.7728) -- (axis cs:1.8197,1.9025) -- (axis cs:1.8426,2.0338) -- (axis cs:1.8657,2.1667) -- (axis cs:1.8892,2.3014) -- (axis cs:1.9129,2.4377) -- (axis cs:1.937,2.5757) -- (axis cs:1.9613,2.7155) -- (axis cs:1.986,2.857) -- (axis cs:1.986,0.01) -- (axis cs:1.9889,0.01) -- (axis cs:1.9889,0.01) -- (axis cs:2.0116,0.089075) -- (axis cs:2.0346,0.16905) -- (axis cs:2.0579,0.24995) -- (axis cs:2.0814,0.33176) -- (axis cs:2.1052,0.41452) -- (axis cs:2.1292,0.49822) -- (axis cs:2.1536,0.58287) -- (axis cs:2.1782,0.6685) -- (axis cs:2.2031,0.7551) -- (axis cs:2.2283,0.84269) -- (axis cs:2.2538,0.93129) -- (axis cs:2.2795,1.0209) -- (axis cs:2.3056,1.1115) -- (axis cs:2.332,1.2032) -- (axis cs:2.3586,1.2959) -- (axis cs:2.3856,1.3897) -- (axis cs:2.4129,1.4845) -- (axis cs:2.4404,1.5805) -- (axis cs:2.4684,1.6775) -- (axis cs:2.4966,1.7756) -- (axis cs:2.5251,1.8749) -- (axis cs:2.554,1.9753) -- (axis cs:2.5832,2.0768) -- (axis cs:2.5832,0.01) -- (axis cs:2.5877,0.01) -- (axis cs:2.5877,0.01) -- (axis cs:2.6152,0.071444) -- (axis cs:2.6429,0.13354) -- (axis cs:2.671,0.1963) -- (axis cs:2.6994,0.25972) -- (axis cs:2.7281,0.32382) -- (axis cs:2.7571,0.38859) -- (axis cs:2.7864,0.45406) -- (axis cs:2.816,0.52022) -- (axis cs:2.8459,0.58709) -- (axis cs:2.8762,0.65466) -- (axis cs:2.9067,0.72296) -- (axis cs:2.9376,0.79198) -- (axis cs:2.9688,0.86173) -- (axis cs:3.0004,0.93223) -- (axis cs:3.0323,1.0035) -- (axis cs:3.0645,1.0755) -- (axis cs:3.097,1.1482) -- (axis cs:3.1299,1.2218) -- (axis cs:3.1632,1.2961) -- (axis cs:3.1968,1.3712) -- (axis cs:3.2308,1.4471) -- (axis cs:3.2651,1.5238) -- (axis cs:3.2998,1.6014) -- (axis cs:3.2998,0.01) -- (axis cs:3.3065,0.01) -- (axis cs:3.3065,0.01) -- (axis cs:3.3397,0.059738) -- (axis cs:3.3732,0.10997) -- (axis cs:3.407,0.16071) -- (axis cs:3.4412,0.21196) -- (axis cs:3.4757,0.26373) -- (axis cs:3.5106,0.31601) -- (axis cs:3.5458,0.36882) -- (axis cs:3.5813,0.42216) -- (axis cs:3.6173,0.47603) -- (axis cs:3.6536,0.53044) -- (axis cs:3.6902,0.5854) -- (axis cs:3.7272,0.64091) -- (axis cs:3.7646,0.69698) -- (axis cs:3.8024,0.7536) -- (axis cs:3.8405,0.8108) -- (axis cs:3.8791,0.86857) -- (axis cs:3.918,0.92692) -- (axis cs:3.9573,0.98586) -- (axis cs:3.997,1.0454) -- (axis cs:4.0371,1.1055) -- (axis cs:4.0776,1.1662) -- (axis cs:4.1185,1.2276) -- (axis cs:4.1598,1.2895) -- (axis cs:4.1598,0.01) -- (axis cs:4.1694,0.01) -- (axis cs:4.1694,0.01) -- (axis cs:4.2093,0.051547) -- (axis cs:4.2497,0.093493) -- (axis cs:4.2904,0.13584) -- (axis cs:4.3315,0.17859) -- (axis cs:4.373,0.22176) -- (axis cs:4.4149,0.26533) -- (axis cs:4.4572,0.30932) -- (axis cs:4.4999,0.35374) -- (axis cs:4.543,0.39858) -- (axis cs:4.5865,0.44385) -- (axis cs:4.6304,0.48955) -- (axis cs:4.6748,0.5357) -- (axis cs:4.7196,0.58228) -- (axis cs:4.7648,0.62931) -- (axis cs:4.8105,0.67679) -- (axis cs:4.8565,0.72472) -- (axis cs:4.9031,0.77312) -- (axis cs:4.95,0.82198) -- (axis cs:4.9975,0.8713) -- (axis cs:5.0453,0.9211) -- (axis cs:5.0937,0.97138) -- (axis cs:5.1425,1.0221) -- (axis cs:5.1917,1.0734) -- (axis cs:5.1917,0.01) -- (axis cs:5.2052,0.01) -- (axis cs:5.2052,0.01) -- (axis cs:5.2533,0.045576) -- (axis cs:5.3018,0.08148) -- (axis cs:5.3507,0.11772) -- (axis cs:5.4001,0.15429) -- (axis cs:5.4499,0.19119) -- (axis cs:5.5002,0.22844) -- (axis cs:5.551,0.26603) -- (axis cs:5.6023,0.30397) -- (axis cs:5.654,0.34226) -- (axis cs:5.7062,0.3809) -- (axis cs:5.7588,0.4199) -- (axis cs:5.812,0.45926) -- (axis cs:5.8656,0.49899) -- (axis cs:5.9198,0.53908) -- (axis cs:5.9744,0.57953) -- (axis cs:6.0295,0.62037) -- (axis cs:6.0852,0.66158) -- (axis cs:6.1414,0.70317) -- (axis cs:6.1981,0.74514) -- (axis cs:6.2553,0.7875) -- (axis cs:6.313,0.83025) -- (axis cs:6.3713,0.8734) -- (axis cs:6.4301,0.91695) -- (axis cs:6.4301,0.01) -- (axis cs:6.4487,0.01) -- (axis cs:6.4487,0.01) -- (axis cs:6.5064,0.041075) -- (axis cs:6.5647,0.072429) -- (axis cs:6.6234,0.10406) -- (axis cs:6.6828,0.13598) -- (axis cs:6.7426,0.16818) -- (axis cs:6.803,0.20068) -- (axis cs:6.8639,0.23346) -- (axis cs:6.9253,0.26654) -- (axis cs:6.9873,0.29991) -- (axis cs:7.0499,0.33358) -- (axis cs:7.113,0.36755) -- (axis cs:7.1767,0.40183) -- (axis cs:7.241,0.43641) -- (axis cs:7.3058,0.47131) -- (axis cs:7.3712,0.50651) -- (axis cs:7.4372,0.54203) -- (axis cs:7.5038,0.57787) -- (axis cs:7.571,0.61403) -- (axis cs:7.6388,0.65052) -- (axis cs:7.7072,0.68733) -- (axis cs:7.7762,0.72447) -- (axis cs:7.8458,0.76194) -- (axis cs:7.9161,0.79975) -- (axis cs:7.9161,0.01) -- (axis cs:7.9412,0.01) -- (axis cs:7.9412,0.01) -- (axis cs:8.0106,0.037591) -- (axis cs:8.0805,0.065422) -- (axis cs:8.1511,0.093497) -- (axis cs:8.2223,0.12182) -- (axis cs:8.2941,0.15038) -- (axis cs:8.3665,0.1792) -- (axis cs:8.4396,0.20827) -- (axis cs:8.5133,0.23759) -- (axis cs:8.5876,0.26717) -- (axis cs:8.6626,0.29701) -- (axis cs:8.7383,0.3271) -- (axis cs:8.8146,0.35746) -- (axis cs:8.8916,0.38809) -- (axis cs:8.9692,0.41898) -- (axis cs:9.0476,0.45014) -- (axis cs:9.1266,0.48158) -- (axis cs:9.2063,0.51328) -- (axis cs:9.2867,0.54527) -- (axis cs:9.3678,0.57754) -- (axis cs:9.4496,0.61008) -- (axis cs:9.5321,0.64291) -- (axis cs:9.6153,0.67603) -- (axis cs:9.6993,0.70944) -- (axis cs:9.6993,0.01) -- (axis cs:9.7329,0.01) -- (axis cs:9.7329,0.01) -- (axis cs:9.8161,0.034831) -- (axis cs:9.9001,0.059874) -- (axis cs:9.9848,0.085131) -- (axis cs:10.07,0.1106) -- (axis cs:10.156,0.1363) -- (axis cs:10.243,0.16221) -- (axis cs:10.331,0.18834) -- (axis cs:10.419,0.21469) -- (axis cs:10.508,0.24128) -- (axis cs:10.598,0.26809) -- (axis cs:10.689,0.29512) -- (axis cs:10.78,0.32239) -- (axis cs:10.873,0.3499) -- (axis cs:10.966,0.37763) -- (axis cs:11.059,0.40561) -- (axis cs:11.154,0.43382) -- (axis cs:11.249,0.46228) -- (axis cs:11.346,0.49098) -- (axis cs:11.443,0.51992) -- (axis cs:11.54,0.54912) -- (axis cs:11.639,0.57856) -- (axis cs:11.739,0.60825) -- (axis cs:11.839,0.6382) -- (axis cs:11.839,0.01) -- (axis cs:11.883,0.01) -- (axis cs:11.883,0.01) -- (axis cs:11.983,0.032603) -- (axis cs:12.084,0.055395) -- (axis cs:12.186,0.07838) -- (axis cs:12.288,0.10156) -- (axis cs:12.391,0.12493) -- (axis cs:12.496,0.1485) -- (axis cs:12.601,0.17227) -- (axis cs:12.707,0.19623) -- (axis cs:12.813,0.2204) -- (axis cs:12.921,0.24477) -- (axis cs:13.03,0.26935) -- (axis cs:13.139,0.29413) -- (axis cs:13.25,0.31912) -- (axis cs:13.361,0.34433) -- (axis cs:13.474,0.36974) -- (axis cs:13.587,0.39537) -- (axis cs:13.701,0.42121) -- (axis cs:13.816,0.44727) -- (axis cs:13.933,0.47355) -- (axis cs:14.05,0.50005) -- (axis cs:14.168,0.52677) -- (axis cs:14.287,0.55372) -- (axis cs:14.407,0.58089) -- (axis cs:14.407,0.01) -- (axis cs:14.465,0.01) -- (axis cs:14.465,0.01) -- (axis cs:14.585,0.030775) -- (axis cs:14.705,0.051722) -- (axis cs:14.827,0.072843) -- (axis cs:14.95,0.094139) -- (axis cs:15.074,0.11561) -- (axis cs:15.199,0.13726) -- (axis cs:15.325,0.15909) -- (axis cs:15.452,0.1811) -- (axis cs:15.58,0.20329) -- (axis cs:15.709,0.22567) -- (axis cs:15.839,0.24823) -- (axis cs:15.971,0.27098) -- (axis cs:16.103,0.29392) -- (axis cs:16.236,0.31705) -- (axis cs:16.371,0.34037) -- (axis cs:16.507,0.36388) -- (axis cs:16.643,0.38759) -- (axis cs:16.781,0.41149) -- (axis cs:16.921,0.43559) -- (axis cs:17.061,0.4599) -- (axis cs:17.202,0.4844) -- (axis cs:17.345,0.50911) -- (axis cs:17.488,0.53402) -- (axis cs:17.488,0.01) -- (axis cs:17.563,0.01) -- (axis cs:17.563,0.01) -- (axis cs:17.707,0.029255) -- (axis cs:17.852,0.048667) -- (axis cs:17.998,0.068238) -- (axis cs:18.145,0.087969) -- (axis cs:18.294,0.10786) -- (axis cs:18.444,0.12792) -- (axis cs:18.595,0.14814) -- (axis cs:18.747,0.16852) -- (axis cs:18.9,0.18908) -- (axis cs:19.055,0.2098) -- (axis cs:19.211,0.23069) -- (axis cs:19.369,0.25175) -- (axis cs:19.527,0.27298) -- (axis cs:19.687,0.29439) -- (axis cs:19.848,0.31597) -- (axis cs:20.011,0.33773) -- (axis cs:20.175,0.35967) -- (axis cs:20.34,0.38179) -- (axis cs:20.506,0.40409) -- (axis cs:20.674,0.42657) -- (axis cs:20.843,0.44923) -- (axis cs:21.014,0.47208) -- (axis cs:21.186,0.49512) -- (axis cs:21.186,0.01) -- (axis cs:21.282,0.01) -- (axis cs:21.282,0.01) -- (axis cs:21.455,0.027975) -- (axis cs:21.628,0.046095) -- (axis cs:21.804,0.064362) -- (axis cs:21.98,0.082777) -- (axis cs:22.158,0.10134) -- (axis cs:22.338,0.12006) -- (axis cs:22.519,0.13892) -- (axis cs:22.702,0.15794) -- (axis cs:22.886,0.17711) -- (axis cs:23.071,0.19644) -- (axis cs:23.258,0.21593) -- (axis cs:23.446,0.23557) -- (axis cs:23.636,0.25537) -- (axis cs:23.828,0.27534) -- (axis cs:24.021,0.29546) -- (axis cs:24.216,0.31575) -- (axis cs:24.412,0.3362) -- (axis cs:24.61,0.35682) -- (axis cs:24.809,0.37761) -- (axis cs:25.01,0.39856) -- (axis cs:25.213,0.41968) -- (axis cs:25.417,0.44098) -- (axis cs:25.623,0.46244) -- (axis cs:25.623,0.01) -- (axis cs:25.746,0.01) -- (axis cs:25.746,0.01) -- (axis cs:25.953,0.026885) -- (axis cs:26.161,0.043906) -- (axis cs:26.371,0.061064) -- (axis cs:26.583,0.07836) -- (axis cs:26.797,0.095794) -- (axis cs:27.012,0.11337) -- (axis cs:27.229,0.13108) -- (axis cs:27.448,0.14894) -- (axis cs:27.668,0.16694) -- (axis cs:27.891,0.18509) -- (axis cs:28.115,0.20338) -- (axis cs:28.34,0.22182) -- (axis cs:28.568,0.24041) -- (axis cs:28.798,0.25915) -- (axis cs:29.029,0.27803) -- (axis cs:29.262,0.29707) -- (axis cs:29.497,0.31626) -- (axis cs:29.734,0.33561) -- (axis cs:29.973,0.35511) -- (axis cs:30.214,0.37477) -- (axis cs:30.457,0.39458) -- (axis cs:30.701,0.41456) -- (axis cs:30.948,0.43469) -- (axis cs:30.948,0.01) -- (axis cs:31.104,0.01) -- (axis cs:31.104,0.01) -- (axis cs:31.352,0.02595) -- (axis cs:31.602,0.042028) -- (axis cs:31.854,0.058233) -- (axis cs:32.108,0.074568) -- (axis cs:32.364,0.091033) -- (axis cs:32.622,0.10763) -- (axis cs:32.882,0.12436) -- (axis cs:33.144,0.14122) -- (axis cs:33.408,0.15822) -- (axis cs:33.675,0.17535) -- (axis cs:33.943,0.19262) -- (axis cs:34.214,0.21002) -- (axis cs:34.487,0.22757) -- (axis cs:34.762,0.24525) -- (axis cs:35.039,0.26308) -- (axis cs:35.318,0.28105) -- (axis cs:35.6,0.29916) -- (axis cs:35.884,0.31742) -- (axis cs:36.17,0.33582) -- (axis cs:36.458,0.35437) -- (axis cs:36.749,0.37306) -- (axis cs:37.042,0.39191) -- (axis cs:37.338,0.4109) -- (axis cs:37.338,0.01) -- (axis cs:37.534,0.01) -- (axis cs:37.534,0.01) -- (axis cs:37.638,0.015294) -- (axis cs:37.742,0.020602) -- (axis cs:37.847,0.025925) -- (axis cs:37.952,0.031263) -- (axis cs:38.057,0.036615) -- (axis cs:38.162,0.041983) -- (axis cs:38.268,0.047365) -- (axis cs:38.374,0.052762) -- (axis cs:38.48,0.058174) -- (axis cs:38.587,0.063601) -- (axis cs:38.694,0.069043) -- (axis cs:38.801,0.0745) -- (axis cs:38.909,0.079973) -- (axis cs:39.016,0.08546) -- (axis cs:39.124,0.090963) -- (axis cs:39.233,0.096481) -- (axis cs:39.342,0.10201) -- (axis cs:39.45,0.10756) -- (axis cs:39.56,0.11313) -- (axis cs:39.669,0.11871) -- (axis cs:39.779,0.1243) -- (axis cs:39.889,0.12991) -- (axis cs:40,0.13554) -- (axis cs:40,0.01) -- cycle;
\fill[testBand] (axis cs:1,0.01) -- (axis cs:1,0.01) -- (axis cs:1,4.4348) -- (axis cs:1.0031,4.4852) -- (axis cs:1.0062,4.5358) -- (axis cs:1.0093,4.5865) -- (axis cs:1.0124,4.6374) -- (axis cs:1.0156,4.6885) -- (axis cs:1.0187,4.7397) -- (axis cs:1.0218,4.791) -- (axis cs:1.025,4.8425) -- (axis cs:1.0282,4.8942) -- (axis cs:1.0314,4.9461) -- (axis cs:1.0345,4.9981) -- (axis cs:1.0377,5.0502) -- (axis cs:1.041,5.1026) -- (axis cs:1.0442,5.155) -- (axis cs:1.0474,5.2077) -- (axis cs:1.0506,5.2605) -- (axis cs:1.0539,5.3135) -- (axis cs:1.0572,5.3666) -- (axis cs:1.0604,5.4199) -- (axis cs:1.0637,5.4734) -- (axis cs:1.067,5.527) -- (axis cs:1.0703,5.5808) -- (axis cs:1.0736,5.6348) -- (axis cs:1.0736,0.01) -- (axis cs:1.0749,0.01) -- (axis cs:1.0749,0.01) -- (axis cs:1.0902,0.12859) -- (axis cs:1.1057,0.24887) -- (axis cs:1.1215,0.37087) -- (axis cs:1.1375,0.4946) -- (axis cs:1.1537,0.6201) -- (axis cs:1.1701,0.74739) -- (axis cs:1.1868,0.87649) -- (axis cs:1.2037,1.0074) -- (axis cs:1.2209,1.1402) -- (axis cs:1.2383,1.2749) -- (axis cs:1.2559,1.4115) -- (axis cs:1.2738,1.5501) -- (axis cs:1.292,1.6906) -- (axis cs:1.3104,1.8332) -- (axis cs:1.329,1.9778) -- (axis cs:1.348,2.1244) -- (axis cs:1.3672,2.2731) -- (axis cs:1.3867,2.4239) -- (axis cs:1.4064,2.5769) -- (axis cs:1.4265,2.7321) -- (axis cs:1.4468,2.8895) -- (axis cs:1.4674,3.0491) -- (axis cs:1.4883,3.211) -- (axis cs:1.4883,0.01) -- (axis cs:1.4907,0.01) -- (axis cs:1.4907,0.01) -- (axis cs:1.5094,0.088504) -- (axis cs:1.5284,0.16799) -- (axis cs:1.5475,0.24848) -- (axis cs:1.567,0.32998) -- (axis cs:1.5866,0.4125) -- (axis cs:1.6065,0.49606) -- (axis cs:1.6267,0.58066) -- (axis cs:1.6471,0.66633) -- (axis cs:1.6678,0.75307) -- (axis cs:1.6887,0.8409) -- (axis cs:1.7099,0.92983) -- (axis cs:1.7314,1.0199) -- (axis cs:1.7531,1.1111) -- (axis cs:1.7751,1.2034) -- (axis cs:1.7974,1.2969) -- (axis cs:1.8199,1.3915) -- (axis cs:1.8428,1.4874) -- (axis cs:1.8659,1.5844) -- (axis cs:1.8893,1.6827) -- (axis cs:1.913,1.7822) -- (axis cs:1.9371,1.8829) -- (axis cs:1.9614,1.9849) -- (axis cs:1.986,2.0882) -- (axis cs:1.986,0.01) -- (axis cs:1.99,0.01) -- (axis cs:1.99,0.01) -- (axis cs:2.0127,0.066378) -- (axis cs:2.0357,0.1234) -- (axis cs:2.0589,0.18107) -- (axis cs:2.0824,0.2394) -- (axis cs:2.1061,0.29839) -- (axis cs:2.1302,0.35806) -- (axis cs:2.1545,0.41841) -- (axis cs:2.179,0.47945) -- (axis cs:2.2039,0.54118) -- (axis cs:2.229,0.60362) -- (axis cs:2.2545,0.66677) -- (axis cs:2.2802,0.73064) -- (axis cs:2.3062,0.79523) -- (axis cs:2.3325,0.86057) -- (axis cs:2.3591,0.92665) -- (axis cs:2.386,0.99348) -- (axis cs:2.4132,1.0611) -- (axis cs:2.4408,1.1294) -- (axis cs:2.4686,1.1986) -- (axis cs:2.4968,1.2685) -- (axis cs:2.5252,1.3393) -- (axis cs:2.554,1.4108) -- (axis cs:2.5832,1.4832) -- (axis cs:2.5832,0.01) -- (axis cs:2.5896,0.01) -- (axis cs:2.5896,0.01) -- (axis cs:2.617,0.052949) -- (axis cs:2.6447,0.096354) -- (axis cs:2.6727,0.14022) -- (axis cs:2.7011,0.18455) -- (axis cs:2.7297,0.22935) -- (axis cs:2.7586,0.27462) -- (axis cs:2.7878,0.32037) -- (axis cs:2.8173,0.36661) -- (axis cs:2.8472,0.41334) -- (axis cs:2.8774,0.46056) -- (axis cs:2.9078,0.50828) -- (axis cs:2.9386,0.55651) -- (axis cs:2.9698,0.60525) -- (axis cs:3.0012,0.6545) -- (axis cs:3.033,0.70428) -- (axis cs:3.0652,0.75459) -- (axis cs:3.0976,0.80542) -- (axis cs:3.1304,0.8568) -- (axis cs:3.1636,0.90872) -- (axis cs:3.1971,0.96119) -- (axis cs:3.231,1.0142) -- (axis cs:3.2652,1.0678) -- (axis cs:3.2998,1.122) -- (axis cs:3.2998,0.01) -- (axis cs:3.3095,0.01) -- (axis cs:3.3095,0.01) -- (axis cs:3.3425,0.044214) -- (axis cs:3.3759,0.078771) -- (axis cs:3.4097,0.11367) -- (axis cs:3.4437,0.14892) -- (axis cs:3.4782,0.18452) -- (axis cs:3.5129,0.22048) -- (axis cs:3.548,0.2568) -- (axis cs:3.5835,0.29348) -- (axis cs:3.6193,0.33053) -- (axis cs:3.6554,0.36794) -- (axis cs:3.692,0.40574) -- (axis cs:3.7288,0.4439) -- (axis cs:3.7661,0.48245) -- (axis cs:3.8037,0.52139) -- (axis cs:3.8417,0.56071) -- (axis cs:3.8801,0.60043) -- (axis cs:3.9189,0.64054) -- (axis cs:3.958,0.68106) -- (axis cs:3.9976,0.72198) -- (axis cs:4.0375,0.76331) -- (axis cs:4.0779,0.80505) -- (axis cs:4.1186,0.84721) -- (axis cs:4.1598,0.88979) -- (axis cs:4.1598,0.01) -- (axis cs:4.1739,0.01) -- (axis cs:4.1739,0.01) -- (axis cs:4.2137,0.038224) -- (axis cs:4.2538,0.066718) -- (axis cs:4.2944,0.095482) -- (axis cs:4.3353,0.12452) -- (axis cs:4.3767,0.15384) -- (axis cs:4.4184,0.18343) -- (axis cs:4.4605,0.21331) -- (axis cs:4.503,0.24347) -- (axis cs:4.546,0.27392) -- (axis cs:4.5893,0.30466) -- (axis cs:4.633,0.3357) -- (axis cs:4.6772,0.36703) -- (axis cs:4.7218,0.39865) -- (axis cs:4.7668,0.43058) -- (axis cs:4.8122,0.46282) -- (axis cs:4.8581,0.49536) -- (axis cs:4.9044,0.52821) -- (axis cs:4.9512,0.56137) -- (axis cs:4.9984,0.59485) -- (axis cs:5.046,0.62865) -- (axis cs:5.0941,0.66277) -- (axis cs:5.1427,0.69722) -- (axis cs:5.1917,0.732) -- (axis cs:5.1917,0.01) -- (axis cs:5.2117,0.01) -- (axis cs:5.2117,0.01) -- (axis cs:5.2595,0.033943) -- (axis cs:5.3078,0.058106) -- (axis cs:5.3565,0.08249) -- (axis cs:5.4056,0.1071) -- (axis cs:5.4552,0.13193) -- (axis cs:5.5053,0.15699) -- (axis cs:5.5558,0.18229) -- (axis cs:5.6068,0.20781) -- (axis cs:5.6582,0.23357) -- (axis cs:5.7102,0.25956) -- (axis cs:5.7626,0.2858) -- (axis cs:5.8154,0.31227) -- (axis cs:5.8688,0.33899) -- (axis cs:5.9226,0.36595) -- (axis cs:5.977,0.39316) -- (axis cs:6.0318,0.42062) -- (axis cs:6.0872,0.44833) -- (axis cs:6.143,0.47629) -- (axis cs:6.1994,0.50451) -- (axis cs:6.2563,0.53299) -- (axis cs:6.3137,0.56174) -- (axis cs:6.3716,0.59074) -- (axis cs:6.4301,0.62001) -- (axis cs:6.4301,0.01) -- (axis cs:6.4577,0.01) -- (axis cs:6.4577,0.01) -- (axis cs:6.5151,0.03078) -- (axis cs:6.5731,0.051746) -- (axis cs:6.6315,0.072897) -- (axis cs:6.6905,0.094237) -- (axis cs:6.75,0.11577) -- (axis cs:6.81,0.13749) -- (axis cs:6.8706,0.1594) -- (axis cs:6.9317,0.18151) -- (axis cs:6.9933,0.20382) -- (axis cs:7.0555,0.22632) -- (axis cs:7.1182,0.24902) -- (axis cs:7.1815,0.27193) -- (axis cs:7.2454,0.29504) -- (axis cs:7.3098,0.31836) -- (axis cs:7.3748,0.34188) -- (axis cs:7.4404,0.36561) -- (axis cs:7.5066,0.38955) -- (axis cs:7.5733,0.41371) -- (axis cs:7.6407,0.43808) -- (axis cs:7.7086,0.46267) -- (axis cs:7.7772,0.48747) -- (axis cs:7.8463,0.5125) -- (axis cs:7.9161,0.53775) -- (axis cs:7.9161,0.01) -- (axis cs:7.9536,0.01) -- (axis cs:7.9536,0.01) -- (axis cs:8.0225,0.02838) -- (axis cs:8.092,0.04692) -- (axis cs:8.1621,0.065621) -- (axis cs:8.2329,0.084483) -- (axis cs:8.3042,0.10351) -- (axis cs:8.3762,0.1227) -- (axis cs:8.4487,0.14206) -- (axis cs:8.5219,0.16158) -- (axis cs:8.5958,0.18127) -- (axis cs:8.6703,0.20114) -- (axis cs:8.7454,0.22118) -- (axis cs:8.8212,0.24139) -- (axis cs:8.8976,0.26177) -- (axis cs:8.9747,0.28233) -- (axis cs:9.0525,0.30307) -- (axis cs:9.1309,0.32399) -- (axis cs:9.21,0.34509) -- (axis cs:9.2898,0.36638) -- (axis cs:9.3703,0.38785) -- (axis cs:9.4515,0.4095) -- (axis cs:9.5334,0.43134) -- (axis cs:9.616,0.45337) -- (axis cs:9.6993,0.4756) -- (axis cs:9.6993,0.01) -- (axis cs:9.7494,0.01) -- (axis cs:9.7494,0.01) -- (axis cs:9.832,0.026518) -- (axis cs:9.9154,0.043177) -- (axis cs:9.9995,0.059976) -- (axis cs:10.084,0.076919) -- (axis cs:10.17,0.094004) -- (axis cs:10.256,0.11124) -- (axis cs:10.343,0.12861) -- (axis cs:10.431,0.14614) -- (axis cs:10.519,0.16381) -- (axis cs:10.608,0.18163) -- (axis cs:10.698,0.19961) -- (axis cs:10.789,0.21773) -- (axis cs:10.881,0.23601) -- (axis cs:10.973,0.25445) -- (axis cs:11.066,0.27304) -- (axis cs:11.16,0.29179) -- (axis cs:11.254,0.31069) -- (axis cs:11.35,0.32976) -- (axis cs:11.446,0.34899) -- (axis cs:11.543,0.36838) -- (axis cs:11.641,0.38794) -- (axis cs:11.74,0.40767) -- (axis cs:11.839,0.42756) -- (axis cs:11.839,0.01) -- (axis cs:11.905,0.01) -- (axis cs:11.905,0.01) -- (axis cs:12.004,0.025047) -- (axis cs:12.104,0.040219) -- (axis cs:12.205,0.055517) -- (axis cs:12.307,0.070943) -- (axis cs:12.409,0.086497) -- (axis cs:12.512,0.10218) -- (axis cs:12.617,0.118) -- (axis cs:12.722,0.13394) -- (axis cs:12.828,0.15002) -- (axis cs:12.935,0.16623) -- (axis cs:13.042,0.18258) -- (axis cs:13.151,0.19906) -- (axis cs:13.26,0.21569) -- (axis cs:13.371,0.23245) -- (axis cs:13.482,0.24934) -- (axis cs:13.594,0.26638) -- (axis cs:13.708,0.28357) -- (axis cs:13.822,0.30089) -- (axis cs:13.937,0.31836) -- (axis cs:14.053,0.33598) -- (axis cs:14.17,0.35374) -- (axis cs:14.288,0.37165) -- (axis cs:14.407,0.3897) -- (axis cs:14.407,0.01) -- (axis cs:14.493,0.01) -- (axis cs:14.493,0.01) -- (axis cs:14.612,0.023865) -- (axis cs:14.731,0.037845) -- (axis cs:14.852,0.051939) -- (axis cs:14.974,0.066148) -- (axis cs:15.097,0.080474) -- (axis cs:15.221,0.094918) -- (axis cs:15.346,0.10948) -- (axis cs:15.472,0.12416) -- (axis cs:15.598,0.13896) -- (axis cs:15.726,0.15389) -- (axis cs:15.855,0.16893) -- (axis cs:15.985,0.1841) -- (axis cs:16.117,0.19939) -- (axis cs:16.249,0.21481) -- (axis cs:16.382,0.23036) -- (axis cs:16.516,0.24603) -- (axis cs:16.652,0.26183) -- (axis cs:16.788,0.27776) -- (axis cs:16.926,0.29383) -- (axis cs:17.065,0.31002) -- (axis cs:17.205,0.32635) -- (axis cs:17.346,0.34281) -- (axis cs:17.488,0.3594) -- (axis cs:17.488,0.01) -- (axis cs:17.599,0.01) -- (axis cs:17.599,0.01) -- (axis cs:17.741,0.022905) -- (axis cs:17.885,0.035914) -- (axis cs:18.03,0.049029) -- (axis cs:18.176,0.06225) -- (axis cs:18.323,0.075578) -- (axis cs:18.471,0.089014) -- (axis cs:18.621,0.10256) -- (axis cs:18.772,0.11621) -- (axis cs:18.924,0.12998) -- (axis cs:19.077,0.14385) -- (axis cs:19.232,0.15784) -- (axis cs:19.387,0.17195) -- (axis cs:19.544,0.18616) -- (axis cs:19.703,0.20049) -- (axis cs:19.862,0.21494) -- (axis cs:20.023,0.22951) -- (axis cs:20.185,0.24419) -- (axis cs:20.349,0.25899) -- (axis cs:20.513,0.27391) -- (axis cs:20.68,0.28895) -- (axis cs:20.847,0.30412) -- (axis cs:21.016,0.3194) -- (axis cs:21.186,0.33481) -- (axis cs:21.186,0.01) -- (axis cs:21.327,0.01) -- (axis cs:21.327,0.01) -- (axis cs:21.498,0.022115) -- (axis cs:21.67,0.034327) -- (axis cs:21.844,0.046637) -- (axis cs:22.019,0.059046) -- (axis cs:22.195,0.071554) -- (axis cs:22.373,0.084162) -- (axis cs:22.552,0.096871) -- (axis cs:22.733,0.10968) -- (axis cs:22.915,0.1226) -- (axis cs:23.099,0.13561) -- (axis cs:23.284,0.14873) -- (axis cs:23.47,0.16196) -- (axis cs:23.658,0.17529) -- (axis cs:23.848,0.18873) -- (axis cs:24.039,0.20228) -- (axis cs:24.231,0.21593) -- (axis cs:24.426,0.2297) -- (axis cs:24.621,0.24357) -- (axis cs:24.818,0.25756) -- (axis cs:25.017,0.27166) -- (axis cs:25.218,0.28587) -- (axis cs:25.42,0.30019) -- (axis cs:25.623,0.31463) -- (axis cs:25.623,0.01) -- (axis cs:25.802,0.01) -- (axis cs:25.802,0.01) -- (axis cs:26.007,0.021459) -- (axis cs:26.213,0.03301) -- (axis cs:26.421,0.044652) -- (axis cs:26.631,0.056386) -- (axis cs:26.843,0.068214) -- (axis cs:27.056,0.080135) -- (axis cs:27.27,0.092151) -- (axis cs:27.487,0.10426) -- (axis cs:27.705,0.11647) -- (axis cs:27.925,0.12878) -- (axis cs:28.147,0.14118) -- (axis cs:28.37,0.15368) -- (axis cs:28.595,0.16628) -- (axis cs:28.822,0.17898) -- (axis cs:29.051,0.19178) -- (axis cs:29.282,0.20468) -- (axis cs:29.514,0.21769) -- (axis cs:29.748,0.23079) -- (axis cs:29.985,0.24401) -- (axis cs:30.223,0.25732) -- (axis cs:30.462,0.27075) -- (axis cs:30.704,0.28427) -- (axis cs:30.948,0.29791) -- (axis cs:30.948,0.01) -- (axis cs:31.173,0.01) -- (axis cs:31.173,0.01) -- (axis cs:31.419,0.020911) -- (axis cs:31.666,0.031907) -- (axis cs:31.915,0.042991) -- (axis cs:32.167,0.054161) -- (axis cs:32.42,0.06542) -- (axis cs:32.676,0.076767) -- (axis cs:32.933,0.088204) -- (axis cs:33.192,0.099731) -- (axis cs:33.454,0.11135) -- (axis cs:33.717,0.12306) -- (axis cs:33.983,0.13486) -- (axis cs:34.25,0.14675) -- (axis cs:34.52,0.15874) -- (axis cs:34.792,0.17082) -- (axis cs:35.066,0.183) -- (axis cs:35.342,0.19527) -- (axis cs:35.621,0.20764) -- (axis cs:35.901,0.22011) -- (axis cs:36.184,0.23268) -- (axis cs:36.469,0.24534) -- (axis cs:36.756,0.25811) -- (axis cs:37.046,0.27097) -- (axis cs:37.338,0.28394) -- (axis cs:37.338,0.01) -- (axis cs:37.619,0.01) -- (axis cs:37.619,0.01) -- (axis cs:37.72,0.013567) -- (axis cs:37.821,0.017144) -- (axis cs:37.922,0.020731) -- (axis cs:38.023,0.024327) -- (axis cs:38.124,0.027933) -- (axis cs:38.226,0.031548) -- (axis cs:38.328,0.035173) -- (axis cs:38.431,0.038808) -- (axis cs:38.534,0.042452) -- (axis cs:38.636,0.046107) -- (axis cs:38.74,0.049771) -- (axis cs:38.843,0.053444) -- (axis cs:38.947,0.057128) -- (axis cs:39.051,0.060821) -- (axis cs:39.155,0.064524) -- (axis cs:39.26,0.068238) -- (axis cs:39.365,0.071961) -- (axis cs:39.47,0.075694) -- (axis cs:39.575,0.079437) -- (axis cs:39.681,0.08319) -- (axis cs:39.787,0.086953) -- (axis cs:39.893,0.090726) -- (axis cs:40,0.094509) -- (axis cs:40,0.01) -- (axis cs:40,0.01) -- cycle;
\addplot[testTeal,line width=.95pt] coordinates {(1,5.7177) (1.0031,5.7827) (1.0062,5.8479) (1.0093,5.9133) (1.0124,5.9789) (1.0156,6.0447) (1.0187,6.1108) (1.0218,6.177) (1.025,6.2434) (1.0282,6.31) (1.0314,6.3769) (1.0345,6.4439) (1.0377,6.5112) (1.041,6.5786) (1.0442,6.6463) (1.0474,6.7142) (1.0506,6.7823) (1.0539,6.8506) (1.0572,6.9191) (1.0604,6.9878) (1.0637,7.0567) (1.067,7.1259) (1.0703,7.1952) (1.0736,7.2648) (1.0736,0.01) (1.0746,0.01) (1.0746,0.01) (1.0899,0.16795) (1.1054,0.32816) (1.1212,0.49064) (1.1372,0.65545) (1.1534,0.82261) (1.1699,0.99215) (1.1866,1.1641) (1.2035,1.3385) (1.2206,1.5154) (1.2381,1.6948) (1.2557,1.8768) (1.2736,2.0614) (1.2918,2.2486) (1.3102,2.4385) (1.3289,2.6311) (1.3479,2.8264) (1.3671,3.0245) (1.3866,3.2255) (1.4064,3.4293) (1.4264,3.636) (1.4468,3.8457) (1.4674,4.0583) (1.4883,4.274) (1.4883,0.01) (1.4901,0.01) (1.4901,0.01) (1.5088,0.11752) (1.5278,0.2264) (1.547,0.33664) (1.5664,0.44827) (1.5861,0.5613) (1.606,0.67575) (1.6262,0.79164) (1.6467,0.90899) (1.6674,1.0278) (1.6883,1.1481) (1.7095,1.27) (1.731,1.3933) (1.7528,1.5182) (1.7748,1.6447) (1.7971,1.7728) (1.8197,1.9025) (1.8426,2.0338) (1.8657,2.1667) (1.8892,2.3014) (1.9129,2.4377) (1.937,2.5757) (1.9613,2.7155) (1.986,2.857) (1.986,0.01) (1.9889,0.01) (1.9889,0.01) (2.0116,0.089075) (2.0346,0.16905) (2.0579,0.24995) (2.0814,0.33176) (2.1052,0.41452) (2.1292,0.49822) (2.1536,0.58287) (2.1782,0.6685) (2.2031,0.7551) (2.2283,0.84269) (2.2538,0.93129) (2.2795,1.0209) (2.3056,1.1115) (2.332,1.2032) (2.3586,1.2959) (2.3856,1.3897) (2.4129,1.4845) (2.4404,1.5805) (2.4684,1.6775) (2.4966,1.7756) (2.5251,1.8749) (2.554,1.9753) (2.5832,2.0768) (2.5832,0.01) (2.5877,0.01) (2.5877,0.01) (2.6152,0.071444) (2.6429,0.13354) (2.671,0.1963) (2.6994,0.25972) (2.7281,0.32382) (2.7571,0.38859) (2.7864,0.45406) (2.816,0.52022) (2.8459,0.58709) (2.8762,0.65466) (2.9067,0.72296) (2.9376,0.79198) (2.9688,0.86173) (3.0004,0.93223) (3.0323,1.0035) (3.0645,1.0755) (3.097,1.1482) (3.1299,1.2218) (3.1632,1.2961) (3.1968,1.3712) (3.2308,1.4471) (3.2651,1.5238) (3.2998,1.6014) (3.2998,0.01) (3.3065,0.01) (3.3065,0.01) (3.3397,0.059738) (3.3732,0.10997) (3.407,0.16071) (3.4412,0.21196) (3.4757,0.26373) (3.5106,0.31601) (3.5458,0.36882) (3.5813,0.42216) (3.6173,0.47603) (3.6536,0.53044) (3.6902,0.5854) (3.7272,0.64091) (3.7646,0.69698) (3.8024,0.7536) (3.8405,0.8108) (3.8791,0.86857) (3.918,0.92692) (3.9573,0.98586) (3.997,1.0454) (4.0371,1.1055) (4.0776,1.1662) (4.1185,1.2276) (4.1598,1.2895) (4.1598,0.01) (4.1694,0.01) (4.1694,0.01) (4.2093,0.051547) (4.2497,0.093493) (4.2904,0.13584) (4.3315,0.17859) (4.373,0.22176) (4.4149,0.26533) (4.4572,0.30932) (4.4999,0.35374) (4.543,0.39858) (4.5865,0.44385) (4.6304,0.48955) (4.6748,0.5357) (4.7196,0.58228) (4.7648,0.62931) (4.8105,0.67679) (4.8565,0.72472) (4.9031,0.77312) (4.95,0.82198) (4.9975,0.8713) (5.0453,0.9211) (5.0937,0.97138) (5.1425,1.0221) (5.1917,1.0734) (5.1917,0.01) (5.2052,0.01) (5.2052,0.01) (5.2533,0.045576) (5.3018,0.08148) (5.3507,0.11772) (5.4001,0.15429) (5.4499,0.19119) (5.5002,0.22844) (5.551,0.26603) (5.6023,0.30397) (5.654,0.34226) (5.7062,0.3809) (5.7588,0.4199) (5.812,0.45926) (5.8656,0.49899) (5.9198,0.53908) (5.9744,0.57953) (6.0295,0.62037) (6.0852,0.66158) (6.1414,0.70317) (6.1981,0.74514) (6.2553,0.7875) (6.313,0.83025) (6.3713,0.8734) (6.4301,0.91695) (6.4301,0.01) (6.4487,0.01) (6.4487,0.01) (6.5064,0.041075) (6.5647,0.072429) (6.6234,0.10406) (6.6828,0.13598) (6.7426,0.16818) (6.803,0.20068) (6.8639,0.23346) (6.9253,0.26654) (6.9873,0.29991) (7.0499,0.33358) (7.113,0.36755) (7.1767,0.40183) (7.241,0.43641) (7.3058,0.47131) (7.3712,0.50651) (7.4372,0.54203) (7.5038,0.57787) (7.571,0.61403) (7.6388,0.65052) (7.7072,0.68733) (7.7762,0.72447) (7.8458,0.76194) (7.9161,0.79975) (7.9161,0.01) (7.9412,0.01) (7.9412,0.01) (8.0106,0.037591) (8.0805,0.065422) (8.1511,0.093497) (8.2223,0.12182) (8.2941,0.15038) (8.3665,0.1792) (8.4396,0.20827) (8.5133,0.23759) (8.5876,0.26717) (8.6626,0.29701) (8.7383,0.3271) (8.8146,0.35746) (8.8916,0.38809) (8.9692,0.41898) (9.0476,0.45014) (9.1266,0.48158) (9.2063,0.51328) (9.2867,0.54527) (9.3678,0.57754) (9.4496,0.61008) (9.5321,0.64291) (9.6153,0.67603) (9.6993,0.70944) (9.6993,0.01) (9.7329,0.01) (9.7329,0.01) (9.8161,0.034831) (9.9001,0.059874) (9.9848,0.085131) (10.07,0.1106) (10.156,0.1363) (10.243,0.16221) (10.331,0.18834) (10.419,0.21469) (10.508,0.24128) (10.598,0.26809) (10.689,0.29512) (10.78,0.32239) (10.873,0.3499) (10.966,0.37763) (11.059,0.40561) (11.154,0.43382) (11.249,0.46228) (11.346,0.49098) (11.443,0.51992) (11.54,0.54912) (11.639,0.57856) (11.739,0.60825) (11.839,0.6382) (11.839,0.01) (11.883,0.01) (11.883,0.01) (11.983,0.032603) (12.084,0.055395) (12.186,0.07838) (12.288,0.10156) (12.391,0.12493) (12.496,0.1485) (12.601,0.17227) (12.707,0.19623) (12.813,0.2204) (12.921,0.24477) (13.03,0.26935) (13.139,0.29413) (13.25,0.31912) (13.361,0.34433) (13.474,0.36974) (13.587,0.39537) (13.701,0.42121) (13.816,0.44727) (13.933,0.47355) (14.05,0.50005) (14.168,0.52677) (14.287,0.55372) (14.407,0.58089) (14.407,0.01) (14.465,0.01) (14.465,0.01) (14.585,0.030775) (14.705,0.051722) (14.827,0.072843) (14.95,0.094139) (15.074,0.11561) (15.199,0.13726) (15.325,0.15909) (15.452,0.1811) (15.58,0.20329) (15.709,0.22567) (15.839,0.24823) (15.971,0.27098) (16.103,0.29392) (16.236,0.31705) (16.371,0.34037) (16.507,0.36388) (16.643,0.38759) (16.781,0.41149) (16.921,0.43559) (17.061,0.4599) (17.202,0.4844) (17.345,0.50911) (17.488,0.53402) (17.488,0.01) (17.563,0.01) (17.563,0.01) (17.707,0.029255) (17.852,0.048667) (17.998,0.068238) (18.145,0.087969) (18.294,0.10786) (18.444,0.12792) (18.595,0.14814) (18.747,0.16852) (18.9,0.18908) (19.055,0.2098) (19.211,0.23069) (19.369,0.25175) (19.527,0.27298) (19.687,0.29439) (19.848,0.31597) (20.011,0.33773) (20.175,0.35967) (20.34,0.38179) (20.506,0.40409) (20.674,0.42657) (20.843,0.44923) (21.014,0.47208) (21.186,0.49512) (21.186,0.01) (21.282,0.01) (21.282,0.01) (21.455,0.027975) (21.628,0.046095) (21.804,0.064362) (21.98,0.082777) (22.158,0.10134) (22.338,0.12006) (22.519,0.13892) (22.702,0.15794) (22.886,0.17711) (23.071,0.19644) (23.258,0.21593) (23.446,0.23557) (23.636,0.25537) (23.828,0.27534) (24.021,0.29546) (24.216,0.31575) (24.412,0.3362) (24.61,0.35682) (24.809,0.37761) (25.01,0.39856) (25.213,0.41968) (25.417,0.44098) (25.623,0.46244) (25.623,0.01) (25.746,0.01) (25.746,0.01) (25.953,0.026885) (26.161,0.043906) (26.371,0.061064) (26.583,0.07836) (26.797,0.095794) (27.012,0.11337) (27.229,0.13108) (27.448,0.14894) (27.668,0.16694) (27.891,0.18509) (28.115,0.20338) (28.34,0.22182) (28.568,0.24041) (28.798,0.25915) (29.029,0.27803) (29.262,0.29707) (29.497,0.31626) (29.734,0.33561) (29.973,0.35511) (30.214,0.37477) (30.457,0.39458) (30.701,0.41456) (30.948,0.43469) (30.948,0.01) (31.104,0.01) (31.104,0.01) (31.352,0.02595) (31.602,0.042028) (31.854,0.058233) (32.108,0.074568) (32.364,0.091033) (32.622,0.10763) (32.882,0.12436) (33.144,0.14122) (33.408,0.15822) (33.675,0.17535) (33.943,0.19262) (34.214,0.21002) (34.487,0.22757) (34.762,0.24525) (35.039,0.26308) (35.318,0.28105) (35.6,0.29916) (35.884,0.31742) (36.17,0.33582) (36.458,0.35437) (36.749,0.37306) (37.042,0.39191) (37.338,0.4109) (37.338,0.01) (37.534,0.01) (37.534,0.01) (37.638,0.015294) (37.742,0.020602) (37.847,0.025925) (37.952,0.031263) (38.057,0.036615) (38.162,0.041983) (38.268,0.047365) (38.374,0.052762) (38.48,0.058174) (38.587,0.063601) (38.694,0.069043) (38.801,0.0745) (38.909,0.079973) (39.016,0.08546) (39.124,0.090963) (39.233,0.096481) (39.342,0.10201) (39.45,0.10756) (39.56,0.11313) (39.669,0.11871) (39.779,0.1243) (39.889,0.12991) (40,0.13554)};
\addplot[only marks,mark=*,mark size=2.1pt,black,mark options={draw=white,line width=.3pt}] coordinates {(8,3)};
\end{axis}
\end{tikzpicture}
\endgroup
\caption{Shortage and expiry costs at which the newsvendor target is optimal for a three-period shelf life.}
\label{fig:test-region}
\vspace{4pt}
\begin{minipage}{.98\linewidth}
\SingleSpaced\footnotesize\emph{Notes.} Daily demand has mean five and $h=1$. By Theorem~\ref{thm:exact-target}, the newsvendor target attains the unrestricted optimum precisely in the shaded area, on and below the solid line. Condition~\eqref{eq:inventory-screen} establishes this in the tan region, and only the exact condition of Theorem~\ref{thm:exact-target} does so in the orange band above it. Each drop occurs where the newsvendor quantile $z^*$ rises by one unit. Dots mark the costs $p=8$ and $w=3$ of the benchmark in Section~\ref{sec:numerics}.
\end{minipage}
\end{figure}
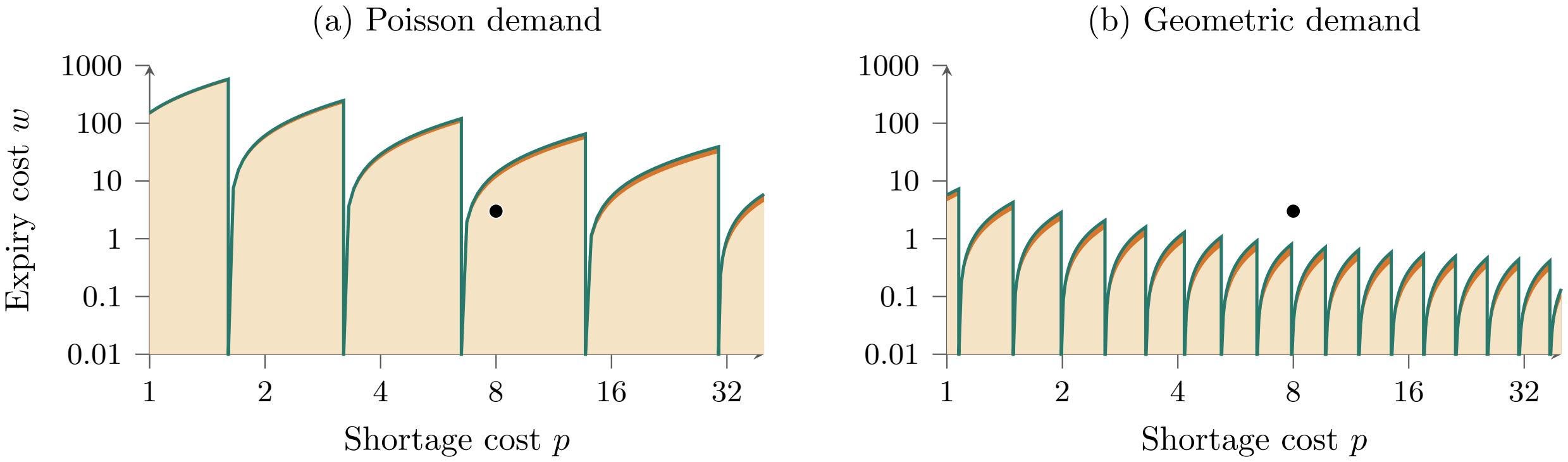

Finally, Figure~\ref{fig:test-region} maps the costs at which the newsvendor target is optimal for Poisson and geometric demand with mean five and a shelf life of three periods. By Theorem~\ref{thm:exact-target}, the largest expiry cost at which the newsvendor target is optimal is the net saving of the last unit, $p-(p+h)\Prb(D<z^*)$, divided by $b(z^*)$. For Poisson and geometric demand, it drops toward zero each time the newsvendor quantile rises by one unit as $p$ grows, because while $z^*$ stays at the same integer, this net saving equals $(p+h)[p/(p+h)-\Prb(D<z^*)]$ and rises with $p$, and just after $z^*$ rises by one, it restarts near zero. Condition~\eqref{eq:inventory-screen} covers most of this region, since for every newsvendor target in the figure, we compute $b(z^*)$ to be at least two thirds of $\Prb(D^{(m)}<z^*)$. At the benchmark costs of Section~\ref{sec:numerics}, Poisson demand satisfies condition~\eqref{eq:inventory-screen}, while geometric demand fails both conditions, so its newsvendor target does not attain the unrestricted optimum.

\subsection{Choosing Among Targets Using On-Hand Inventory}\label{sec:count-levels}

Can a retailer lower its cost by choosing between two targets using only the count already taken for ordering? An example shows that it can, and we then show when it can in general.

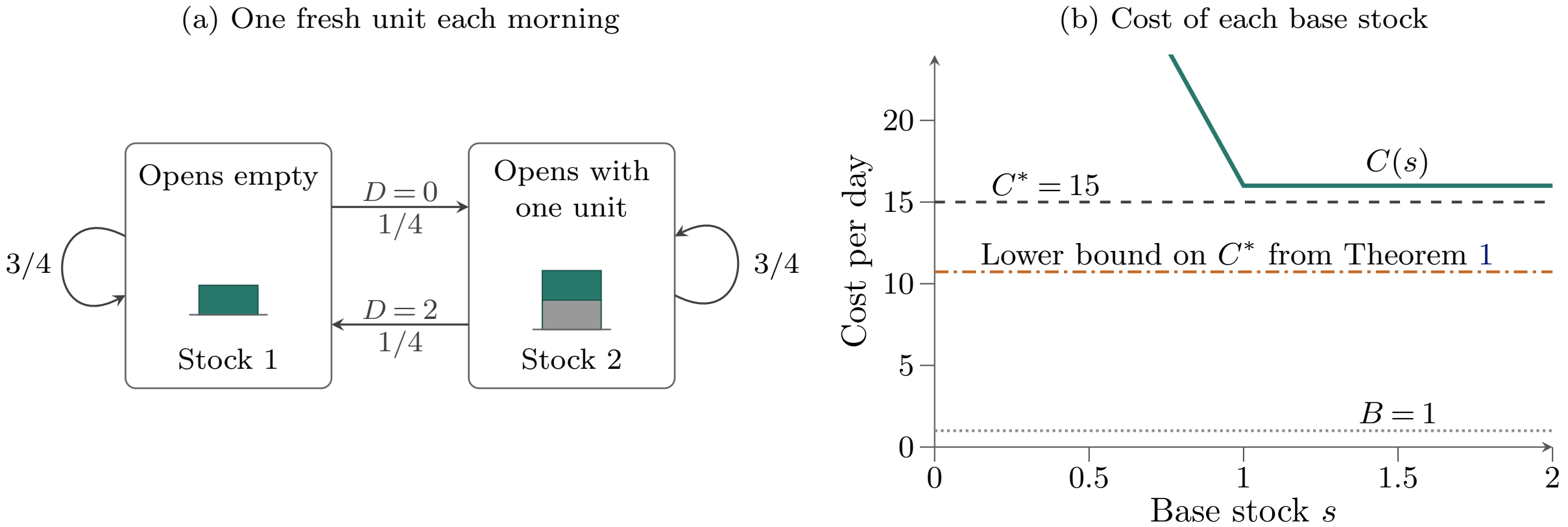
\begin{figure}[t]
\SingleSpaced
\centering
\begingroup
\definecolor{twoTeal}{rgb}{.1567,.4717,.4234}
\definecolor{twoOrange}{rgb}{.8436,.4582,.1704}
\begin{tikzpicture}[x=1cm,y=1cm,font=\fontsize{8.5}{10}\selectfont,>=stealth,inner sep=1.4pt]
\tikzset{unit/.style={draw=twoTeal!75!black,line width=.4pt,minimum width=.6cm,
                      minimum height=.3cm,inner sep=0pt,outer sep=0pt}}
% Panel (a): the two opening states under the one-unit order.
\node at (3.3,5.1) {(a) One fresh unit each morning};
\draw[black!60,line width=.5pt,rounded corners=3pt] (.5,1.35) rectangle (2.6,3.85);
\draw[black!60,line width=.5pt,rounded corners=3pt] (4.0,1.35) rectangle (6.1,3.85);
\node at (1.55,3.5) {Opens empty};
\node at (5.05,3.55) {Opens with};
\node at (5.05,3.2) {one unit};
\node[unit,fill=twoTeal] at (1.55,2.25) {};
\node[unit,fill=black!40] at (5.05,2.1) {};
\node[unit,fill=twoTeal] at (5.05,2.4) {};
\draw[black!60,line width=.45pt] (1.15,2.1)--(1.95,2.1) (4.65,1.95)--(5.45,1.95);
\node at (1.55,1.65) {Stock $1$};
\node at (5.05,1.65) {Stock $2$};
\draw[->,black!75,line width=.6pt] (2.6,3.2)--(4.0,3.2) node[midway,above] {$D=0$} node[midway,below] {$1/4$};
\draw[->,black!75,line width=.6pt] (4.0,2.0)--(2.6,2.0) node[midway,above] {$D=2$} node[midway,below] {$1/4$};
\draw[->,black!75,line width=.6pt] (.5,2.9) .. controls (-.35,3.35) and (-.35,1.85) .. (.5,2.3);
\node[anchor=east] at (-.2,2.6) {$3/4$};
\draw[->,black!75,line width=.6pt] (6.1,2.3) .. controls (6.95,1.85) and (6.95,3.35) .. (6.1,2.9);
\node[anchor=west] at (6.85,2.6) {$3/4$};
% Panel (b): base-stock cost, the optimum, and the lower bound from Theorem 1.
\node at (11.9,5.1) {(b) Cost of each base stock};
\begin{axis}[at={(8.75cm,.75cm)}, scale only axis, width=6.3cm, height=4.0cm,
    xmin=0, xmax=2, ymin=0, ymax=24,
    xtick={0,.5,1,1.5,2}, xticklabels={$0$,$0.5$,$1$,$1.5$,$2$},
    ytick={0,5,10,15,20},
    axis lines=left, axis line style={black!65,thin},
    tick align=outside, tick style={black!65,thin},
    tick label style={font=\footnotesize},
    label style={font=\small},
    xlabel={Base stock $s$}, ylabel={Cost per day}]
\addplot[black!45,densely dotted,line width=.8pt] coordinates {(0,1) (2,1)};
\colorlet{twoLower}{twoOrange!90!black}
\addplot[twoLower,dash pattern=on 4pt off 1.5pt on 1pt off 1.5pt,line width=.8pt]
    coordinates {(0,10.72629) (2,10.72629)};
\addplot[black!75,dashed,line width=.8pt] coordinates {(0,15) (2,15)};
\addplot[twoTeal,line width=1.25pt] coordinates {(0,50) (1,16) (2,16)};
\node[anchor=south,font=\footnotesize] at (axis cs:1.5,16.1) {$C(s)$};
\node[anchor=south,font=\footnotesize] at (axis cs:.36,15.1) {$C^*=15$};
\node[anchor=south,font=\footnotesize] at (axis cs:.98,10.85) {Lower bound on $C^*$ from Theorem~\ref{thm:fixed}};
\node[anchor=south,font=\footnotesize] at (axis cs:1.5,1.1) {$B=1$};
\end{axis}
\end{tikzpicture}
\endgroup
\caption{The example with a two-day shelf life.}
\label{fig:two-day}
\vspace{4pt}
\begin{minipage}{.98\linewidth}
\SingleSpaced\footnotesize\emph{Notes.} Demand $D$ takes values $0,1,2$ with probabilities $(1,2,1)/4$, and $(h,p,w)=(1,50,65)$. In panel (a), the gray unit is carried from the previous day and expires if $D=0$. Each straight arrow gives the demand that moves the store between states and its probability. In panel (b), the base stocks one and two both cost $16$ per day. Given $C_1=16$ and $B=1$, Theorem~\ref{thm:fixed} gives $C^*\ge16-15\xfix=10.726\ldots$, the dash-dotted line, below the optimum of $15$.
\end{minipage}
\end{figure}

\textbf{Two targets for an item with a two-day shelf life.} Take $m=2$, $(h,p,w)=(1,50,65)$, and let demand take values $0,1,2$ with probabilities $(1,2,1)/4$. We show that the base stocks one and two each cost $16$ per day, the lowest cost of any base stock, while ordering one fresh unit each morning costs $15$ per day, the unrestricted optimum, so $C_1/C^*=16/15$ and $C_2=C^*$. The latter policy gives stock one when the store opens empty and stock two when it has one unit left from yesterday, so it uses two targets. Every carried unit has exactly one selling day left, so the count reveals the entire age profile. Switching targets on that count recovers the full saving of one per day. Figure~\ref{fig:two-day} shows the two opening states and the cost of each base stock. Online Appendix~\ref{app:two-day} verifies these costs and proves that ordering one fresh unit every morning is optimal, using a bounded function of the opening carryover to bound the cost of every policy from below.

In general, suppose daily demand is continuous and its density never exceeds a constant $M$. If the shelf life is $m\ge2$ and expiry costs $w>0$ per unit, then two targets strictly improve on the best fixed target if and only if
\begin{equation}\label{eq:count-test}
 \Prb(D<z^*/m)>0.
\end{equation}
The threshold $z^*/m$ is the daily demand needed to sell the newsvendor target $z^*$ in one shelf life. If demand always reaches this threshold, demand over every shelf life is at least $z^*$, so the fixed target $z^*$ incurs no expiry and attains the unrestricted optimum. If demand can fall below it, the retailer can gain by raising the target on mornings with more carryover, because a carried unit can serve today's customers as well as a fresh one but has fewer days left to sell, so older inventory can displace fresh orders by less than one for one. In the two-period model of \citet[Theorem~2]{nahmiaspierskalla1973}, the optimal fresh order falls as carryover increases, yet the total stock after delivery rises \citep[see also][Section~4.1]{chensapra2013}. Under our two-target rule, the fresh order can even rise with carryover. A small increase in carryover can move the morning count across the cutoff, so the target jumps to the higher preset level, and if the shelf is then further below its new target than it was below the old one, the fresh order rises too.

In the two-day example above, the retailer brings an empty shelf up to its target of one by ordering one fresh unit. With one carried unit, the same target calls for no order. That unit must sell or expire today, leaving none of today's stock for tomorrow. Raising the target to two brings in one fresh unit again. Because the carried unit sells first, the fresh unit can still be available tomorrow. Here the target rises by one while the fresh order stays at one.

Among fixed targets, choose a minimizer $s^*\le z^*$ of the average cost $C(s)$, so that $C(s^*)=C_1$. To space the levels, let $D_1,\ldots,D_m$ be independent daily demands, with total $D_1^{(m-1)}$ over the first $m-1$ days, and set
\[
 \beta=p-(p+h)F(s^*),\qquad \bar w=w\Prb(D_1^{(m-1)}\le z^*),\qquad \mathcal H=(p+h+\bar w)M,\qquad \mu=\beta/\mathcal H.
\]
Here $\beta$ measures the marginal reduction in expected holding and shortage cost from raising the best fixed target $s^*$. For $K$ levels, use equally spaced targets $r_j=s^*+2j\mu/(2K-1)$ for $j=0,\ldots,K-1$. The first level is $s^*$. If $\mu=0$, all levels coincide. If $\bar w=0$, use the fixed newsvendor target $z^*$.

\textbf{Choosing among the $K$ targets.} The retailer can prepare its rule $\pi_K$ before operations. For each possible on-hand count $I$, compare the targets using the score
\begin{equation}\label{eq:count-rule}
 \mathcal L_I(r)=g(r)+w\E(r-T_I)^+,\qquad T_I=D_m+\max\{I,D_1^{(m-1)}\}.
\end{equation}
The first term measures holding and shortage cost. The second charges for extra stock when demand over the full lifetime falls short of the target and last-day demand falls short of the fresh order. All targets at count $I$ use the same demand quantity $T_I$. As carryover rises, the extra expiry charge for moving to a higher target falls, while its holding and shortage saving stays the same.

For each step from $r_{j-1}$ to $r_j$, compute the inventory cutoff $\bar I_j=\inf\{I\ge0:\mathcal L_I(r_j)<\mathcal L_I(r_{j-1})\}$, taking $\bar I_j=\infty$ if the higher level never costs less. These cutoffs are ordered, $\bar I_1\le\cdots\le\bar I_{K-1}$. Each morning, count how many cutoffs the on-hand inventory $I$ strictly exceeds. If it exceeds exactly $j$ cutoffs, choose $r_j$ and order $(r_j-I)^+$. Thus, $K$ targets require at most $K-1$ cutoffs. With three targets, for example, the retailer uses $r_0$ through $\bar I_1$, $r_1$ for $\bar I_1<I\le\bar I_2$, and $r_2$ above $\bar I_2$. Coincident cutoffs allow it to skip a level. At an exact tie in~\eqref{eq:count-rule}, the retailer keeps the lower target.

\begin{proposition}[{\mdseries\scshape Savings from Using the On-Hand Count}]\label{prop:count-levels}
Suppose daily demands are i.i.d., nonnegative, have finite mean, and have a bounded density. Let $m\ge2$, $h,p>0$, $w\ge0$, and $\bar w=w\Prb(D_1^{(m-1)}\le z^*)$. Let $\pi_\infty$ choose the smallest minimizer of~\eqref{eq:count-rule} over all targets in $[s^*,z^*]$. Its saving over the best fixed target is at least $G=\Prb(D_1^{(m-1)}\ge z^*)\beta^3/(6\bar w\mathcal H)$ per period when $\bar w>0$. Set $G=0$ when $\bar w=0$. With $K\ge1$ preset targets, the count-based rule $\pi_K$ satisfies
\begin{equation}\label{eq:count-savings}
 C_1-C(\pi_K)\ge\left(1-\frac{1}{(2K-1)^2}\right)G.
\end{equation}
For $w>0$, the two-target rule strictly improves on the best fixed target exactly when~\eqref{eq:count-test} holds, in which case $G>0$. When $\bar w=0$, the fixed target $z^*$ attains the unrestricted optimum.
\end{proposition}

Unlike $\pi_K$, the rule $\pi_\infty$ is not limited to preset targets, as it may choose any target in $[s^*,z^*]$, and $G$ bounds its saving from below. Two targets and one count cutoff guarantee $8/9$ of this bound, and three targets and at most two cutoffs guarantee $24/25$ of it. With the other terms fixed, $G$ is proportional to the cube of the marginal saving $\beta$ from raising the best fixed target. However, the actual saving of $\pi_\infty$ and the extra cost $C_1-C^*$ of the best fixed target can both exceed $G$. Online Appendix~\ref{app:count-proof} proves the decision test and the savings bound for both menus.

Theorem~\ref{thm:fixed} bounds the saving from unrestricted ordering over the best fixed target by $\xfix(C_1-B)$ per period. The two-target rule in~\eqref{eq:count-rule} already saves at least $8G/9$ per period using the on-hand inventory alone. Subtracting this saving gives
\begin{equation}\label{eq:count-remaining}
 0\le C(\pi_2)-C^*\le \xfix(C_1-B)-\frac{8G}{9}.
\end{equation}

With the two-target rule in place, the right-hand side bounds the remaining saving per period from observing all ages and allowing any order quantity. The retailer can compute both terms from the demand distribution, its costs, and the best fixed target without computing $C^*$, so it can judge whether tracking the age of every unit on hand would be worth its added cost.

\section{Choosing Base-Stock Levels with Inventory Age Information}\label{sec:menus}

With more than two days of shelf life, the same on-hand count can represent different age profiles. A retailer that tracks ages can choose a higher target when many units are about to expire.

\textbf{Two targets for an item with a fourteen-day shelf life.} Take $m=14$, $(h,p,w)=(10^{-6},6.8322,1)$, and let demand take values $0,1,2,3,14$ with probabilities $(88,1217,56,33,6)/1400$. The following two-target rule reduces long-run average cost by at least $11.97\%$ relative to the best fixed target. It requests 14 if, for some $j\in\{4,\ldots,13\}$, at least $j$ units on hand have at most $j$ selling days of remaining life, including today, and 13 otherwise. The higher target adds stock when many units on hand are close to expiry, which protects against lost sales after those units expire.

The best fixed target is 14. Since $C_2$ is at most the average cost of the stated rule, comparing that rule with the best fixed target gives $C_1/C_2>1.136$, and hence $C_1/C^*>1.136$. Online Appendix~\ref{app:fourteen-day} verifies the minimizing fixed target and bounds both policies' average costs.

The example gives the saving for one item. How many levels suffice to bring average cost within a prescribed factor of the unrestricted optimum for every demand distribution in the model? Our construction takes the stock a near-optimal policy would choose given the inventory ages and rounds it to a neighboring level. Rounding down can increase lost sales today, and rounding up can increase expiry over the next $m$ periods. We place the levels to keep both rounding costs small. The demand distribution and costs determine their locations, but shelf life alone determines how many levels suffice for a given guarantee, even before any demand data are collected.

\begin{theorem}[{\mdseries\scshape Cost Guarantee with $K$ Base-Stock Levels}]\label{thm:menu}
Suppose daily demands are i.i.d. and nonnegative with finite mean. For every shelf life $m\ge2$, every $K\ge2$, and all costs $h,p>0$ and $w\ge0$, the optimal average cost $C_K$ among policies that observe inventory ages and each period order up to one of at most $K$ levels fixed before operations satisfies
\[
 C_K-B\le \Gamma_K(m)(C^*-B),\quad\text{where}\quad
 \Gamma_K(m)=\frac{m-1}{\omega_K}
       \log\!\left(\frac{m-1}{m-\exp(\omega_K)}\right)\quad\text{and}\quad \omega_K=\frac{\log m}{K}.
\]
\end{theorem}

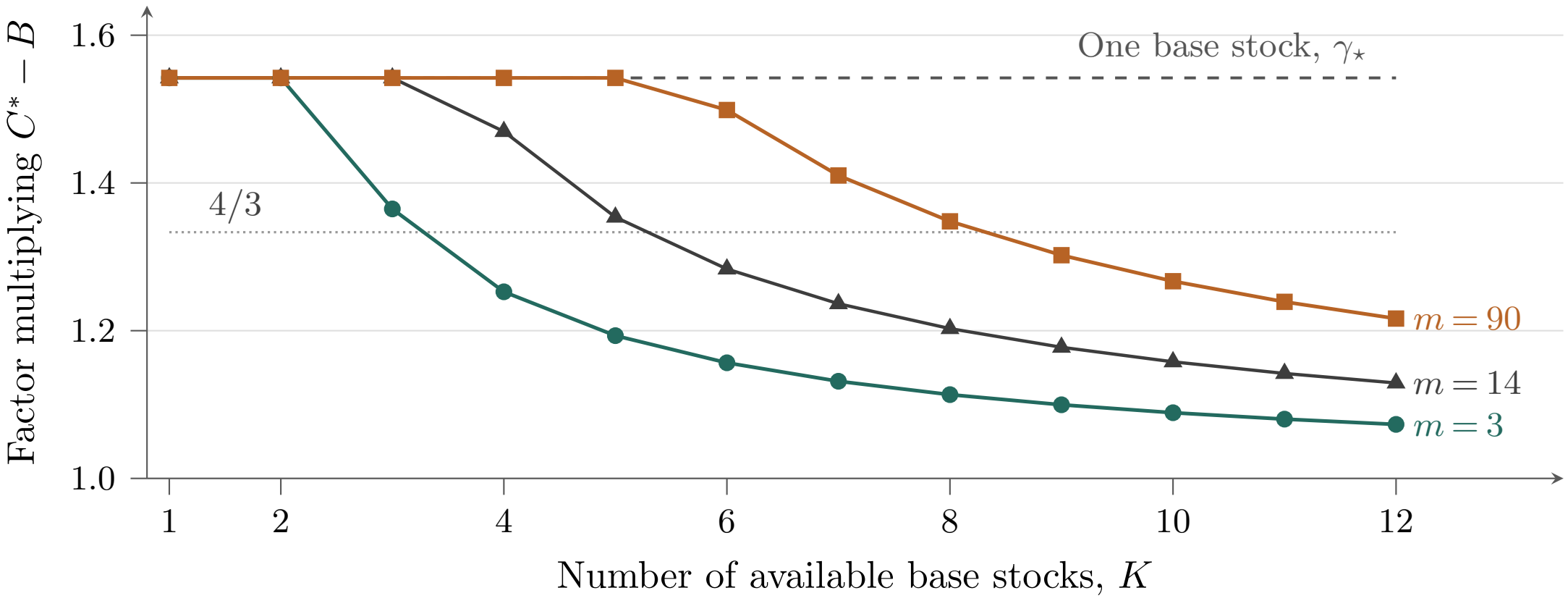
\begin{figure}[htbp]
\SingleSpaced
\centering
\begingroup
\providecolor{owTeal}{rgb}{0.1567,0.4717,0.4234}
\providecolor{owOrange}{rgb}{0.8436,0.4582,0.1704}
\colorlet{menuLimit}{black!67}
\begin{tikzpicture}
\begin{axis}[
    width=.88\linewidth, height=5.9cm,
    axis lines=left, axis line style={black!65,thin},
    xmin=.8, xmax=13.5, ymin=1, ymax=1.64,
    xtick={1,2,4,6,8,10,12},
    ytick={1,1.2,1.4,1.6},
    yticklabels={$1.0$,$1.2$,$1.4$,$1.6$},
    tick align=outside, tick style={black!65,thin},
    tick label style={font=\footnotesize},
    label style={font=\small},
    xlabel={Number of available base stocks, $K$},
    ylabel={Factor multiplying $C^*-B$},
    ymajorgrids, grid style={black!12,thin},
    clip=false,
]
% One target is feasible for every K. The plotted values use the numerical root before rounding.
\addplot[menuLimit,dashed,line width=.75pt,domain=1:12,samples=2]
    {1.54221141974}
    node[pos=.985,above left,font=\footnotesize,inner sep=2pt,yshift=1.5pt]
    {One base stock, $\Rfix$};
\addplot[black!40,densely dotted,line width=.6pt,domain=1:12,samples=2]
    {4/3}
    node[pos=.025,above right,font=\footnotesize,inner sep=2pt,text=black!75]
    {$4/3$};
\addplot[owTeal!88!black,line width=.95pt,mark=*,mark size=1.7pt]
    coordinates {(1,1.5422114197) (2,1.5422114197) (3,1.364836903) (4,1.2526291079) (5,1.1932772058) (6,1.1565264608) (7,1.131525392) (8,1.1134137136) (9,1.0996877562) (10,1.0889262055) (11,1.0802621439) (12,1.0731367133)}
    node[pos=1,right,font=\footnotesize,inner xsep=4pt] {$m=3$};
\addplot[black!76,line width=.85pt,mark=triangle*,mark size=2.0pt]
    coordinates {(1,1.5422114197) (2,1.5422114197) (3,1.5422114197) (4,1.4696362412) (5,1.3536998202) (6,1.2835172009) (7,1.2365134058) (8,1.2028502075) (9,1.1775612053) (10,1.157870721) (11,1.1421066966) (12,1.1292021349)}
    node[pos=1,right,font=\footnotesize,inner xsep=4pt] {$m=14$};
\addplot[owOrange!85!black,line width=.95pt,mark=square*,mark size=1.65pt]
    coordinates {(1,1.5422114197) (2,1.5422114197) (3,1.5422114197) (4,1.5422114197) (5,1.5422114197) (6,1.498730996) (7,1.410102122) (8,1.3480279088) (9,1.3021790081) (10,1.2669522377) (11,1.239051107) (12,1.2164120243)}
    node[pos=1,right,font=\footnotesize,inner xsep=4pt] {$m=90$};
\end{axis}
\end{tikzpicture}
\endgroup
\caption{Cost guarantees for one to twelve base-stock levels.}
\label{fig:menu-guarantee}
\vspace{4pt}
\begin{minipage}{.98\linewidth}
\SingleSpaced\footnotesize\emph{Notes.} At $K=1$, each curve equals the base-stock factor $\Rfix$. For $K\ge2$, the curves show $\min\{\Rfix,\Gamma_K(m)\}$, since a policy with at most $K$ levels can use a single base stock. The initial flat portions overlap. Each plotted factor bounds $C_K-B$ relative to $C^*-B$. For shelf lives of 3, 14, and 90 periods, 4, 6, and 9 targets, respectively, suffice for a $4/3$ guarantee, and Table~\ref{tab:counts} gives counts for 7 and 30 periods and a $6/5$ guarantee.
\end{minipage}
\end{figure}

Since $B\ge0$, the theorem also gives $C_K\le \Gamma_K(m)C^*$, so $\Gamma_K(m)$ bounds the cost ratio $C_K/C^*$. Figure~\ref{fig:menu-guarantee} shows how the guarantee improves with more base-stock levels. The bound first falls below $4/3$ at four levels for a three-period shelf life, six for fourteen periods, and nine for ninety.

% Requires TikZ and pgfplots (compat=1.13 or later).

\textbf{Placing and using the levels.} Write $g_0(y)=g(y)-B$ for mismatch cost above the newsvendor minimum and $\ell_m(y)=w\E(y-D^{(m)})^+$ for the expected expiry charge on stock above lifetime demand. If either $z^*=0$ or $\ell_m(z^*)=0$, the fixed target $z^*$ is optimal, so use it every period. Otherwise, space $K$ target levels equally on the scale
\[
 \log\kappa(y)=\log\!\left(1+(m-1)\frac{\ell_m(y)}{mg_0(y)+\ell_m(y)}\right),\qquad 0\le y\le z^*.
\]
On this scale, rounding $y$ to the cheaper neighboring level costs at most a given multiple of $g_0(y)+\ell_m(y)/m$ if any level lies in an interval around $\log\kappa(y)$ whose length depends only on the multiple, because the neighboring level on that side of $y$ then lies in the interval as well. Spacing the levels $\omega_K$ apart on this scale fixes them up to a shift, set by an offset $U_{\rm age}\in(0,\omega_K)$, the scale value of the lowest level. Given the offset, choose the smallest target $s_j^{\rm age}$ satisfying $\log\kappa(s_j^{\rm age})=U_{\rm age}+j\omega_K$ for $j=0,\ldots,K-1$. The existence proof averages the rounding cost over an offset drawn uniformly from $(0,\omega_K)$ before operations, so some offset does at least as well as this average.

Each period, use the realized demand history, which includes lost demand, to track the inventory of a nearly optimal reference policy and the stock $y$ it would make available. Compare the neighboring targets below and above $y$. Rounding down to $s$ has allowance $g_0(s)-g_0(y)$, the extra mismatch cost today, while rounding up to $s$ has allowance $\ell_m(s)-\ell_m(y)$, the extra expiry charge over $m$ periods. Request the neighbor with the smaller allowance, using the only neighbor if $y$ lies outside the menu and requesting $y$ if it is already a level. The retailer then orders up to the requested level from its own units on hand, which can differ from the reference policy's inventory. In the existence proof, the reference shelf follows a stationary policy that costs nearly as little as the unrestricted optimum, and the offset stays fixed. However, computing the reference policy can require solving the full inventory problem. Online Appendix~\ref{app:age-menu} proves Theorem~\ref{thm:menu}.

In the proof, $\Gamma_K(m)-1$ is the mean over $[0,\omega_K]$ of an increasing convex function, zero at zero, so for $K\ge2$, doubling the menu at least halves $\Gamma_K(m)-1$, the bound on the extra cost $C_K-C^*$ relative to $C^*-B$: $\Gamma_{2K}(m)-1\le[\Gamma_K(m)-1]/2$. Successive reductions in the factor also decrease weakly with $K$, and for fixed $m$,
\[
 \lim_{K\to\infty}K\,[\Gamma_K(m)-1]=\frac{m\log m}{2(m-1)}.
\]
Figure~\ref{fig:menu-guarantee} plots the smaller of $\Rfix$ and $\Gamma_K(m)$. The bound $\Gamma_K(m)$ exceeds $\Rfix$ with two levels for a three-period shelf life, with two or three for fourteen periods, and with two to five for ninety, where the plotted guarantee stays at the one-base-stock factor $\Rfix$. For an individual item, the saving $C_K-C_{K+1}$ depends on how often the extra level is used and how much it saves per use.

By a chord bound on that convex function, Theorem~\ref{thm:menu} attains a cost factor $1+\epsilon_{\rm rel}$ whenever
\[
 K\ge\frac{\log m}{\log\{m(1+2\epsilon_{\rm rel})/(m+2\epsilon_{\rm rel})\}}.
\]
In particular, $\lceil3\log(m)/\epsilon_{\rm rel}\rceil$ levels suffice for $m\ge2$ and $0<\epsilon_{\rm rel}\le1$. For a fixed cost guarantee, this sufficient number of levels grows at most logarithmically with shelf life. Table~\ref{tab:counts} illustrates this slow growth with the smallest $K$ for which Theorem~\ref{thm:menu} attains the factors $4/3$ and $6/5$. These counts hold for every demand distribution and cost vector, so an individual retailer may need fewer levels. Online Appendix~\ref{app:age-menu} shows that $\Gamma_K(1/\lambda_m)$ and $\Gamma_K((p+h)/h)$ can replace $\Gamma_K(m)$ in Theorem~\ref{thm:menu}, where $1/\lambda_m=1+\rho+\cdots+\rho^{m-1}$, so for a given ratio $p/h$, the sufficient number of levels stays bounded as shelf life grows: at $p/h=8$, five levels suffice for the factor $4/3$ at every shelf life.

\begin{table}[htbp]
\SingleSpaced
\centering
\caption{Number of base-stock levels sufficient for the cost guarantees $4/3$ and $6/5$}
\label{tab:counts}
\footnotesize\setlength{\tabcolsep}{9pt}
\begin{tabular}{@{}lrrrrr@{}}
\toprule
Shelf life (periods) & 3 & 7 & 14 & 30 & 90\\
\midrule
Levels for a $4/3$ guarantee & 4 & 5 & 6 & 7 & 9\\
Levels for a $6/5$ guarantee & 5 & 7 & 9 & 10 & 13\\
\bottomrule
\end{tabular}
\end{table}

\section{Numerical Study}\label{sec:numerics}

How much can a retailer save by varying its target? At the benchmark costs $(h,p,w)=(1,8,3)$ and three-day shelf life of \citet[Table~3]{bu2023}, the best fixed target costs only $0.014\%$ more than unrestricted ordering on average across 1,000 grocery series fitted on an integer grid. It is exactly optimal for 935 series on the grid but for only 50 when we fit a density to the same data (Section~\ref{sec:num-count}). We then examine how the retailer sets one target, what it gains by switching on the morning count, and how much more it can gain with several levels chosen using inventory ages.

\subsection{Benchmarks and Grocery Demand}\label{sec:scaled-retail}

We start with the benchmark instances themselves, which have no purchase cost and either Poisson or geometric daily demand with mean five. With Poisson demand, condition~\eqref{eq:inventory-screen} establishes, without any inventory simulation, that the fixed target eight is optimal, with daily cost $4.16674$. With geometric demand on the nonnegative integers, the best fixed target is ten and costs $14.34259$. Choosing between nine and ten using inventory ages costs $14.27145$, compared with $14.26588$ under unrestricted ordering. Two levels recover $92.7\%$ of the one-target gap, a saving of $0.496\%$ of operating cost. The published simulation reports one-target gaps of $0.08\%$ and $0.75\%$ on these two benchmarks, whereas our average-cost calculations give $0.000\%$ and $0.538\%$.

For the grocery study, we use Dingdong's FreshRetailNet-50K training release, which records normalized hourly sales and stockout flags for 90 days from March 28 to June 25, 2024 \citep{wang2025fresh}. Before examining any sales, we randomize the sequence of the series and use the first 72 for sensitivity checks at the benchmark's shelf life $m=3$ and costs $(h,p,w)=(1,8,3)$. For the next 1,000 series, covering 564 stores, 308 products, and 18 cities, we pair each shelf life of two, three, or five days with each expiry cost of 1, 3, 8, or 24, keeping $h=1$ and $p=8$. Only demand comes from the data, so the inventory ages and expiry follow from the assumed shelf lives.

We estimate demand during stockouts from in-stock sales in the first 63 days for the same product, store and hour, accounting for weekends and promotions, then sum over the day. We divide all daily demands of a series by one constant, chosen so that their mean over the first 63 days is five, as in the benchmark, and round them to the nearest integer. As the data record normalized sales, a unit is not an item, and orders need not be whole units. For each series, the first 63 of these values, each with probability 1/63, then form an empirical distribution, which we call the fitted distribution. The tables report two separate tests, labeled fitted and held out. First, we compare long-run average costs when each day's demand is an independent draw from the fitted distribution. In addition, we hold out the last 27 days to test the policies on demand not used to fit them. On those days, we run each policy, chosen under the fitted distribution, on the actual sequence of daily demands, estimated, divided, and rounded in the same way, starting with no inventory and charging costs through the last day. Each percentage in the tables is first computed for each series and then averaged across the series with equal weights. Online Appendix~\ref{app:retail-details} reports sensitivity to the stockout estimates, the grid resolution, and the expiry cost.

\subsection{Choosing One Fixed Target}\label{sec:num-fixed}

When is it worth computing anything beyond the newsvendor target $z^*$? At the benchmark costs and three-day shelf life, with demand estimated as in Section~\ref{sec:scaled-retail}, the distribution-only condition~\eqref{eq:inventory-screen} certifies that $z^*$ is optimal for 68 of the first 72 series. Table~\ref{tab:retail} also reports six variations of this baseline. Three change how demand during stockouts is estimated, two halve or quarter the grid spacing, and one raises the expiry cost from 3 to 8. With 63 fitted values, $z^*$ is the 56th smallest on any grid, so its last unit's net saving is at least $1/7$.\footnote{Each of the 63 fitted values has probability $1/63$, and $p/(p+h)=8/9=56/63$, so $z^*$ is the 56th smallest value, ${\Prb(D<z^*)\le55/63}$, and the last unit's net saving is $p-(p+h)\Prb(D<z^*)\ge8-9\times55/63=8-55/7=1/7$.} Across all seven specifications, which give ${7\times72=504}$ cases, condition~\eqref{eq:inventory-screen} certifies 435. For the other 69 cases, the exact condition in Theorem~\ref{thm:exact-target}, which also requires the fraction $b(z^*)$ of days with expiry under $z^*$, shows that $z^*$ is optimal in 14 and not optimal in 55. In each of these 55, the computed costs show that the best fixed target costs $0.002\%$ to $0.88\%$ more than the unrestricted optimum. Thus, condition~\eqref{eq:inventory-screen}, which needs no inventory simulation, certifies most cases, and computing $b(z^*)$ decides each remaining case.

\begin{table}[htbp]
\SingleSpaced\centering
\caption{Mean extra cost of one fixed target relative to the unrestricted optimum}
\label{tab:fixed-methods}
\small\setlength{\tabcolsep}{7pt}
\begin{tabular}{@{}lrrrrr@{}}
\toprule
 & Newsvendor & One lifetime & Adjusted & Four lifetimes & Best fixed\\
Shelf life & $z^*$ & $s_0$ & $s_{\rm adj}$ & $L=4m$ & target\\
\midrule
Two days   & 37.745\% & 0.765\% & 0.875\% & 0.353\% & 0.347\%\\
Three days & 3.973\% & 0.345\% & 0.567\% & 0.128\% & 0.124\%\\
Five days  & 0.109\% & 0.040\% & 0.026\% & 0.008\% & 0.008\%\\
\midrule
All settings & 4.464\% & 0.255\% & 0.171\% & 0.073\% & 0.070\%\\
\bottomrule
\end{tabular}\par\vspace{4pt}
\begin{minipage}{.98\linewidth}
\footnotesize\emph{Notes.} The first three rows use the same 1,000 fitted distributions at $w=24$. The last row pools all 12,000 problems across three shelf lives and four expiry costs. Each entry averages $100(C(s)-C^*)/C^*$ for the indicated target. The one-lifetime block target is $s_0$ from Proposition~\ref{prop:additive-target}. The adjusted target uses the same lifetime demand with weight $\lambda_m$ in~\eqref{eq:weighted-target}. The four-lifetime target minimizes~\eqref{eq:fixed-block-objective}.
\end{minipage}
\end{table}

At the largest expiry charge, ignoring expiry when choosing stock is costly for a two-day item. The newsvendor target costs $37.745\%$ more than unrestricted ordering on average, while the best fixed target costs only $0.347\%$ more (Table~\ref{tab:fixed-methods}). A well-chosen fixed target thus removes almost all of the newsvendor target's extra cost, and even the one-lifetime target $s_0$ reduces it to $0.765\%$. For two and three days at this expiry cost, charging the full surplus does better than using the adjusted weight. For five days, the adjustment reduces the extra cost from $0.040\%$ to $0.026\%$.

Across all 12,000 problems, minimizing the block objective over four lifetimes selects the best fixed target in 11,861 cases. The adjusted target matches the best fixed target in 11,382 cases using only the distributions of daily and lifetime demand. It lowers the newsvendor target in 2,115 cases and reduces cost in every one. On average, the adjustment reduces the extra cost from $4.464\%$ to $0.171\%$, and the four-lifetime target reduces it to $0.073\%$, close to the best fixed target's $0.070\%$.

Under the fitted distributions, the saving from unrestricted ordering over the best fixed target stays far below the worst-case bounds of Section~\ref{sec:fixed}. Of the 12,000 problems, 10,411 have ${C_1-B>10^{-8}}$. Among these, the largest fraction $(C_1-C^*)/(C_1-B)$ of this excess cost that unrestricted ordering recovers is $5.28\%$, compared with the $35.16\%$ bound in Theorem~\ref{thm:fixed}. Across all 12,000 problems, the largest ratio $C_1/C^*$ is $1.020$ when rounded to three decimal places.

\subsection{Adjusting the Target to On-Hand Inventory}\label{sec:num-count}

Proposition~\ref{prop:count-levels} uses only the total inventory on hand before ordering. We test three of its rules on the same 1,000 series. Each morning, all three choose the target with the lowest score~\eqref{eq:count-rule} at that day's on-hand inventory, but from different sets of levels: two preset levels, three preset levels, or any level in $[s^*,z^*]$. Proposition~\ref{prop:count-levels} assumes a bounded demand density, whereas the fitted distribution of Section~\ref{sec:scaled-retail} takes only integer values. In this subsection only, we therefore replace each of its 63 values $d$ by a uniform distribution on $[d-1/2,d+1/2]$, the interval of rescaled demands that round to $d$, or on $[0,1/2]$ when $d=0$. Giving each probability 1/63 yields a histogram of the 63 values, whose density we call the fitted density. We compute the best fixed target $s^*$ of Proposition~\ref{prop:count-levels} numerically under the fitted density, using 65,536 simulated demands to estimate expiry and computing the expected holding and shortage cost exactly. Each rule's lowest level is this $s^*$, and the preset levels above it are spaced as Proposition~\ref{prop:count-levels} prescribes. The levels are generally fractional, as are the demands under the fitted density, so all three rules may order fractional quantities. Table~\ref{tab:count-replay} reports each rule's saving relative to this computed $s^*$, which may cost slightly more than the exact minimizer that Proposition~\ref{prop:count-levels} assumes. The positive-saving test~\eqref{eq:count-test} holds for all 1,000 fitted densities at two days, for 950 at three days, and for 775 at five days.

Matching the three-day results series by series, 885 of the 935 series for which the fixed target is optimal on the integer grid admit a strict saving from switching targets under the fitted density. Theorem~\ref{thm:exact-target} and Proposition~\ref{prop:count-levels} explain why the classification can change. The fitted distribution has an atom at the newsvendor target, so the shortage cost saved by its last unit can cover both holding and expiry costs, whereas under a density this saving, net of holding cost, is zero. The extra cost of the best fixed target over unrestricted ordering is small under both fits: in the same setting, it averages $0.014\%$ on the integer grid, as the opening paragraph of Section~\ref{sec:numerics} reports, and $0.022\%$ under the fitted density, which Online Appendix~\ref{app:retail-computation} computes on grids of $1/32$ unit.

\begin{table}[htbp]
\SingleSpaced\centering
\caption{Mean savings from choosing a target using on-hand inventory, $w=24$}
\label{tab:count-replay}
\footnotesize\setlength{\tabcolsep}{7pt}
\begin{tabular}{@{}lrrr rrr@{}}
\toprule
& \multicolumn{3}{c}{Fitted i.i.d.\ demand} & \multicolumn{3}{c}{Held-out demand}\\
\cmidrule(lr){2-4}\cmidrule(l){5-7}
Shelf life & Two levels & Three levels & Any level & Two levels & Three levels & Any level\\
\midrule
Two days    & 0.226\% & 0.258\% & 0.391\% & $-0.165\%$ & $-0.209\%$ & $-0.292\%$\\
Three days  & 0.043\% & 0.048\% & 0.079\% & $-0.060\%$ & $-0.069\%$ & $-0.151\%$\\
Five days   & 0.001\% & 0.001\% & 0.003\% & $-0.004\%$ & $-0.005\%$ & $-0.019\%$\\
\bottomrule
\end{tabular}\par\vspace{4pt}
\begin{minipage}{.98\linewidth}
\footnotesize\emph{Notes.} Positive values favor adjustment over the fixed target $s^*$. Savings in the fitted test use eight common demand paths per series, each scored for 4,096 dates after 256 warmup dates. Held-out savings use the 27 held-out daily demands in their observed sequence, with no density fit. In both tests, the rules use only pre-order inventory.
\end{minipage}
\end{table}

In the fitted test, which draws each day's demand from the fitted density, one fixed target is nearly as good as adjusting the target to the on-hand inventory. With a two-day shelf life and the largest expiry cost, $w=24$, allowing any level in $[s^*,z^*]$ lowers the long-run average cost by only about $0.39\%$, and two or three preset levels lower it by about $0.23\%$ or $0.26\%$ (Table~\ref{tab:count-replay}). With a three-day shelf life, all three savings are below $0.08\%$, and with five days, at most about $0.003\%$.\footnote{Proposition~\ref{prop:count-levels} ensures that two and three levels save at least $8/9$ and $24/25$ of $G$, a lower bound on the saving from allowing any level in $[s^*,z^*]$. This guarantee is loose here: with a two-day shelf life and $w=24$, the mean of $G$ across series is only about $0.01\%$ of the mean daily cost of the fixed target $s^*$, whereas the three rules lower that cost by about $0.23\%$ to $0.39\%$ on average. Nor does Proposition~\ref{prop:count-levels} ensure these shares of the actual saving from allowing any level: two and three preset levels achieve only about $58\%$ and $66\%$ of that saving in this setting.}

The ranking reverses on the 27 held-out days of each series. With a two-day life, two levels raise mean cost by $0.165\%$ and allowing any level by $0.292\%$. Across these series, $13.8\%$ save at least $0.5\%$ with two levels, while $15.4\%$ lose at least that much. To check whether the short horizon or the empty starting shelf causes this reversal, we simulate 128 separate 27-day paths per series from the fitted density, each starting empty. On these paths, two levels lower mean cost by $0.268\%$ and allowing any level by $0.461\%$, so neither the short horizon nor the empty start explains the reversal. As the guarantee applies only to the known i.i.d.\ distribution, how well the estimated distribution describes subsequent sales matters even when the retailer implements the same decision rule.

\subsection{Choosing Among Multiple Targets Using Inventory Ages}\label{sec:num-ages}

We return to the discrete fitted distributions so that we can compute the unrestricted optimum. We first give the retailer at most $K$ integer-grid targets and optimize both the levels and the daily choice using the full age profile. For each $K$, we evaluate every possible set of $K$ integer targets between zero and the newsvendor cap, and for each set we optimize the daily choice among its targets by solving the average-cost dynamic program over age profiles. A larger menu replaces the best smaller one only if it lowers the cost by more than $10^{-8}$ per day, and the search stops once a menu attains the unrestricted optimum within this tolerance, since no menu can do better. We then evaluate the distinct construction in Section~\ref{sec:menus}. This construction places fractional levels on the prescribed scale and tracks a reference shelf, a virtual copy of the store that follows the unrestricted optimal policy and faces the same realized demand each day as the physical shelf. Each day, the retailer rounds the reference shelf's stock to the adjacent level with the smaller allowance and orders against its own on-hand inventory. The retailer chooses a single offset before operations from 32 equally spaced candidates by minimizing the reference shelf's long-run average allowance. Online Appendix~\ref{app:grid-methods} gives the computational details and numerical tolerances.

\begin{table}[htbp]
\SingleSpaced\centering
\caption{Mean extra cost of age-dependent menus relative to the unrestricted optimum, $w=24$}
\label{tab:age-menus}
\footnotesize\setlength{\tabcolsep}{9pt}
\begin{tabular}{@{}lrrrr rrr@{}}
\toprule
& \multicolumn{4}{c}{Best menu on the demand grid} & \multicolumn{3}{c}{Section~\ref{sec:menus} spacing and rounding}\\
\cmidrule(lr){2-5}\cmidrule(l){6-8}
Shelf life & $K=1$ & $K=2$ & $K=3$ & $K=4$ & $K=2$ & $K=3$ & $K=4$\\
\midrule
Two days   & 0.3473\% & 0.0035\% & 0.0000\% & 0.0000\% & 0.4235\% & 0.1939\% & 0.1530\%\\
Three days & 0.1240\% & 0.0029\% & 0.0001\% & 0.0000\% & 0.1261\% & 0.0693\% & 0.0527\%\\
Five days  & 0.0077\% & 0.0010\% & 0.0002\% & 0.0000\% & 0.0066\% & 0.0032\% & 0.0028\%\\
\bottomrule
\end{tabular}\par\vspace{4pt}
\begin{minipage}{.98\linewidth}
\footnotesize\emph{Notes.} Each row averages 1,000 series. Grid-menu costs come from average-cost optimization. A displayed zero can reflect rounding. The prescribed menus use fractional targets. We estimate their costs on 12 paired paths, each with 96 warmup and 2,048 scored dates. Monte Carlo standard errors are at most 0.0025 percentage points.
\end{minipage}
\end{table}

In the two-day case, the best pair of grid targets leaves a mean extra cost of only $0.0035\%$, yet 73 series still benefit from a third level. Three levels match the unrestricted optimum to within $10^{-8}$ per day for all 1,000 two-day series. With a three-day life, the numbers of series for which the best menu does so are 894, 987 and 999 as $K$ rises from two to four. With two targets, the prescribed spacing has a mean extra cost of $0.424\%$ for two-day items, larger even than the $0.347\%$ of the best fixed target, because it devotes its levels to approximating the reference policy and need not retain the best fixed target, which a retailer free to choose \emph{at most} two levels can always keep. A third level more than halves this extra cost to $0.194\%$, and a fourth reduces it to $0.153\%$.

For $m=3$ and $K=2,3,4$, Theorem~\ref{thm:menu} gives factors of approximately $1.659$, $1.365$ and $1.253$, respectively, for the cost above $B$. Using the reference shelf's expected rounding allowance gives upper bounds of $1.192$, $1.111$ and $1.087$, respectively, across the series with $C^*-B>10^{-8}$. These comparisons use the same centered cost, the cost above $B$, as the theorem, whereas the percentages in Table~\ref{tab:age-menus} use the unrestricted optimum $C^*$ as the benchmark and are usually much smaller.

Under the fitted distribution, more levels do not raise the cost of the optimized grid menus. On held-out dates, however, the best two-, three- and four-level grid menus for the two-day items raise mean cost over the best fixed target by $0.960\%$, $1.024\%$ and $1.024\%$, respectively. For the prescribed spacing, the corresponding increases are $0.779\%$, $1.019\%$ and $0.911\%$. The policy attaining the unrestricted optimum also raises mean held-out cost, by $1.030\%$. That policy minimizes expected cost only under the fitted distribution, so even its ordering decisions can perform worse than a fixed target on subsequent dates. Section~\ref{sec:num-count} finds the same reversal for the rules that use only on-hand inventory, whose held-out cost increases for two-day items are smaller, at most $0.292\%$. Section~\ref{sec:num-count} fits a continuous density and this subsection fits a discrete distribution, so this difference in size reflects the two demand specifications as well as the information each rule uses.

\section{Concluding Remarks}\label{sec:conclusion}

A retailer can protect itself against much of the cost of perishability by choosing one base-stock level carefully. With only the best base stock, the retailer's cost above the one-period newsvendor cost exceeds that of the unrestricted optimum by at most $54.23\%$. By running the store backward on simulated clearing cycles, the retailer can also compute a base stock whose cost, in expectation over the simulated demands, is at most $1.543$ times the unrestricted optimum, without the stationary distribution of inventory ages, which becomes harder to compute as shelf life grows. For fixed positive unit costs, we identify the leading term of the best fixed target's largest relative extra cost as shelf life grows. A retailer can match that term by ordering up to an adjusted target every period, which it computes once from the distributions of demand over one day and over one shelf life. The smallest factor valid for every shelf life and cost vector remains open, but it exceeds $1.136$.

When the retailer can use inventory ages to choose among preset levels, finitely many levels suffice for any desired accuracy. For two or more levels, doubling the menu at least halves our bound on its extra cost over the optimum. For items with a shelf life of at least two periods, bounded demand density, and positive expiry cost, Section~\ref{sec:count-levels} gives a test for when two levels chosen by the on-hand count strictly improve the best fixed target. Inequality~\eqref{eq:count-remaining} then bounds what unrestricted ordering could still save. Finding a comparably simple rule with a uniform $4/3$ guarantee against the unrestricted optimum for arbitrary i.i.d.\ demand, costs, and shelf life remains open, because although Theorem~\ref{thm:menu} gives enough levels for this guarantee, choosing among them each day requires a near-optimal reference policy, which in turn can require solving the full inventory problem.

The grocery experiments show that the size of the extra cost of a fixed target matters more than whether the target is exactly optimal. With a three-day shelf life at the benchmark costs, the best fixed target attains the unrestricted optimum for 935 of the 1,000 series on the integer grid but for only 50 when we fit a density instead, whereas its extra cost averages only $0.014\%$ on the integer grid, including the 935 series at zero, and $0.022\%$ under the density, leaving little for a more flexible policy to recover. On the integer grid, three targets chosen using inventory ages numerically attain the unrestricted optimum for all 1,000 two-day series at the largest expiry cost. Yet even the policy attaining the unrestricted optimum raises average cost on the following 27 days relative to keeping the best fixed target. The rules of Section~\ref{sec:num-count}, which adjust the target to the on-hand inventory and are chosen under a fitted density, likewise raise cost on those days. Better demand estimates may therefore matter more for deployment than the option to add a fourth target.

Immediate replenishment matters as well, because a base stock can then restore the same stock every day. A base stock $s$ therefore has average cost $g(s)+wW(s)$, and the proof of Theorem~\ref{thm:fixed} compares an adaptive policy with base stocks set on the same demands in reverse order. With a positive lead time, the stock on hand when an order arrives depends on demand during the lead time, so the stock under a base stock can vary \citep{bu2026lead}. The newsvendor cost $B$ remains a lower bound, because each day's stock is still set before that day's demand, but the cost of a base stock need not be $g(s)+wW(s)$. \citet{chao2018} give an approximation algorithm with a worst-case guarantee for perishable systems with positive lead times and finite order capacities. \citet{bu2026lead} compare the best base stock for the inventory position with the best policy that keeps the expected stock on hand constant at each order's arrival. They show that the latter is asymptotically optimal as the shortage cost grows, for a broad class of unbounded demand distributions, and that both policies are asymptotically optimal as the demand population grows. Without perishability and under continuous review with Poisson demand, the best base stock is within a factor $\sqrt2$ of the optimum at every lead time \citep{hu2026}. We leave open whether either policy of \citet{bu2026lead} keeps a constant-factor guarantee at every positive lead time when units perish.

% \textbf{Data and code availability.} Dingdong publishes \href{https://huggingface.co/datasets/Dingdong-Inc/FreshRetailNet-50K}{FreshRetailNet-50K} under CC BY 4.0. The research materials include the samples, series-level costs, and code to calibrate and optimize the policies, verify the optimality conditions, and reproduce the fourteen-day example.

\label{end:body}

\label{end:manuscript}\clearpage
% Continue the main manuscript typography in the online appendix.
\normalsize\raggedbottom
\predisplaypenalty=10000 % Keep the introductory line with its displayed equation.
\setcounter{page}{1}
\renewcommand\thepage{ec\arabic{page}}
\setcounter{footnote}{0}
\renewcommand\thefootnote{E.\arabic{footnote}}
\renewcommand\thesection{\Alph{section}}
\renewcommand\thefigure{\Alph{section}.\arabic{figure}}\setcounter{figure}{0}
\renewcommand\thetable{\Alph{section}.\arabic{table}}\setcounter{table}{0}
\renewcommand\theequation{\Alph{section}.\arabic{equation}}
\renewcommand\thedefinition{\Alph{section}.\arabic{definition}}
\renewcommand\thelemma{\Alph{section}.\arabic{lemma}}
\renewcommand\theproposition{\Alph{section}.\arabic{proposition}}
\renewcommand\thetheorem{\Alph{section}.\arabic{theorem}}
\renewcommand\thecorollary{\Alph{section}.\arabic{corollary}}
\renewcommand\theremark{\Alph{section}.\arabic{remark}}
\makeatletter
\@addtoreset{figure}{section}\@addtoreset{table}{section}\@addtoreset{corollary}{section}\@addtoreset{equation}{section}\@addtoreset{definition}{section}\@addtoreset{lemma}{section}\@addtoreset{proposition}{section}\@addtoreset{theorem}{section}\@addtoreset{remark}{section}
\makeatother
\setcounter{section}{0}\setcounter{equation}{0}\setcounter{definition}{0}\setcounter{lemma}{0}\setcounter{proposition}{0}\setcounter{theorem}{0}\setcounter{corollary}{0}\setcounter{remark}{0}
\begin{center}
\textbf{\large Online Appendices to\\``A 1.543 Guarantee for Base-Stock Policies\\in Perishable Inventory Systems''}
\end{center}

\noindent Appendix~\ref{app:model-proofs} establishes the model reductions and the identity for FIFO expiry. Appendix~\ref{app:fixed-proofs} proves the fixed-target and on-hand inventory guarantees. Appendix~\ref{app:age-proofs} verifies the fourteen-day example and proves Theorem~\ref{thm:menu}. Appendix~\ref{app:grid-methods} documents the numerical benchmarks and calibrations.

Demands $D_t$ are i.i.d., nonnegative, and have finite mean. Orders arrive immediately before demand, unmet demand is lost, and stock is issued oldest first. A fresh unit has $m$ selling periods. Write $I_t$ for usable stock on hand before ordering, $Y_t$ for stock after the order arrives, and $E_t$ for units expiring after demand. The per-unit holding, shortage, and expiry costs are $h,p,w$, respectively. The daily mismatch cost at stock $y$ is $g(y)=h\E(y-D)^++p\E(D-y)^+$, the smallest newsvendor target is $z^*$, and $B=g(z^*)$. The long-run optimal costs with at most $K$ target levels and with unrestricted ordering are $C_K$ and $C^*$.

\section{The Model and FIFO Expiry}\label{app:model-proofs}

\subsection{Cost Conventions}\label{app:cost-conventions}

Under lost sales, units bought equal demand minus lost sales, plus units expired and units left at the end. A unit procurement cost $a<p$ therefore adds $a\E D$ to the average cost of each base stock and at least $a\E D$ to that of every policy, once the shortage cost is lowered and the expiry cost raised by $a$ \citep[Remark~1]{bu2023EC}. Our guarantees then hold with $B$ computed from these adjusted costs and raised by $a\E D$, and the added cost only strengthens the ratio guarantees, because it raises the unrestricted optimum at least as much as the cost of the best base stock.

An order placed while demand is backlogged fills the backlog first, so the store then holds only fresh units, as it would after losing that demand. Ordering less than the backlog leaves the store empty, as ordering exactly the backlog would, and adds backlog cost $p$ per unit to defer a purchase cost $a<p$, so it suffices to consider policies that fill every backlog. For these policies, the units on hand and their ages, the expiry, and the costs evolve exactly as under lost sales, and units bought equal demand plus units expired and left at the end, less a final backlog of at most a day's demand, so our guarantees hold with expiry cost $w+a$ and shortage cost $p$ \citep[Remark~1]{bu2023EC}.

\subsection{The Expiry Identity and Its Recursion}\label{app:fifo}

\proof{Proof of Proposition~\ref{prop:packing}.} We first show that the total surplus of any collection of disjoint windows is at most the total expiry, and we then select a collection whose total surplus equals the total expiry. For a fixed target, the limiting mean expiry per period then gives its average cost.

\emph{Step 1. Bound the total expiry from below.} The stock available in period $i$ is $\max\{I_i,y_i\}\ge y_i$. Each of these units arrived in period $i$ or earlier and is available for $m$ periods including its arrival period, so each sells or expires by the end of period $i+m-1$. Customers buy at most $D_i^{(m)}$ units during periods $i,\ldots,i+m-1$, so at most $D_i^{(m)}$ of these units sell there and the rest expire there, which gives
\[
 E_i+\cdots+E_{i+m-1}\ \ge\ \max\{I_i,y_i\}-D_i^{(m)}\ \ge\ y_i-D_i^{(m)}.
\]
For a collection $J\in\mathcal J_n$, the windows starting at the dates in $J$ are disjoint and lie in periods $1,\ldots,n$, and expiry is nonnegative, so adding this bound over $i\in J$ gives $\sum_{t=1}^nE_t\ge\sum_{i\in J}(y_i-D_i^{(m)})$. Maximizing over $J$ gives $\sum_{t=1}^n E_t\ge P_n(\boldsymbol y)$, which holds for every policy and every demand path.\footnote{This step does not use the empty starting store, so the first inequality in the display also holds for a store that starts with inventory, as the stationary policies in Online Appendices~\ref{app:one-target} and~\ref{app:age-menu} require.}

\emph{Step 2. Select windows that attain the total expiry.} To prove equality, we select windows that include every unit that expires and for which each window's surplus equals the quantity expiring in it. Take the last period $t\le n$ with positive expiry and let $i$ be the arrival period of the expiring units. Each unit expires at the end of its $m$th period, so all these units arrived in period $i=t-m+1$, which is at least one because the store starts empty, and their window $i,\ldots,t$ lies in periods $1,\ldots,n$. The retailer placed a positive order then, so $y_i>I_i$ and the available stock equaled $y_i$. Some of the newly arrived units survive demand in every period of this window. Therefore, under FIFO, all demand in the window must be served from the stock available in period $i$.\footnote{In each period of the window, some of these units remain after demand, so no demand is lost, and since FIFO sells older units first, no unit ordered after period $i$, which is younger than all of them, is sold.} Only that stock can expire in the window, because a unit ordered in a period $j>i$ cannot expire before the end of period $j+m-1>t$, and none of that stock can remain after period $i+m-1$. Thus, exactly $D_i^{(m)}$ of the $y_i$ units available in period $i$ sell in the window, the rest expire there, and
\[
 E_i+\cdots+E_{i+m-1}=y_i-D_i^{(m)}.
\]
Remove this window and repeat with the last positive expiry in periods $1,\ldots,i-1$. The chosen windows are disjoint and include all expiry through period $n$, so the total expiry equals their total surplus, which is at most $P_n(\boldsymbol y)$. With Step~1, this proves $\sum_{t=1}^nE_t=P_n(\boldsymbol y)$.

\emph{Step 3. Show that mean expiry per period converges.} For a fixed target $s$, combining collections from two successive blocks of periods gives a feasible collection on their union.\footnote{For $n,j\ge1$, disjoint windows in periods $1,\ldots,n$ and in periods $n+1,\ldots,n+j$ form disjoint windows in periods $1,\ldots,n+j$, so $P_{n+j}(s)$ is at least the sum of the two maxima, the second of which has the distribution of $P_j(s)$.} Since demands are i.i.d., $\E P_{n+j}(s)\ge\E P_n(s)+\E P_j(s)$ for all $n$ and $j$, so $\E P_n(s)$ is superadditive in $n$. It is at most $ns/m$ because each collection has at most $\lfloor n/m\rfloor$ windows of surplus at most $s$. By the superadditive limit theorem, $\E P_n(s)/n$ converges to its supremum over $n$, which is at most $s/m$, so $W(s)$ exists. From an empty store, each period's carryover is at most the previous period's available stock, so by induction the retailer always orders up to exactly $s$ and the available stock equals $s$ each period. Each period's demand is independent of this stock, so each period's expected holding and lost-sales cost is $g(s)$, and each expired unit costs $w$. The expected average cost over $n$ periods is therefore $g(s)+w\E P_n(s)/n$, which tends to the stated average cost $g(s)+wW(s)$.
\Halmos\endproof

\textbf{Recursion and sensitivity to the target.} The recursion computes expiry one period at a time. In period $n\ge m$, a maximizing collection either omits the window ending there or includes it, in which case its other windows end by period $n-m$, so comparing these two choices gives~\eqref{eq:pack-recurrence}.\footnote{A collection that omits this window lies in periods $1,\ldots,n-1$, so its total is at most $P_{n-1}(\boldsymbol y)$, and a collection that includes it has total at most $P_{n-m}(\boldsymbol y)+y_{n-m+1}-D_{n-m+1}^{(m)}$. Both bounds are attained.} Its zero starting values $P_0(\boldsymbol y)=\cdots=P_{m-1}(\boldsymbol y)=0$ follow from~\eqref{eq:packing}, since fewer than $m$ periods contain no complete window, which leaves only the empty collection, whose total surplus is zero.

One pass through the requests and demands computes all values through period $n$. The maximum in~\eqref{eq:packing} is convex and nondecreasing in the requests because each collection's total surplus is affine with nonnegative coefficients, and a maximum of such functions inherits both properties. Raising a constant target $s$ by $\delta>0$ increases the total surplus of any collection by at most $\lfloor n/m\rfloor\delta$, as a collection has at most $\lfloor n/m\rfloor$ windows. Thus, the mean expiry $W(s)$ is convex, nondecreasing, and Lipschitz continuous with constant at most $1/m$, as stated in Section~\ref{sec:model}.\footnote{The bound gives $0\le P_n(s+\delta)-P_n(s)\le\lfloor n/m\rfloor\delta$ on every demand path, and taking expectations, dividing by $n$, and letting $n$ grow gives $0\le W(s+\delta)-W(s)\le\delta/m$. Also, $W$ is convex as a limit of the convex functions $\E P_n(s)/n$.}

\subsection{The Newsvendor Cap and Clearing Cycles}\label{app:cycles}

We show that no policy needs available stock above the newsvendor target $z^*$, so it suffices to consider stocks in $[0,z^*]$, because stock above $z^*$ cannot lower the expected holding and lost-sales cost of a period and only adds expiry.\footnote{The function $g$ is convex with right derivative $g'_+(y)=(p+h)F(y)-p$, which is negative for $y<z^*$ by the definition of $z^*$ and nonnegative for $y\ge z^*$, so $g$ decreases strictly on $[0,z^*]$ and does not decrease above $z^*$.} Run any admissible policy and follow its orders and demands to compute its available stock $Y_t$. On the same demands, let the retailer request $\min\{Y_t,z^*\}$ each period at a second store. Using $Y_t$ as the first store's request reproduces its actual stock, because $\max\{I_t,Y_t\}=Y_t$. Proposition~\ref{prop:packing} holds on each demand path, so it applies to requests that depend on past demands. Thus, Proposition~\ref{prop:packing} and the monotonicity of $P_n$ in the requests imply that capping at $z^*$ cannot increase expiry, as the second store's requests are never larger.

The second store's available stock never exceeds $z^*$, because it requests at most $z^*$ and its carryover never exceeds the previous day's available stock. Hence, if $Y_t\le z^*$, its available stock lies between its request $Y_t$ and $z^*$, over which $g(\cdot)$ is nonincreasing. If $Y_t>z^*$, its available stock is exactly $z^*$, which minimizes $g(\cdot)$. Therefore, capping at $z^*$ also cannot increase expected holding and lost-sales cost.\footnote{Each period's demand is independent of that period's available stock, so a period's expected holding and lost-sales cost is the expectation of $g$ evaluated at its available stock, whichever of the two stores sets that stock.} Since $g(s)+wW(s)$ is continuous on $[0,z^*]$, it attains a minimum there, and as capping any higher base stock at $z^*$ cannot raise its cost, this minimizer is a best base stock. If the first store sells its units in another order, the second store, which sells its oldest units first, still costs no more, as we now show, so no selling order, even one chosen by customers, can lower the unrestricted optimum. Step~1 of the proof of Proposition~\ref{prop:packing} does not use the selling order, so the first store's total expiry is still at least $P_n(\boldsymbol y)$ for $y_t=Y_t$, which is at least the second store's, and the first store's holding and lost-sales cost in each period still depends only on $Y_t$ and $D_t$.

When $z^*=0$, a base stock of zero is optimal, because it never orders, so nothing expires and each period costs $g(0)=B$, the lower bound for every policy. For $z^*>0$, we compare policies whose stock is at most $z^*$ by splitting time into clearing cycles that are the same under all of them. A clearing demand $D_t\ge z^*$ sells all the stock, which is at most $z^*$, so the store starts the next period empty whichever policy it follows. Such a demand occurs with probability $\alpha:=\Prb(D\ge z^*)>0$ since $\Prb(D<z^*)\le p/(p+h)<1$, where the first inequality holds because $F(y)<p/(p+h)$ for every $y<z^*$. A clearing cycle starts in the period after a clearing demand and ends with the period of the next one. Its length $N$ depends only on demands and is geometric with mean $1/\alpha$. A window with a clearing demand has demand at least $z^*$, so its surplus is nonpositive for a capped request and dropping it cannot lower the total. Every cycle ends with a clearing demand, so a window without one never crosses from one cycle into the next and lies within a single cycle. A maximizing collection can therefore drop every window that contains a clearing demand, and its remaining windows split into collections within the separate cycles, which can be chosen independently. Hence, the maximum in~\eqref{eq:packing} is the sum of the maxima over windows within each cycle.

\proof{Proof of Lemma~\ref{lem:cycles}.} Recall that $C_{\mathrm{cyc}}^*$ is the infimum expected cost from an empty store through the next clearing demand over policies capped at $z^*$, and $\alpha=\Prb(D\ge z^*)$. We first show that every policy pays at least $C_{\mathrm{cyc}}^*$ in expectation per clearing cycle, which gives $C^*\ge \alpha C_{\mathrm{cyc}}^*$. We then restart a nearly optimal policy after every clearing demand to prove the reverse inequality, and finally we run the restarted policy over all periods to make it stationary at the same average cost.

\emph{Step 1. Bound the optimal cost from below.} By capping at $z^*$, it suffices to consider a policy whose stock is at most $z^*$. A cycle that starts by period $n$ starts with an empty store, and its demands are independent of the history at its start, so its expected cost given that history is at least $C_{\mathrm{cyc}}^*$.\footnote{Given that history, the policy's orders during the cycle form a policy capped at $z^*$ that starts from an empty store and may use the earlier history as independent randomization, and as the store is empty at the start of the cycle, the cycle's costs depend only on these orders and on the demands in the cycle, not on earlier demands.}

The expected number of cycles that start by period $n$ is $1+(n-1)\alpha$, counting the start in period one, since a cycle starts in period $t+1\le n$ exactly when $D_t$ is a clearing demand, which has probability $\alpha$. Weighting the conditional bound for each possible start by its probability shows that the cycles that start by period $n$ have expected total cost at least $[1+(n-1)\alpha]C_{\mathrm{cyc}}^*$. This total exceeds the cost through period $n$ by the cost of the last cycle after period $n$, and completing the last cycle after period $n$ adds expected cost at most $(g(0)+wz^*)/\alpha$.\footnote{Each period entered before the next clearing demand costs at most $g(0)+wz^*$ in conditional expectation, because stock is at most $z^*$, $g(\cdot)$ is nonincreasing on $[0,z^*]$, and at most $z^*$ units expire per period. The mean number of additional periods through the next clearing demand is at most $1/\alpha$, as clearing demands have probability $\alpha$.} Hence, the expected cost through period $n$ is at least $[1+(n-1)\alpha]C_{\mathrm{cyc}}^*-(g(0)+wz^*)/\alpha$, and dividing by $n$ and letting $n$ grow gives $C^*\ge \alpha C_{\mathrm{cyc}}^*$, since the subtracted term does not grow with $n$.

\emph{Step 2. Restart a nearly optimal policy after each clearing demand.} For the reverse inequality, fix $\epsilon>0$. Because $C_{\mathrm{cyc}}^*$ is an infimum and is at most $g(0)/\alpha$, the expected cycle cost of never ordering, some policy has expected cost through the first clearing demand at most $C_{\mathrm{cyc}}^*+\epsilon$. Restart it after every clearing demand. If it randomizes, as the model allows, give each restart its own randomization, independent of earlier cycles. The cycles are then i.i.d., as each starts from an empty store with new demands and new randomization, so by the renewal reward theorem, its average cost is the expected cycle cost divided by $\E N=1/\alpha$, which is at most $\alpha(C_{\mathrm{cyc}}^*+\epsilon)$. As $C^*$ is an infimum over all policies, $C^*\le \alpha(C_{\mathrm{cyc}}^*+\epsilon)$ for every $\epsilon>0$, so $C^*\le \alpha C_{\mathrm{cyc}}^*$, which with the lower bound of Step~1 gives $C^*=\alpha C_{\mathrm{cyc}}^*$, which is the first claim of the lemma.

\emph{Step 3. Make the restarted policy stationary.} Let the i.i.d.\ demands run over all periods, past and future. For a given period, the probability that none of the $j$ periods before it has a clearing demand is $(1-\alpha)^j$, so the probability that no earlier period has one is at most $(1-\alpha)^j$ for every $j$, hence zero. As there are countably many periods, with probability one, every period has a most recent earlier clearing demand. Running the policy in each period as if restarted after that demand gives a stationary policy, since every period then looks the same ex ante. Its average cost equals that of the restarted policy,\footnote{On the same demands and randomization, the two policies coincide after the first clearing demand, and before it, each has expected cost at most $(g(0)+wz^*)/\alpha$, as in Step~1, so their long-run average costs agree.} which is at most $\alpha(C_{\mathrm{cyc}}^*+\epsilon)=C^*+\alpha\epsilon\le C^*+\epsilon$. This upper bound on the average cost of a stationary policy proves the second claim of the lemma.
\Halmos\endproof

\section{Fixed Targets and Target Selection Using On-Hand Inventory}\label{app:fixed-proofs}

\subsection{The One-Target Guarantee}\label{app:one-target}

The main-text bounds~\eqref{eq:simple-charge} and~\eqref{eq:joint-saving} rest on one lemma. For a block of length $L\ge m$, write $k=L-m+1$ for the number of dates on which a complete lifetime window can start, and define expected expiry per possible start as
\[
 W_L(s)=\frac{\E P_L(s)}{k},\qquad s\ge0.
\]
An increase in $s$ raises the convex function $W_L$ at a rate given by its right derivative $W'_{L,+}(s)$.

\begin{lemma}[{\mdseries\scshape Expiry at and Above a Fixed Level}]\label{lem:fixed-charge}
Let $Y_0\in[0,z^*]$ be the available stock of a stationary policy in a given period and $V$ its expected expiry per period. For $0\le s\le r\le z^*$,
\begin{equation}\label{eq:fixed-charge}
 \frac Lk V\ \ge\ W_L(s)\Prb(Y_0\ge r)
 +W'_{L,+}(s)\,\E\min\{(Y_0-s)^+,r-s\}.
\end{equation}
\end{lemma}

The second term uses marks. We call a date marked if a small increase in $s$ would raise the reversed store's expiry on that date. In Figure~\ref{fig:window-packing}, for example, reading demands $(2,0,1,1)$ backward at $s=3$ gives expiries $(0,1,1,0)$ in the original date order. Increasing the target by a small amount raises expiry by that amount on dates 1 and 3, even though no units expire on date 1 at the original target. The two marked dates explain the slope of two to the right of $s=3$ in panel~(b). Any lifetime window contains at most one marked date, so the lemma can count the expiry that stock above $s$ causes on marked dates without counting any expired unit twice.

The first term on the right-hand side of~\eqref{eq:fixed-charge} counts the reversed store's expiry on days when the retailer holds at least $r$ units. The second term counts how far the retailer's stock rises above $s$, up to $r-s$ units, on marked dates. Taking $r=s$ and letting $L$ grow gives~\eqref{eq:simple-charge}, which counts no expiry on days when the retailer holds fewer than $s$ units, although the reversed store may still expire units on those days. On such a day, holding $s-Y_0$ fewer units than the reversed store avoids at most $s-Y_0$ units of the reversed store's expiry, and the rest still counts toward $V$. This gives the sharper bound
\begin{equation}\label{eq:reverse-charge}
 V\ \ge\ \E\!\left[\big(R(s)-(s-Y_0)^+\big)^+\right],
\end{equation}
where $R(s)$ has the stationary distribution of one period's expiry at base stock $s$ and is independent of $Y_0$. Online Appendix~\ref{app:fixed-optimality} uses~\eqref{eq:reverse-charge} to determine when the newsvendor target is exactly optimal.

% Pages ec6 to ec8 each run one line long, so the pages after them keep their breaks.
\enlargethispage{\baselineskip}%
\proof{Proof of Lemma~\ref{lem:fixed-charge} and inequality~\eqref{eq:reverse-charge}.}
\emph{Step 1. Find the marked dates.} Run the fixed target $s$ from empty on demands $D_L,\ldots,D_1$. By Proposition~\ref{prop:packing}, after serving $D_t$ the store's cumulative expiry equals the maximum total surplus $P_{t:L}(s)$ over disjoint lifetime windows in $t,\ldots,L$, since reversal preserves their sums and disjointness.\footnote{Any $m$ consecutive periods of the reversed store face the demands of some dates $i,\ldots,i+m-1$, totaling $D_i^{(m)}$.} A maximizing collection either skips the window starting at $t$ or takes it and continues from $t+m$. For $t\le k$, the window starting at $t$ is complete, so
\[
 P_{t:L}(s)=\max\{P_{t+1:L}(s),\,s-D_t^{(m)}+P_{t+m:L}(s)\},
\]
with $P_{L+1:L}(s)=0$, and for $t>k$, no complete window starts on date $t$ or later, so $P_{t:L}(s)=0$. The reversed store serves $D_t$ after $D_L,\ldots,D_{t+1}$, so the expiry it incurs then, which we assign to date $t$, is the increase in its cumulative expiry. Thus, the expiry $R_t(s)=P_{t:L}(s)-P_{t+1:L}(s)$ on that date satisfies
\begin{equation}\label{eq:increments}
 R_t(s)=\left(s-D_t^{(m)}-\sum_{j=t+1}^{t+m-1}R_j(s)\right)^+\quad\text{for }t\le k,\qquad R_t(s)=0\quad\text{for }t>k,
\end{equation}
where the first formula follows by subtracting $P_{t+1:L}(s)$ from both sides of the preceding display, as the sum equals $P_{t+1:L}(s)-P_{t+m:L}(s)$ by telescoping, and the second holds as $P_{t:L}(s)=0$ for $t>k$.

Mark date $t$ if the right derivative $Z_t(s)$ of $R_t(s)$ is one. We show by backward induction over $t$ that each $R_t$ is continuous and piecewise linear in $s$ with right derivative zero or one, and that any $m$ consecutive dates contain at most one mark.\footnote{Dates $t>k$ have $R_t=0$ and no mark. For $t\le k$, if the claim holds for later dates, the expression inside the positive part in~\eqref{eq:increments} has right derivative $1-\sum_{j=t+1}^{t+m-1}Z_j(s)\in\{0,1\}$, as these $m-1$ dates contain at most one mark.} If the next $m-1$ dates contain a mark, the expression inside the positive part has right slope zero, so $R_t$ has right slope zero and date $t$ is unmarked. Otherwise, its right slope is one, so $t\le k$ is marked whenever that expression is nonnegative, including a tie, and the $m$ dates starting at $t$ then contain no other mark. In both cases, the $m$ dates starting at $t$ contain at most one mark, which completes the induction.

\enlargethispage{\baselineskip}%
\emph{Step 2. Select disjoint windows.} Suppress the argument $s$, let $Y_t$ be the policy's available stock in period $t$, and set $\tilde R_t=(R_t+(r-s)Z_t-(r-Y_t)^+)^+$. We claim that
\begin{equation}\label{eq:pathwise-joint}
 \sum_{t=1}^L E_t\ \ge\ \sum_{t=1}^L \tilde R_t
 \ \ge\ \sum_{t=1}^L\left[R_t{\bf1}_{\{Y_t\ge r\}}+Z_t\min\{(Y_t-s)^+,r-s\}\right].
\end{equation}
Take the first $i$ with $\tilde R_i>0$. Then $R_i>0$ or $Z_i=1$, so by~\eqref{eq:increments} the reversed expiries in its window sum to $s-D_i^{(m)}$.\footnote{If $R_i>0$, the expression inside the positive part in~\eqref{eq:increments} is positive at $t=i$, and if $Z_i=1$, it is nonnegative there by the definition of a mark. In both cases, $i\le k$ and $R_i$ equals that expression, so $R_i+R_{i+1}+\cdots+R_{i+m-1}=s-D_i^{(m)}$.} By Step~1, the window $i,\ldots,i+m-1$ contains at most one mark. Since $\tilde R_i>0$, we have $\tilde R_i=R_i+(r-s)Z_i-(r-Y_i)^+$. For $t>i$, we have $\tilde R_t\le R_t+(r-s)Z_t$, because subtracting the nonnegative term $(r-Y_t)^+$ from the nonnegative quantity $R_t+(r-s)Z_t$ before taking the positive part cannot raise it. Retaining the subtracted term at $i$ and dropping later ones therefore bounds the window's total by
\[
 \sum_{t=i}^{i+m-1}\tilde R_t\le s-D_i^{(m)}+(r-s)-(r-Y_i)^+\le Y_i-D_i^{(m)}\le\sum_{t=i}^{i+m-1}E_t,
\]
where the first inequality uses the sum of the reversed expiries and the single possible mark, the second holds because $r-(r-Y_i)^+=\min\{r,Y_i\}\le Y_i$, and the last holds by Step~1 of the proof of Proposition~\ref{prop:packing}, since at most $D_i^{(m)}$ of the $Y_i$ units can sell in the window. 

Repeat from $i+m$ to prove the first inequality: the windows chosen in this way are disjoint and contain every date $t$ with $\tilde R_t>0$, and expiry is nonnegative. For the second inequality, each summand on the left is at least the corresponding summand on the right.\footnote{If $Y_t\ge r$, then $(r-Y_t)^+=0$ and $\min\{(Y_t-s)^+,r-s\}=r-s$, so the summands agree. If $Y_t<r$, the right summand is $Z_t(Y_t-s)^+$, and dropping $R_t\ge0$ gives $\tilde R_t\ge((r-s)Z_t-(r-Y_t))^+=Z_t(Y_t-s)^+$, where both sides of the equality vanish when $Z_t=0$ and equal $(Y_t-s)^+$ when $Z_t=1$, as $(r-s)-(r-Y_t)=Y_t-s$.}

\enlargethispage{\baselineskip}%
\emph{Step 3. Take expectations.} Both $R_t$ and $Z_t$ depend only on $D_t,\ldots,D_L$, so they are independent of $Y_t$, which the policy chooses before observing $D_t$. Their sums are $P_L(s)$ and its right derivative $P'_{L,+}(s)$, because the expiries telescope to $P_{1:L}(s)=P_L(s)$. On every demand path, $P_L$ is convex in $s$ with right derivatives in $[0,L/m]$,\footnote{By~\eqref{eq:packing}, $P_L(s)$ is the largest total surplus $\sum_{i\in J}(s-D_i^{(m)})$ over collections $J$ of disjoint complete windows. Each such total is affine in $s$ with slope equal to the number of windows in $J$, which lies between $0$ and $L/m$ because the windows do not overlap and each spans $m$ of the $L$ dates, and a maximum of affine functions is convex.} and its difference quotients $(P_L(s+\delta)-P_L(s))/\delta$ lie in the same range. Dominated convergence therefore gives $\E\sum_t Z_t=\E P'_{L,+}(s)=kW'_{L,+}(s)$. By stationarity, each $E_t$ has mean $V$ and each $Y_t$ has the distribution of $Y_0$. Taking expectations in~\eqref{eq:pathwise-joint} and using the independence of $(R_t,Z_t)$ and $Y_t$ therefore gives
\[
 LV\ \ge\ \Prb(Y_0\ge r)\,\E\sum_{t=1}^LR_t+\E\min\{(Y_0-s)^+,r-s\}\,\E\sum_{t=1}^LZ_t,
\]
where $\E\sum_tR_t=\E P_L(s)=kW_L(s)$ and $\E\sum_tZ_t=kW'_{L,+}(s)$, and dividing by $k$ proves~\eqref{eq:fixed-charge}.

For $r=s$, keep the middle sum and divide by $L$. As $(r-s)Z_t=0$, the first inequality in~\eqref{eq:pathwise-joint} then gives
\[
 V\ \ge\ \frac1L\sum_{t=1}^L\E\big(R_t-(s-Y_t)^+\big)^+ .
\]
The reversed store starts empty, so its expiry $R_t$ need not have the stationary distribution. To replace it by a stationary expiry, couple the reversed store with a stationary store at the same target on the same reversed demands, using independent initial ages drawn from the stationary distribution. Their expiries agree from the first clearing demand onward, because a demand of at least $z^*\ge s$ empties both stores, after which they hold the same units. \citet{cooper2002EC} use demand patterns of this kind, found by searching backward in time, to sample the stationary state exactly by coupling from the past. Before the first clearing demand, each difference in $\tilde R_t$ is at most $s$,\footnote{Both expiries lie in $[0,s]$, and subtracting $(s-Y_t)^+$ before taking positive parts cannot enlarge their difference.} and the reversed store reaches its first clearing demand within $1/\alpha$ dates in expectation, so the expected difference of the averages is at most $s/(\alpha L)$. Each stationary expiry has the distribution of $R(s)$ and is independent of the corresponding $Y_t$, as it depends only on the initial ages and on $D_t,\ldots,D_L$. Hence, $V\ge\E(R(s)-(s-Y_0)^+)^+-s/(\alpha L)$, and letting $L\to\infty$ gives~\eqref{eq:reverse-charge}. Finally, $(R(s)-(s-Y_0)^+)^+\ge R(s){\bf1}_{\{Y_0\ge s\}}$, as the left side equals $R(s)$ when $Y_0\ge s$ and is nonnegative otherwise. Taking expectations, with $R(s)$ independent of $Y_0$ and $\E R(s)=W(s)$, as the stationary store and a store started empty agree after the first clearing demand, gives~\eqref{eq:simple-charge}. \Halmos\endproof

\proof{Proof of Theorem~\ref{thm:fixed} and~\eqref{eq:fixed-block-guarantee}.}
\emph{Step 1. Bound the operating cost.} Group the possible window starts in $1,\ldots,n-m+1$ into groups of $k$ consecutive dates, allowing a shorter last group. All windows starting in one group lie in a block of length $L$, extending the demand sequence if necessary, so the windows of any collection that start in one group have total surplus at most the largest total surplus in that group's block, which has the distribution of $P_L(s)$.\footnote{A window starting on the last date $i+k-1$ of a group that starts on date $i$ ends on date $i+k+m-2=i+L-1$. The windows of a collection that start in one group are disjoint and lie in that group's block, and as demands are i.i.d., the largest total surplus in each block has the distribution of $P_L(s)$, whatever the block's first date.} Thus, $\E P_n(s)\le\lceil(n-m+1)/k\rceil\E P_L(s)=\lceil(n-m+1)/k\rceil kW_L(s)$. Dividing by $n$ and taking limits gives the first bound below. Hence, $C(s)\le g(s)+wW_L(s)$ for each $s\in[0,z^*]$, and since $s_L^{\rm blk}$ minimizes the right side and $C_1$ is the lowest cost of a fixed target,
\begin{equation}\label{eq:block-cost-bound}
 W(s)\le W_L(s),\qquad
 C_1\le C(s_L^{\rm blk})\le \bar C_L:=\min_{0\le s\le z^*}\{g(s)+wW_L(s)\}.
\end{equation}

If $\Delta_L:=\bar C_L-B=0$, then $B=C^*=C_1=\bar C_L$, because $B\le C^*\le C_1\le \bar C_L$, so all the bounds hold trivially. Otherwise, $z^*>0$.\footnote{If $z^*=0$, then $\bar C_L\le g(0)+wW_L(0)=g(z^*)=B$, as no window has positive surplus at stock zero, so $\Delta_L=0$.} By Lemma~\ref{lem:cycles}, we may compare with a stationary policy with stock $Y_0\in[0,z^*]$ and cost $\E g(Y_0)+wV$ arbitrarily close to $C^*$, with mean expiry $V$ per period.

\emph{Step 2. Relate savings of different sizes.} For this policy, write
\[
 X=\frac{(\bar C_L-g(Y_0))^+}{\Delta_L},\qquad S(v)=\Prb(X\ge v),\qquad Q=\frac{LwV}{k\Delta_L},
\]
where $X$ measures how far $g(Y_0)$ falls below $\bar C_L$ relative to $\Delta_L$. It is a random variable because the policy's stock $Y_0$ in a given period may depend on past demands, and $S(v)$ is the probability that $X$ is at least $v$. Then $0\le X\le1$, because $g(Y_0)\ge B=\bar C_L-\Delta_L$. For $0<u\le1$, let $s_L(u)$ be the smallest stock with $g(s_L(u))=\bar C_L-u\Delta_L$. It exists since $g$ decreases continuously and strictly from $g(0)\ge \bar C_L$ to $B$ on $[0,z^*]$, where $g(0)\ge \bar C_L$ because $s=0$ is feasible in the definition of $\bar C_L$ and $W_L(0)=0$. As the inverse of $(\bar C_L-g(s))/\Delta_L$, an increasing concave function, $s_L$ is increasing and convex. Let $A(u)=wW_L(s_L(u))/\Delta_L$ be the expiry cost per possible start at stock $s_L(u)$, relative to $\Delta_L$. The function $A$ is convex and nondecreasing.\footnote{By~\eqref{eq:packing}, $P_L(s)$ is a maximum of affine functions of $s$ with nonnegative slopes, so $W_L$ is convex and nondecreasing, and a convex nondecreasing function of the increasing convex function $s_L$ is convex and nondecreasing.} Finally, as $s_L(u)\in[0,z^*]$, the definition of $\bar C_L$ gives $\bar C_L\le g(s_L(u))+wW_L(s_L(u))=\bar C_L-u\Delta_L+wW_L(s_L(u))$, so $A(u)\ge u$.

For $0<u<1$ and $u\le v\le1$, take $s=s_L(u)$ and $r=s_L(v)$ in~\eqref{eq:fixed-charge}. If $X>0$, then $g(Y_0)=\bar C_L-X\Delta_L$, so $Y_0\ge s_L(X)$ by the definition of $s_L$ as the smallest stock with this holding and shortage cost. As $s_L$ is increasing, a saving $X\ge v$ therefore requires $Y_0\ge r$. When $X>u$, the same fact gives
\[
 \min\{Y_0,r\}-s\ge\min\{s_L(X),s_L(v)\}-s_L(u)=s_L(\min\{X,v\})-s_L(u)\ge s'_{L,+}(u)\big(\min\{X,v\}-u\big),
\]
where the first inequality holds because $Y_0\ge s_L(X)$, $r=s_L(v)$ and $s=s_L(u)$, the equality because the increasing function $s_L$ takes its smaller value at the smaller argument, and the last inequality because $\min\{X,v\}\ge u$ and the convex function $s_L$ lies above its tangent line at $u$. Hence, $\min\{(Y_0-s)^+,r-s\}\ge s'_{L,+}(u)(\min\{X,v\}-u)^+$,\footnote{Taking positive parts of both sides uses $(\min\{Y_0,r\}-s)^+=\min\{(Y_0-s)^+,r-s\}$, which holds as $r\ge s$.} and this bound also holds when $X\le u$, because its right side is then zero. Multiplying~\eqref{eq:fixed-charge} by $w/\Delta_L$ and using the definitions of $Q$ and $A$ gives
\[
 Q\ \ge\ A(u)\Prb(Y_0\ge r)+\frac{w}{\Delta_L}W'_{L,+}(s)\,\E\min\{(Y_0-s)^+,r-s\}.
\]
In the first term, $A(u)\ge0$ and $\Prb(Y_0\ge r)\ge\Prb(X\ge v)=S(v)$, because a saving $X\ge v$ requires $Y_0\ge r$. In the second, $W'_{L,+}(s)\ge0$, and the bound above gives $\E\min\{(Y_0-s)^+,r-s\}\ge s'_{L,+}(u)\E(\min\{X,v\}-u)^+$, where $\E(\min\{X,v\}-u)^+=\int_u^vS(y)\,dy$ because $(\min\{X,v\}-u)^+=\int_u^v{\bf1}_{\{X\ge y\}}\,dy$. Finally, the chain rule for right derivatives gives $A'_+(u)=wW'_{L,+}(s)s'_{L,+}(u)/\Delta_L$, as $s_L$ is increasing and continuous. Together, these bounds give
\begin{equation}\label{eq:joint-charge}
 Q\ge A(u)S(v)+A'_+(u)\int_u^vS(y)\,dy .
\end{equation}

\emph{Step 3. Bound the average saving.} We show that for $0<x<1$,
\begin{equation}\label{eq:integrated-charge}
 \E(X-x)^+\le Q\max_{\theta\ge1}\int_x^1 \theta e^{1-\theta v}\,dv=Q\,\psi(x).
\end{equation}
We first bound $\E(X-u)^+$ for each $0<u<1$. Fix $0<a\le A'_+(u)/A(u)$. Dividing~\eqref{eq:joint-charge} by $A(u)$, which is positive because $A(u)\ge u$, and lowering the coefficient $A'_+(u)/A(u)$ of the integral to $a$, which is allowed because the integral is nonnegative, gives
\[
 \frac{Q}{A(u)}\ \ge\ S(v)+a\int_u^vS(y)\,dy,\qquad u\le v\le1.
\]
We multiply both sides by $e^{-a(1-v)}$ and integrate over $u\le v\le1$. The left side becomes
\[
 \frac{Q}{A(u)}\int_u^1e^{-a(1-v)}\,dv=\frac{Q}{aA(u)}\big(1-e^{-a(1-u)}\big).
\]
On the right side, exchanging the order of integration in the double integral gives
\[
 \int_u^1e^{-a(1-v)}\Big[S(v)+a\int_u^vS(y)\,dy\Big]dv
 =\int_u^1S(y)\Big[e^{-a(1-y)}+\int_y^1ae^{-a(1-v)}\,dv\Big]dy
 =\int_u^1S(y)\,dy,
\]
where the second equality holds because $\int_y^1ae^{-a(1-v)}\,dv=1-e^{-a(1-y)}$, so the weight in brackets equals one. The last integral equals $\E(X-u)^+$, as $(X-u)^+=\int_u^1{\bf1}_{\{X\ge y\}}\,dy$ for $X\le1$. Comparing the two sides gives
\begin{equation}\label{eq:upper-integral}
 \E(X-u)^+\le\frac{Q}{aA(u)}(1-e^{-a(1-u)}).
\end{equation}

To bound $\E(X-x)^+$, we combine~\eqref{eq:upper-integral} with the pointwise bound $S(v)\le Q/A(v)$, which is~\eqref{eq:joint-charge} with $u=v$. Bound~\eqref{eq:upper-integral} at a point $u$ is strong when the relative slope $A'_+(u)/A(u)$ is large, because $a$ can then be large and the factor $(1-e^{-a(1-u)})/a=\int_0^{1-u}e^{-ay}\,dy$ decreases in $a$. The pointwise bound is strong where $A$ is large. A small relative slope helps the pointwise bound, because the relative slope is the right derivative of $\log A$, so where it is small, $A$ falls slowly as $v$ moves left. We therefore choose a point $u^*$ and a rate $\theta\ge1$ such that the relative slope is at least $\theta$ at $u^*$ if $u^*<1$, so that~\eqref{eq:upper-integral} applies there with $a=\theta$, and at most $\theta$ on $[x,u^*)$, which keeps $A$ large on that interval. Specifically, cap the relative slope at $1/u$, which gives
\[
 \min\{A'_+(u)/A(u),1/u\}\quad\text{for }x\le u<1,
\]
set this capped slope to one at $u=1$, choose $u^*$ maximizing it over $[x,1]$, and let $\theta$ be its maximum. The cap keeps $u^*\le1/\theta$, so the bound on $A$ below can start from $A(1/\theta)\ge1/\theta$. The maximum exists because the capped slope is upper semicontinuous on the compact interval $[x,1]$.\footnote{The right derivative $A'_+$ of the convex function $A$ is nondecreasing and right-continuous, which makes $A'_+/A$ upper semicontinuous on $[x,1)$, and near one, the capped slope is at most $1/u$, which tends to its value one at $u=1$.}

Then $1\le\theta\le1/u^*$, where the first inequality holds because $\theta$ is at least the capped slope at $u=1$, which is one, and the second because the capped slope at $u^*$ is at most $1/u^*$. For $x\le u<\min\{1/\theta,1\}$, the cap $1/u$ exceeds $\theta$, which is at least the capped slope at $u$, so this capped slope is $A'_+(u)/A(u)\le\theta$. Hence, $(\log A)'\le \theta$ almost everywhere on $[x,1/\theta)$.\footnote{As $A$ is convex, continuous, and positive, $\log A$ is absolutely continuous with derivative $A'/A$ almost everywhere.} Integrating this bound from $v$ to $1/\theta$ gives $\log A(1/\theta)-\log A(v)\le1-\theta v$, so
\[
 A(v)\ \ge\ A(1/\theta)\,e^{\theta v-1}\ \ge\ \frac{e^{\theta v-1}}{\theta},\qquad x\le v\le1/\theta,
\]
where the second inequality uses $A(1/\theta)\ge1/\theta$, with continuity at one if $\theta=1$.

On $[x,u^*)$, use $S(v)\le Q/A(v)$, which with the bound on $A$ gives $S(v)\le Q\theta e^{1-\theta v}$. Apply~\eqref{eq:upper-integral} at $u=u^*$ with $a=\theta$ if $u^*<1$, which is allowed because $\theta$, the capped slope at $u^*$, is at most $A'_+(u^*)/A(u^*)$, and use $\E(X-1)^+=0$ otherwise. Substituting the bound on $A$ gives
\[
\begin{aligned}
 \E(X-x)^+&=\int_x^{u^*}S(v)\,dv+\E(X-u^*)^+\\
 &\le Q\int_x^{u^*} \theta e^{1-\theta v}\,dv+Q e^{1-\theta u^*}(1-e^{-\theta(1-u^*)})
 =Q(e^{1-\theta x}-e^{1-\theta}),
\end{aligned}
\]
where the inequality bounds the first term by the pointwise bound and the second by~\eqref{eq:upper-integral} with $1/(\theta A(u^*))\le e^{1-\theta u^*}$, and the equality holds because the integral equals $e^{1-\theta x}-e^{1-\theta u^*}$. The right side equals $Q\int_x^1\theta e^{1-\theta v}\,dv$ for this $\theta\ge1$, which proves the inequality in~\eqref{eq:integrated-charge}. To evaluate the maximum, note that the derivative of the difference in parentheses with respect to $\theta$ is $e^{1-\theta}-xe^{1-\theta x}=e^{1-\theta x}(e^{-\theta(1-x)}-x)$, which has the sign of $e^{-\theta(1-x)}-x$, a decreasing function of $\theta$. Hence, the maximum over $\theta\ge1$ is at $\theta=-\log(x)/(1-x)$, which is at least one because $-\log x\ge1-x$. At this $\theta$, $e^{-\theta(1-x)}=x$ and $e^{-\theta}=x^{1/(1-x)}$, so the difference equals $e^{1-\theta}(e^{\theta(1-x)}-1)=e\,x^{1/(1-x)}(1-x)/x=\psi(x)$, which proves the equality in~\eqref{eq:integrated-charge}. The function $\psi$ decreases continuously from $e$ to zero since $\log\psi(x)=1+\log(1-x)+x\log(x)/(1-x)$ has derivative $\log(x)/(1-x)^2<0$, and $\psi(x)\to e$ as $x\downarrow0$ because $x^{x/(1-x)}\to1$, while $\psi(x)\to0$ as $x\uparrow1$ because the factor $1-x$ tends to zero.

\emph{Step 4. Subtract the expiry cost.} Take $\psi(x_L)=k/L$ to cancel the factor $L/k$ in $Q$, where the root $x_L\in(0,1)$ exists because $\psi$ decreases continuously from $e$ to zero and $0<k/L\le1$. Using $S\le1$ below $x_L$ and~\eqref{eq:integrated-charge} above it gives 
\[
 \E X=\int_0^1S(v)\,dv=\int_0^{x_L}S(v)\,dv+\E(X-x_L)^+\ \le\ x_L+Q\psi(x_L)=x_L+Qk/L,
\]
where the first equality holds because $X$ takes values in $[0,1]$, so its mean is the integral of its tail probabilities $S(v)$, the second holds because $\int_{x_L}^1S(v)\,dv=\E(X-x_L)^+$ as in Step~3, the inequality bounds the first integral by $x_L$, as $S\le1$, and bounds $\E(X-x_L)^+$ by~\eqref{eq:integrated-charge}, and the last equality is the choice of $x_L$. Hence,
\[
 \bar C_L-\E g(Y_0)\le\Delta_L\E X\le\Delta_L(x_L+Qk/L)=x_L(\bar C_L-B)+wV,
\]
where the first inequality holds because $\bar C_L-g(Y_0)\le(\bar C_L-g(Y_0))^+=\Delta_LX$, the second is the bound on $\E X$ just shown, and the equality holds because $\Delta_LQk/L=wV$ by the definition of $Q$.

Rearranging this chain gives $(1-x_L)(\bar C_L-B)\le\E g(Y_0)+wV-B$. The bound holds for every stationary policy with stock in $[0,z^*]$, and by Lemma~\ref{lem:cycles}, for every $\epsilon>0$, some such policy has cost $\E g(Y_0)+wV\le C^*+\epsilon$. Hence, $(1-x_L)(\bar C_L-B)\le C^*-B+\epsilon$ for every $\epsilon>0$, so $(1-x_L)(\bar C_L-B)\le C^*-B$. As $\bar C_L=C_L^{\rm blk}(s_L^{\rm blk})$ by~\eqref{eq:fixed-block-objective}, this bound is the second inequality in~\eqref{eq:fixed-block-guarantee}, and the first inequality there is $C(s_L^{\rm blk})\le \bar C_L$ from~\eqref{eq:block-cost-bound}. As $L\to\infty$, $k/L=1-(m-1)/L$ increases to one, so $x_L$ decreases to $\xfix$, the root of $\psi(x)=1$. Since $C_1\le \bar C_L$, we obtain $(1-\xfix)(C_1-B)\le C^*-B$, which rearranges to $C_1-C^*\le\xfix(C_1-B)$ and, as $\Rfix=1/(1-\xfix)$, to $C_1-B\le\Rfix(C^*-B)$, the two bounds in~\eqref{eq:fixed-guarantee}.

For~\eqref{eq:joint-saving}, replacing $C_1$ by $\bar C_L$ in $\E(C_1-g(Y_0)-x(C_1-B))^+$ can only increase it.\footnote{The expression inside the positive part increases with $C_1$ at rate $1-x>0$.} After the replacement, this expression equals $\Delta_L(X-x)$ when $g(Y_0)\le \bar C_L$ and is negative otherwise, in which case $X=0$, so the expectation equals $\Delta_L\E(X-x)^+$. By~\eqref{eq:integrated-charge}, $\Delta_L\E(X-x)^+\le\Delta_LQ\psi(x)=(L/k)wV\psi(x)$, and letting $L$ tend to infinity, so that $L/k\to1$, gives bound~\eqref{eq:joint-saving}.

Finally, we verify that $\Rfix<1.543$. Since $1-19/54=35/54$ and $(19/54)/(35/54)=19/35$, the definition of $\psi$ gives $\psi(19/54)=e\,(35/54)(19/54)^{19/35}$. Raising both sides to the power 35 removes the fractional exponent, which leaves integer exponents:
\[
 \psi(19/54)^{35}=\frac{e^{35}\,35^{35}\,19^{19}}{54^{54}}<\frac{2.72^{35}\,35^{35}\,19^{19}}{54^{54}}<0.999,
\]
where the first inequality uses $e<2.72$ and the second is an exact calculation with integers, as $2.72=272/100$. Hence, $\psi(19/54)<1$. As $\psi$ is decreasing and $\psi(\xfix)=1$, this gives $\xfix<19/54$, so $\Rfix=1/(1-\xfix)<54/35<1.543$, which is the bound stated in Theorem~\ref{thm:fixed}. \Halmos\endproof

\subsection{Calibrating a Fixed Target}\label{app:base-cal}

\proof{Proof of Proposition~\ref{prop:calibrated-stock}.}
\emph{Step 1. Estimate the slope from one cycle.} If $z^*=0$, then $z_w^*=0$, and the procedure returns zero and incurs $B$, the lowest possible cost. Suppose $z^*>0$. For each date $i$, run the reversed store from the first demand of at least $z^*$ on or after $i$ back through $D_i$. Write $R_i(s)$ and $Z_i(s)$ for its expiry and mark at $i$. These agree with those from any longer block ending in a clearing demand, because the first clearing demand encountered going forward empties the reversed store for all $s\le z^*$, so demands beyond it have no effect.\footnote{In terms of~\eqref{eq:increments}, let $i'\ge i$ be the date of that demand. A window that contains date $i'$ has demand at least $z^*$, so for $s<z^*$, the expression inside the positive part is negative on its starting date, which therefore has no expiry and no mark, whatever the expiries on later dates. Thus, the recursion for dates $i,\ldots,i'$ never uses demands after $i'$.} When using right slopes, take $s<z^*$. At $z^*$, we approach from the left. We use this same convention below.

Running the store backward from that clearing demand is the same as running a forward store from empty after its most recent clearing demand, as in Step~3 of the proof of Lemma~\ref{lem:cycles}, on a reversed sequence of i.i.d.\ demands. Hence, by stationarity of the demand sequence, $R_i(s)$ has the distribution of $R(s)$ in~\eqref{eq:reverse-charge}. The recursion~\eqref{eq:increments} shows that $R_i$ is continuous and piecewise linear on $[0,z^*]$ with slopes zero and one, by the induction in Step~1 of the proof of Lemma~\ref{lem:fixed-charge}. The difference quotients $(R_i(s+\delta)-R_i(s))/\delta$ therefore lie in $[0,1]$ and converge to $Z_i(s)$ as $\delta\downarrow0$. Since $W(s)=\E R_i(s)$, dominated convergence gives $W'_+(s)=\E Z_i(s)$ for $s<z^*$. At $z^*$, a tie inside the positive part contributes zero to the left derivative because the inner slope is nonnegative.\footnote{If the expression inside the positive part is zero at $z^*$, it is nonpositive just below $z^*$, so $R_i$ is zero there. Hence, the left derivative of $R_i$ at $z^*$ is one exactly when the expression is strictly positive and has left slope one, which is the marking rule at $z^*$ in Section~\ref{sec:calibration}, and the left derivative of $g$ at $z^*$ is $(p+h)\Prb(D<z^*)-p$.} Thus, using the strict inequalities in Section~\ref{sec:calibration} gives the left derivative of $C$ there, including when demand has an atom at the target, where $\Prb(D<z^*)<\Prb(D\le z^*)$, so $g$ has a kink there.

\emph{Step 2. Bound the calibration error.} A mark requires $D_i^{(m)}\le s$, because the expression inside the positive part in~\eqref{eq:increments} is at most $s-D_i^{(m)}$ and is nonnegative on a marked date, so $W'_+(s)\le\Prb(D_i^{(m)}\le s)\le F(s)$ for $s<z^*$, where the last inequality holds because $D_i^{(m)}\ge D_i$. Hence, as $g'_+(s)=(p+h)F(s)-p$, $C'_+(s)\le(p+h+w)F(s)-p<0$ below $z_w^*$, where $F(s)<p/(p+h+w)$ by the definition of $z_w^*$. A best fixed target $s^*$ lies in $[z_w^*,z^*]$.\footnote{The convex function $C$ decreases strictly below $z_w^*$, a best fixed target exists in $[0,z^*]$ by Online Appendix~\ref{app:cycles}, and $z_w^*\le z^*$ because $p/(p+h+w)\le p/(p+h)$ and the quantile function $F^{-1}$ is nondecreasing.} The holding cost alone gives 
\[
 B\ \ge\ h\E(z^*-D)^+\ \ge\ h(z^*-z_w^*)F(z_w^*)\ \ge\ \frac{h(z^*-z_w^*)p}{p+h+w},
\]
where the first inequality drops the shortage cost, the second holds because $z^*-D\ge z^*-z_w^*$ whenever $D\le z_w^*$, and the last because $F(z_w^*)\ge p/(p+h+w)$ by the right-continuity of $F$. If $z_w^*=z^*$, the procedure returns an optimal fixed target, namely $z^*$, the only point of $[z_w^*,z^*]$.

Otherwise, conditional on $s_j$, the slope estimate in the update has mean equal to a subgradient of $C$ at $s_j$,\footnote{The cycle drawn in iteration $j$ is independent of $s_j$, so by Step~1, the conditional mean is the right derivative $C'_+(s_j)$ for $s_j<z^*$ and the left derivative of $C$ at $s_j=z^*$, and either is a subgradient of the convex function $C$ at $s_j$.} so this mean times $s_j-s^*$ is at least $C(s_j)-C(s^*)=C(s_j)-C_1$, and the estimate has absolute value at most $\max\{p,h+w\}$, since it lies in $[-p,h+w]$. Projection onto $[z_w^*,z^*]$, which contains $s^*$, cannot increase the distance to $s^*$. Hence, $(s_{j+1}-s^*)^2$ is at most the squared distance before projection, which equals $(s_j-s^*)^2$ minus $2\eta$ times the product of the slope estimate and $s_j-s^*$, plus $\eta^2$ times the squared slope estimate. Taking expectations and using the two bounds above gives
\[
 2\eta\,\E[C(s_j)-C_1]\le
 \E[(s_j-s^*)^2-(s_{j+1}-s^*)^2]+\eta^2\max\{p,h+w\}^2 .
\]
Summing over $j=1,\ldots,\widehat n$, the squared distances telescope, and $(s_1-s^*)^2\le(z^*-z_w^*)^2$ because $s_1=z_w^*$ and $s^*\in[z_w^*,z^*]$. Dividing by $2\eta\widehat n$ and using $C(\widehat s)\le\sum_{j=1}^{\widehat n}C(s_j)/\widehat n$, which holds by the convexity of $C$ at the average target $\widehat s$, yields
\[
 \E C(\widehat s)-C_1\le
 \frac{(z^*-z_w^*)^2}{2\eta\widehat n}+\frac{\eta\max\{p,h+w\}^2}{2}
 =\frac{(z^*-z_w^*)\max\{p,h+w\}}{\sqrt{\widehat n}}\le(\Rfix-1)B,
\]
where the equality uses the step size $\eta=(z^*-z_w^*)/(\max\{p,h+w\}\sqrt{\widehat n})$, and the last inequality uses $B\ge h(z^*-z_w^*)p/(p+h+w)$ and the definition of $\widehat n$. Adding this to $C_1\le\Rfix C^*-(\Rfix-1)B$, the second inequality in~\eqref{eq:fixed-guarantee} rearranged, proves the claim. Each cycle takes $1/\alpha\le(p+h)/h$ draws in expectation, as the definition of $z^*$ gives $\alpha\ge h/(p+h)$, and the procedure uses at most $\widehat n$ cycles.\Halmos\endproof

\subsection{The Extra Cost as Shelf Life Grows}\label{app:sharp-rate}

\proof{Proof of Theorem~\ref{thm:sharp-rate}.}
\emph{Step 1. Select disjoint windows.}
Represent $D_t=F^{-1}(U_t)$ using the demand quantile function and i.i.d.\ uniform draws on $(0,1)$. Call a date \emph{low} if $U_t\le\rho$. This convention splits ties at $z^*$ so that each date is low with probability exactly $\rho$. The retailer need not observe these draws. A demand below $z^*$ always occurs on a low date, because $U_t>\rho$ gives $D_t\ge F^{-1}(\rho)=z^*$, so a window with positive surplus at stock $y\le z^*$ consists entirely of low dates.\footnote{Each of its demands is at most the window's total demand, which is below $y$, and $y\le z^*$.}

In each run of consecutive low dates, select disjoint windows of length $m$ backward from the end, leaving fewer than $m$ dates unused. The selected windows end on the run's last date and on the dates $m,2m,\ldots$ dates before it. Thus, given $m$ low dates starting at $i$, their window is selected if the number of consecutive low dates immediately after it is a multiple of $m$, including zero. This event has probability $(1-\rho)\sum_{j\ge0}\rho^{jm}=\lambda_m$\footnote{The number of consecutive low dates after the window equals $j$ with probability $\rho^j(1-\rho)$.} and is independent of the demands in the window and of stock $Y_i$, as it depends only on $U_{i+m},U_{i+m+1},\ldots$. Let $\bar Y_i=\min\{Y_i,z^*\}$. Conditional on $\bar Y_i=y$, a positive surplus $(y-D_i^{(m)})^+$ already implies that all $m$ dates are low. On this event, the window is selected exactly when the number of low dates after it is a multiple of $m$, an event with probability $\lambda_m$ that is independent of its demands and of $\bar Y_i$. The expected contribution from a selected window starting at $i$, counting zero if it is unselected, is therefore $\lambda_m\E(y-D^{(m)})^+$.

Each such surplus is bounded by actual expiry in its window, by Step~1 of the proof of Proposition~\ref{prop:packing}, as $Y_i\ge\bar Y_i$. Let $c_i$ be the retailer's cost on date $i$, its holding and lost-sales cost plus $w$ times the units expiring that day. As $g(Y_i)\ge g(\bar Y_i)$, because $g$ does not decrease above $z^*$, the disjointness of the selected windows gives, for every policy and every $n$,\footnote{As the selected windows are disjoint, no date's expiry is counted twice, so the expiry on dates $1,\ldots,n+m-1$ is at least the sum of the expiries within the selected windows that start on dates $1,\ldots,n$. Each of these expiries is at least the window's surplus $(\bar Y_i-D_i^{(m)})^+$, and when this surplus is positive, the window is selected with conditional probability $\lambda_m$, as shown above. The holding and lost-sales costs on dates after $n$ are nonnegative and are dropped.}
\[
 \E\sum_{i=1}^{n+m-1}c_i\ge\sum_{i=1}^{n}\E\big[g(\bar Y_i)+\lambda_m w(\bar Y_i-D_i^{(m)})^+\big],
\]
where the windows starting on dates $1,\ldots,n$ end by date $n+m-1$, and the expected holding and lost-sales cost on date $i$ is $\E g(Y_i)$ because $D_i$ is independent of $Y_i$. Dividing by $n$, using independence of $\bar Y_i$ and $D_i^{(m)}$ to bound each term on the right by the minimum below, as $\bar Y_i\in[0,z^*]$, and letting $n$ grow gives
\[
 C^*\ge\min_{0\le y\le z^*}\{g(y)+\lambda_m w\E(y-D^{(m)})^+\}
       =g(s_{\rm adj})+\lambda_m w\E(s_{\rm adj}-D^{(m)})^+,
\]
where the inequality holds for every policy and hence for the infimum $C^*$, and the equality holds because $s_{\rm adj}$, the smallest minimizer over $y\ge0$, is at most $z^*$, as shown after~\eqref{eq:weighted-target}.

\emph{Step 2. Bound the gain from moving the windows.}
Fix $0\le s\le z^*$ and set $\Phi_i=(s-D_i^{(m)})^+$, the positive surplus of the window starting on date $i$. In a run of at least $m$ low dates, that is, consecutive dates with $U_t\le\rho$, the all-low windows, whose dates are all low, start on every date of the run except the last $m-1$, and by Step~1, the last of these starts is selected, as are the starts $m,2m,\ldots$ dates before it. Within a run, group the possible starts of all-low windows into blocks of $m$ consecutive starts backward from the last, allowing a shorter first block. Each block $i_0,\ldots,i_1$ ends at a selected start. Disjoint windows use at most one start per block, because two windows whose starts differ by less than $m$ overlap, so a block contributes at most
\[
 \max_{i_0\le i\le i_1}\Phi_i\le \Phi_{i_1}+\sum_{i=i_0}^{i_1-1}(\Phi_i-\Phi_{i+1})^+
\]
by telescoping, since $\Phi_i=\Phi_{i_1}+\sum_{j=i}^{i_1-1}(\Phi_j-\Phi_{j+1})$ for $i_0\le i\le i_1$. For $m=1$ the sum is empty. By Step~1, only all-low windows have positive surplus, so $P_n(s)$ is at most the sum of these block bounds over the blocks of starts in periods $1,\ldots,n-m+1$, extending the final block if necessary. A date contributes a difference term with probability $(1-\lambda_m)\rho^m$, since it must start an all-low window and be unselected, which has probability $1-\lambda_m$ given that its window is all-low.

A date $i$ that contributes the term $(\Phi_i-\Phi_{i+1})^+$ starts an all-low window, and so does $i+1$, so the two windows cover the $m+1$ low dates $i,\ldots,i+m$, with $U_t\le\rho$ on each. Conditional on these dates being low, let $\tilde D_1,\ldots,\tilde D_{m+1}$ denote their demands, which are independent and remain i.i.d.\ given that $i$ is unselected, because once these dates are low, the selection of $i$ depends only on the dates after $i+m$. Moving the start back one day gains at most the smaller of the dropped demand $\tilde D_{m+1}$ and the earlier window's positive surplus, since the incoming demand $\tilde D_1$ is nonnegative.\footnote{As $\Phi_i=(s-\tilde D_1-\cdots-\tilde D_m)^+$ and $\Phi_{i+1}=(s-\tilde D_2-\cdots-\tilde D_{m+1})^+$, we have $\Phi_i-\Phi_{i+1}\le\Phi_i$, and lowering $\tilde D_1$ to zero can only raise $\Phi_i$, after which the two windows differ only in $\tilde D_{m+1}$, so $\Phi_i-\Phi_{i+1}\le\tilde D_{m+1}$.}

With $\tilde s=(s-\tilde D_1)^+$ and $\tilde D_2^{(m)}=\tilde D_2+\cdots+\tilde D_{m+1}$, we have $\Phi_i=(\tilde s-\tilde D_2^{(m)}+\tilde D_{m+1})^+$, as $((s-\tilde D_1)^+-d)^+=(s-\tilde D_1-d)^+$ for $d\ge0$. Hence, the difference term $(\Phi_i-\Phi_{i+1})^+$ has mean at most
\[
 \E\min\{\tilde D_{m+1},(\tilde s-\tilde D_2^{(m)}+\tilde D_{m+1})^+\}
 =\frac1m\E\sum_{j=2}^{m+1}\big(\tilde D_j-(\tilde D_2^{(m)}-\tilde s)^+\big)^+
 \le\frac{\E\tilde s}{m}=\frac{\E(s-D)^+}{m\rho},
\]
where the first equality uses $\min\{d,(\tilde s-\tilde D_2^{(m)}+d)^+\}=(d-(\tilde D_2^{(m)}-\tilde s)^+)^+$ for $d\ge0$ and exchangeability of $\tilde D_2,\ldots,\tilde D_{m+1}$, the inequality holds because the sum inside the expectation is at most $\tilde s$,\footnote{The sum is $\tilde D_2^{(m)}$ if $\tilde D_2^{(m)}\le\tilde s$. If $\tilde D_2^{(m)}>\tilde s$, each positive term is $\tilde D_j-(\tilde D_2^{(m)}-\tilde s)$, so if any term is positive, the sum is at most $\tilde D_2^{(m)}-(\tilde D_2^{(m)}-\tilde s)=\tilde s$. The identity in the first equality holds as both sides equal $d$ if $\tilde D_2^{(m)}\le\tilde s$ and $(\tilde s-\tilde D_2^{(m)}+d)^+$ if $\tilde D_2^{(m)}>\tilde s$.} and the last equality holds because $\tilde D_1$ has the distribution of $D$ given a low date and $(s-D)^+>0$ requires a low date, so $\E\tilde s=\E(s-D)^+/\rho$, the mean positive surplus of a single low day at stock $s$.

By Proposition~\ref{prop:packing}, summing the block bounds, taking expectations, and dividing by the horizon length gives in the limit
\[
 W(s)\le\lambda_m\E(s-D^{(m)})^++\frac{(1-\lambda_m)\rho^{m-1}}{m}\E(s-D)^+,
\]
as extending the final block of starts adds at most $m$ terms bounded by $s$.\footnote{The selected starts contribute $\lambda_m\E(s-D^{(m)})^+$ per date, by the argument in Step~1, and each date contributes a difference term with probability $(1-\lambda_m)\rho^m$ and expected size at most $\E(s-D)^+/(m\rho)$, which gives the second term.} Since $C(s_{\rm adj})=g(s_{\rm adj})+wW(s_{\rm adj})$, applying this bound at $s_{\rm adj}$ and subtracting the lower bound of Step~1 gives
\[
 C(s_{\rm adj})-C^*\ \le\ \frac{w(1-\lambda_m)\rho^{m-1}}{m}\E(s_{\rm adj}-D)^+\ \le\ \frac{wB}{mh}\,\rho^m\,\frac{1-\rho^{m-1}}{1-\rho^m},
\]
where the last inequality uses $h\E(s_{\rm adj}-D)^+\le h\E(z^*-D)^+\le B$ and $1-\lambda_m=\rho(1-\rho^{m-1})/(1-\rho^m)$. With $C^*\le C_1\le C(s_{\rm adj})$, this proves~\eqref{eq:sharp-finite}, including $m=1$, where the bound is zero.

\emph{Step 3. Construct a demand distribution.} To attain the asymptote, we choose a distribution for which raising stock saves exactly as much in holding and shortage cost as it adds to the expected surplus cost of the last window of a run.
Fix $0<\epsilon<1/2$. For large $m$, choose $q\in(0,\rho)$ satisfying
\[
 (p+h)(\rho-q)=w(1-q)q^m,
\]
which exists by continuity, because the two sides reverse order as $q$ rises from zero to $\rho$.\footnote{At $q=0$, the left side $(p+h)\rho$ is positive and the right side is zero, and at $q=\rho$, the reverse holds.} Since $0<q<\rho$, the right side is at most $w\rho^m$, so $\rho-q\le w\rho^m/(p+h)$. Bernoulli's inequality then gives
\[
 1\ \ge\ \frac{q^m}{\rho^m}\ =\ \Big(1-\frac{\rho-q}{\rho}\Big)^m\ \ge\ 1-\frac{m(\rho-q)}{\rho}\ \ge\ 1-\frac{mw\rho^{m-1}}{p+h},
\]
so $q^m/\rho^m\to1$ as $m$ grows, because $m\rho^{m-1}\to0$ for $\rho<1$. Write $\alpha=1-q$, $v=(1-\epsilon)/(m\epsilon)$, and let demand equal $1,v,0$ with respective probabilities $\alpha,q\epsilon,q(1-\epsilon)$, where $v<1$ for large $m$. Then $z^*=1$, because $\Prb(D\le y)=q<\rho$ for $v\le y<1$ and $\Prb(D\le1)=1$, $B=hq(1-\epsilon v)$, the holding cost $h[q\epsilon(1-v)+q(1-\epsilon)]$ at stock one, and
\[
 g(y)\ge B+w\alpha q^m(1-y),\qquad 0\le y\le1,
\]
with equality on $[v,1]$, where the slope of $g$ is $(p+h)q-p=$ $hq-p\alpha=-w\alpha q^m$, the last equality being the equation for $q$. Convexity gives the inequality below $v$, as the convex function $g$ lies above the line through its linear piece on $[v,1]$, which is the line $B+w\alpha q^m(1-y)$.

Consider runs of consecutive days with demand below one. In each run of length at least $m$, charge the surplus of the last window, even if negative. Such a window starts on a given date with probability $\alpha q^m$, independently of the available stock, and its mean demand is $m\epsilon v=1-\epsilon$.\footnote{A date starts this window when its demand and the next $m-1$ demands are below one and the following demand is one. This event depends only on demands from that date on, so it is independent of the available stock. Given the event, each demand in the window equals $v$ with probability $\epsilon$ and zero otherwise, independently.} Hence, conditional on stock $y\in[0,1]$, the mean cost counting only this charge for expiry is
\[
 g(y)+w\alpha q^m(y-1+\epsilon)\ \ge\ B+w\alpha q^m\epsilon
\]
with equality for $y\in[v,1]$, where the inequality follows from the lower bound on $g$ above. We compare actual expiry with this charge. Charged windows lie in different runs, so they are disjoint, and a window containing a demand of one has nonpositive surplus at stock at most one.

\emph{Step 4. Compare fixed and adaptive orders.}
If a run has length $m+j$, where $1\le j\le\sqrt m$, and begins with $j$ zeros, a fixed target's first window has at least as much surplus as its last. The difference is the sum of the last $j$ demands, with conditional mean $j\epsilon v$, because dropping the first $j$ demands of the run, which are zero, and adding its last $j$ demands turns the first window's demand into the last window's demand. Such runs start with probability $\alpha^2q^{m+j}(1-\epsilon)^j$.\footnote{Such a run needs a demand of one the day before, then $j$ zeros, $m$ demands below one, and a demand of one.} Different runs are disjoint. For a fixed target $s\in[0,1]$, Proposition~\ref{prop:packing} therefore gives expiry at least the charge of Step~3 in every run of length at least $m$, plus the sum of the last $j$ demands in each run of this form, because windows chosen in different runs are disjoint. Adding the expected charge from Step~3 gives $C(s)\ge B+w\alpha q^m\epsilon$ plus $w$ times the expected extra expiry per period. Since a fixed target above one only raises $g$ and cannot lower expiry by Proposition~\ref{prop:packing}, we obtain
\[
 C_1\ge B+w\alpha q^m\epsilon+w\alpha^2q^m\epsilon v\sum_{1\le j\le\sqrt m}j[q(1-\epsilon)]^j.
\]

Now order up to $\min\{1,\max\{1-\sqrt m\,v,I_t+v\}\}$. The stock stays in $[1-\sqrt m\,v,1]\subset[v,1]$ for large $m$, because the request lies in $[1-\sqrt m\,v,1]$ and the carryover is at most the previous day's stock, which is at most one by induction, so the signed charge gives exactly $B+w\alpha q^m\epsilon$ by Step~3. Runs shorter than $m$ have no expiry, by Proposition~\ref{prop:packing}, as every window that meets such a run also contains a demand of one. Consider a run of length $m+j$, where $0\le j\le\sqrt m$, and number its dates from one. The first stock is $1-\sqrt m\,v$, as the store opens empty after the demand of one that precedes the run and $1-\sqrt m\,v\ge v$ for large $m$, and $Y_{i+1}-Y_i=v-D_i$ for $i\le\sqrt m$.\footnote{For $i\le\sqrt m<m$, no unit has expired by date $i$, as units arrived from date one on, and demands in the run are at most $v<Y_i$, so $I_{i+1}=Y_i-D_i$. As $Y_i\le1-(\sqrt m-i+1)v$, the request $I_{i+1}+v$ is in $[1-\sqrt m\,v,1]$, so $Y_{i+1}=I_{i+1}+v$.} For $1\le i\le j$, moving the start from $i$ to $i+1$ changes the surplus by
\[
 (Y_{i+1}-Y_i)-(D_{i+1}^{(m)}-D_i^{(m)})=(v-D_i)-(D_{i+m}-D_i)=v-D_{i+m}\ge0,
\]
where the first equality uses $Y_{i+1}-Y_i=v-D_i$, valid as $i\le j\le\sqrt m$, and $D_{i+1}^{(m)}-D_i^{(m)}=D_{i+m}-D_i$, and the inequality holds because every demand in this run is at most $v$. Since $j<m$, at most one window can be selected. Proposition~\ref{prop:packing} therefore gives expiry equal to the positive part of the last surplus, as the surpluses of the run's windows increase with the starting date and windows that reach outside the run have nonpositive surplus. This expiry exceeds the signed charge only when lifetime demand exceeds $1-\sqrt m\,v$, because the last window's stock is at least $1-\sqrt m\,v$, and the excess is then at most that demand. Conditional on the run length, lifetime demand is $v$ times a binomial count with parameters $m$ and $\epsilon$. This demand is bounded by $mv$, has mean $1-\epsilon$, and exceeds $1-\sqrt m\,v$ with probability exponentially small in $m$ by the Chernoff bound for binomial counts, since $\sqrt m\,v\to0$ as $m$ grows, so that $1-\sqrt m\,v$ exceeds the mean by at least $\epsilon/2$ for large $m$. Runs of lengths $m$ through $m+\sqrt m$ start with probability at most $q^m$, so their expected excess expiry per period is $o(q^m/m)$, as each excess is at most $mv=(1-\epsilon)/\epsilon$, which does not depend on $m$.

For runs of length $m+j$ with $j>\sqrt m$, expiry is at most $(m+j)/m$ and the signed surplus is at least $-mv$, as at most $(m+j)/m$ disjoint windows fit in the run, each with surplus at most one, and the last window's demand is at most $mv$. These runs contribute at most $\alpha^2\sum_{j>\sqrt m}q^{m+j}((m+j)/m+mv)=O(q^{m+\sqrt m})$ excess expiry per period. Since $q^{\sqrt m}\le\rho^{\sqrt m}=o(1/m)$ and $w$ is fixed, the feasible policy gives $C^*\le B+w\alpha q^m\epsilon+o(q^m/m)$, namely $B+w\alpha q^m\epsilon$ plus $w$ times the two excesses. These per-period comparisons follow by renewal reward at demands of one, which empty the store, and the intervening runs have geometric tails, so their lengths have finite mean.

Finally, $B+w\alpha q^m\epsilon\to h\rho$ and $m\epsilon v=1-\epsilon$.\footnote{The limit holds because $q\to\rho$, $\epsilon v=(1-\epsilon)/m\to0$, and $w\alpha q^m\epsilon\to0$.} Subtracting the adaptive upper bound from the fixed lower bound and using $\epsilon v=(1-\epsilon)/m$ gives
\[
 C_1-C^*\ \ge\ \frac{w\alpha^2q^m(1-\epsilon)}{m}\sum_{1\le j\le\sqrt m}j[q(1-\epsilon)]^j-o(q^m/m).
\]

We multiply both sides by $m/\rho^m$ and divide by $C^*$, which tends to $h\rho$ because $B\le C^*\le B+w\alpha q^m\epsilon+o(q^m/m)$ and $B=hq(1-\epsilon v)\to h\rho$. As $m\to\infty$, we have $\alpha\to1-\rho$ and $q^m/\rho^m\to1$, and using $\sum_{j\ge1}j[\rho(1-\epsilon)]^j=\rho(1-\epsilon)/[1-\rho(1-\epsilon)]^2$, which holds as $0<\rho(1-\epsilon)<1$, gives\footnote{The identity follows from differentiating the geometric series term by term in its ratio and multiplying by the ratio. After the multiplication and division, the bound on $C_1-C^*$ gives a lower bound on $(m/\rho^m)(C_1/C^*-1)$, namely $w\alpha^2(1-\epsilon)(q^m/\rho^m)\sum_{1\le j\le\sqrt m}j[q(1-\epsilon)]^j/C^*$ minus $o(q^m/\rho^m)/C^*$, which vanishes as $q<\rho$. The sum tends to $\rho(1-\epsilon)/[1-\rho(1-\epsilon)]^2$ by dominated convergence, as $q\to\rho$, $m\to\infty$, and each term is at most $j[\rho(1-\epsilon)]^j$, so the lower bound tends to $w(1-\rho)^2(1-\epsilon)\rho(1-\epsilon)/\{h\rho[1-\rho(1-\epsilon)]^2\}$, the right side of the display. The supremum over $D$, taken over distributions with $C^*>0$, is at least the value at the distribution constructed above, where $C^*\ge B>0$.}
\[
 \liminf_{m\to\infty}\frac m{\rho^m}\sup_D\left(\frac{C_1}{C^*}-1\right)
 \ge\frac wh\,\frac{(1-\rho)^2(1-\epsilon)^2}{[1-\rho(1-\epsilon)]^2}.
\]
Letting $\epsilon\downarrow0$ gives $w/h$, so the liminf is at least $w/h$ for the best fixed target, and also for $s_{\rm adj}$, as $C(s_{\rm adj})\ge C_1$. The matching upper bound for both targets follows from~\eqref{eq:sharp-finite} and $B\le C^*$, which give $C(s_{\rm adj})/C^*-1\le(w/(mh))\rho^m(1-\rho^{m-1})/(1-\rho^m)$, where $(1-\rho^{m-1})/(1-\rho^m)\to1$. \Halmos\endproof

\subsection{The Expiry Cost and the Fixed-Target Guarantee}\label{app:expiry-cost}

\proof{Proof of Proposition~\ref{prop:lifetime-cost}.} Under $z^*$, each expired unit incurs holding cost $mh$,\footnote{An expired unit remains after demand in all $m$ periods of its life, and each unit left after demand costs $h$.} so the long-run holding cost per period at $z^*$, which is $h\E(z^*-D)^+$, includes $mhW(z^*)$. Thus, $mhW(z^*)\le h\E(z^*-D)^+\le B$ and $C_1-B\le C(z^*)-B=wW(z^*)\le wB/(mh)$. By the first inequality in~\eqref{eq:fixed-guarantee}, $C_1-C^*\le\xfix(C_1-B)\le\xfix wB/(mh)$, and by~\eqref{eq:sharp-finite}, $C_1-C^*\le(wB/(mh))\rho^m(1-\rho^{m-1})/(1-\rho^m)$, so $C_1-C^*\le\tau_mB$. The second inequality in~\eqref{eq:fixed-guarantee} gives $C_1-C^*\le(\Rfix-1)(C^*-B)$. Together,
\[
 C_1-C^*\le\min\{\tau_m B,(\Rfix-1)(C^*-B)\}.
\]
The first term increases with $B$ and the second decreases, so for $0\le B\le C^*$, their minimum is largest when they are equal, at $B=(\Rfix-1)C^*/(\Rfix-1+\tau_m)$. Hence,
\[
 C_1-C^*\ \le\ \frac{(\Rfix-1)\tau_m}{\Rfix-1+\tau_m}\,C^*,
\]
which gives the first bound in~\eqref{eq:combined-guarantee}. The factor $(\Rfix-1)\tau_m/(\Rfix-1+\tau_m)$ increases with $\tau_m$, and $\tau_m\le\xfix w/(mh)$. Replacing $\tau_m$ by $\xfix w/(mh)$ and using $\Rfix-1=\xfix/(1-\xfix)$ gives the factor $1+\xfix w/(mh+(1-\xfix)w)=(mh+w)/(mh+(1-\xfix)w)$, which is the second bound.\Halmos\endproof

\subsection{Exact Optimality and the Additive Cost Bound}\label{app:fixed-optimality}

\proof{Proof of Theorem~\ref{thm:exact-target}.}
\emph{Lowering the first order.} Consider a clearing cycle that starts with an empty shelf. Request $s-u$ on the first date and $s$ thereafter, with $0\le u\le s\le z^*$. Compared with a fixed target $s$, this changes only the first window's surplus, because expiry depends only on the requests, and only the first request changes. By Proposition~\ref{prop:packing}, the best total surplus among collections that omit this window is unchanged. The best total among those that take it falls by $u$. The difference between the unrestricted maximum and the maximum omitting the first window is precisely $R_1(s)$ from Online Appendix~\ref{app:base-cal}, as $R_1(s)=P_{1:L}(s)-P_{2:L}(s)$ for a block ending in the cycle's clearing demand. Thus, expiry falls by $\min\{u,R_1(s)\}$,\footnote{Lowering the best total that takes the first window by $u$ lowers the maximum by $u$ if this total exceeds the other by at least $u$, by the excess $R_1(s)$ if it exceeds the other by less, and not at all otherwise.} also when the cycle is shorter than $m$, in which case both are zero. The available stock changes only on the first day, where it falls from $s$ to $s-u$, as from the second day on the carryover is at most $s$. With mean cycle length $1/\alpha$, the saving per period is therefore $\alpha\Psi_s(u)$ by the renewal reward theorem, as $R_1(s)$ has the distribution of $R(s)$ by Step~1 of the proof of Proposition~\ref{prop:calibrated-stock}, where
\[
 \Psi_s(u)= w\E\min\{u,R(s)\}-[g(s-u)-g(s)].
\]

For $s>0$, bounded convergence gives
\begin{equation}\label{eq:saving-slope}
 \Psi'_{s,+}(0)=wb(s)-p+(p+h)\Prb(D<s),
\end{equation}
since $b(s)=\Prb(R(s)>0)$ and the right derivative of $\min\{u,R(s)\}$ at zero is the indicator of positive expiry.\footnote{The difference quotients of $\min\{u,R(s)\}$ in $u$ lie in $[0,1]$, which justifies bounded convergence, and the function $-g(s-u)$ has right derivative $g'_-(s)=(p+h)\Prb(D<s)-p$ at $u=0$, the left derivative of $g$ at $s$.} A positive derivative rules out optimality of $s$, because lowering the first request of every cycle by a small $u>0$ then saves $\alpha\Psi_s(u)>0$ per period. At $s=z^*$, the derivative~\eqref{eq:saving-slope} is nonpositive exactly when the condition of Theorem~\ref{thm:exact-target} holds, so this argument proves that the condition is necessary for the newsvendor target $z^*$ to attain the unrestricted optimum.

\emph{Bounding the saving from any policy.} For $s=z^*$ and a capped stationary policy with stock $Y_0$ and mean expiry $V$, subtract~\eqref{eq:reverse-charge} from $W(s)=\E R(s)$, which gives $W(s)-V\le\E\min\{R(s),s-Y_0\}$.\footnote{As $Y_0\le z^*=s$, we have $(s-Y_0)^+=s-Y_0$ and $R(s)-(R(s)-(s-Y_0))^+=\min\{R(s),s-Y_0\}$.} Multiplying by $w$, adding $g(s)-\E g(Y_0)$, and using the independence of $R(s)$ and $Y_0$ gives
\[
 C(s)-\E g(Y_0)-wV\le \E\Psi_s(s-Y_0).
\]
The concave function $\Psi_s$ starts at zero, where concavity holds because $u\mapsto\E\min\{u,R(s)\}$ is concave and $g$ is convex. If the derivative in~\eqref{eq:saving-slope} is nonpositive, then $\Psi_s(u)\le\Psi'_{s,+}(0)u\le0$ for $0\le u\le s$, so $C(s)\le\E g(Y_0)+wV$ for every capped stationary policy, and Lemma~\ref{lem:cycles} proves optimality, which shows that the condition of Theorem~\ref{thm:exact-target} is sufficient. Finally, $R_1(s)\le(s-D_1^{(m)})^+$ by~\eqref{eq:increments}, as the subtracted expiries are nonnegative, so $b(s)\le\Prb(D_1^{(m)}<s)$. Replacing $b(z^*)$ by this upper bound in the condition of Theorem~\ref{thm:exact-target} gives the sufficient condition~\eqref{eq:inventory-screen}.\Halmos\endproof

\proof{Proof of Lemma~\ref{lem:target-necessary}.} If the fixed target $s$ attains the unrestricted optimum, no fixed target costs less, so $C'_+(s)\ge0$, which is the first condition, as $C'_+(s)=(p+h)\Prb(D\le s)-p+wW'_+(s)$. By the first part of the proof of Theorem~\ref{thm:exact-target}, optimality also requires $\Psi'_{s,+}(0)\le0$, which is the second condition by~\eqref{eq:saving-slope} for $s>0$. At $s=0$, the second condition holds as nothing expires, so $b(0)=0$.

Suppose demand is continuous, $m\ge2$ and $s<z^*$. In~\eqref{eq:increments}, conditional on all demands after $i$, equality inside the positive part fixes $D_i$ at a single value, because the later expiries $R_j(s)$, $j>i$, depend only on demands after $i$. Thus, ties have probability zero. Without a tie, a mark requires the expression inside the positive part to be positive, and hence requires positive expiry. By Step~1 of the proof of Proposition~\ref{prop:calibrated-stock}, therefore, $W'_+(s)=\Prb(Z_i(s)=1)\le\Prb(R_i(s)>0)=b(s)$. If both conditions held, we would have
\[
 0<p-(p+h)F(s)\le w W'_+(s)\le wb(s)\le p-(p+h)F(s),
\]
where the first inequality holds because $F(s)<p/(p+h)$ for $s<z^*$, the second is the first condition, and the last is the second condition, as $\Prb(D<s)=F(s)$ for continuous demand. Hence, $w>0$, $b(s)>0$, and the weak inequalities hold with equality, so $\Prb(Z_i(s)=1)=\Prb(R_i(s)>0)$. As marks imply positive expiry, the mark and positive expiry events would agree almost surely on each date.

However, $b(s)>0$ requires $\Prb(D_1^{(m)}<s)>0$, since positive expiry on date one requires $D_1^{(m)}<s$ by~\eqref{eq:increments}, and $\Prb(D_1^{(m)}<s)>0$ implies $\Prb(D<s/m)>0$, since otherwise each of the $m$ demands would be at least $s/m$ almost surely. With positive probability the first $m+1$ demands are below $s/m$, $D_1<D_{m+1}$, and $D_{m+2}\ge z^*$.\footnote{Conditional on the first $m+1$ demands being small, their first and last are exchangeable and distinct almost surely, so $D_1<D_{m+1}$ with conditional probability one half, and $\Prb(D\ge z^*)>0$, as $\Prb(D<z^*)\le p/(p+h)$.} Take the block of dates $1,\ldots,m+2$, which ends in a clearing demand. Every window starting on a date $j\ge3$ contains date $m+2$, so $R_j(s)=0$. On this event, therefore,~\eqref{eq:increments} gives $R_2(s)=(s-D_2^{(m)})^+=s-D_2^{(m)}>0$, as $D_2^{(m)}<s$, and $R_1(s)=(s-D_1^{(m)}-R_2(s))^+=D_{m+1}-D_1>0$, using $m\ge2$. Both dates then have positive expiry, so both would be marked almost surely, but at most one of them can be marked, as they lie within $m$ consecutive dates. This contradiction rules out every $s<z^*$, so a fixed target that attains the unrestricted optimum, capped at $z^*$ if higher, must be $z^*$, which proves the last claim of Lemma~\ref{lem:target-necessary}.\Halmos\endproof

\proof{Proof of Proposition~\ref{prop:additive-target}.} We first show that lowering the stock from $s_0$ to $y$ saves at most as much expiry cost as it adds in holding and shortage cost. For $0\le y\le s_0$, the bound $R_1(s_0)\le(s_0-D_1^{(m)})^+$ and the definition of $s_0$ give
\[
 w\E\min\{R(s_0),s_0-y\}\le w\E[(s_0-D^{(m)})^+-(y-D^{(m)})^+]\le g(y)-g(s_0),
\]
where the first inequality holds because $R(s_0)$ has the distribution of $R_1(s_0)$ and $\min\{(s_0-d)^+,s_0-y\}=(s_0-d)^+-(y-d)^+$ for every lifetime demand $d\ge0$, and the second because $s_0$ minimizes $g(s)+w\E(s-D^{(m)})^+$. For $y>s_0$, $g(y)\ge B$. Thus, writing $\tilde g(y)=g(y)+w\E[(R(s_0)-(s_0-y)^+)^+]$, the preceding inequality gives $\tilde g(y)\ge g(s_0)+wW(s_0)$ below $s_0$,\footnote{Here, $(R(s_0)-(s_0-y))^+=R(s_0)-\min\{R(s_0),s_0-y\}$ and $\E R(s_0)=W(s_0)$.} and $\tilde g(y)\ge B+wW(s_0)$ above it. As $g(s_0)\ge B$, the two bounds together give $\tilde g\ge B+wW(s_0)$ on all of $[0,z^*]$.

By~\eqref{eq:reverse-charge} at $s=s_0$,\footnote{The target $s_0$ is at most $z^*$ because the inequality defining $s_0$ holds at $z^*$.} with $R(s_0)$ independent of $Y_0$, the average cost $\E g(Y_0)+wV$ of any capped stationary policy is at least $\E\tilde g(Y_0)\ge B+wW(s_0)$. For $z^*>0$, Lemma~\ref{lem:cycles} therefore gives $C^*\ge B+wW(s_0)$, so $C(s_0)-C^*\le g(s_0)+wW(s_0)-B-wW(s_0)=g(s_0)-g(z^*)$. If $z^*=0$, then $s_0=0$ and the fixed target $s_0$ attains $B=C^*$, so both sides of the claim are zero.\Halmos\endproof

\subsection{The Two-Day Example}\label{app:two-day}

\enlargethispage{\baselineskip}In the example from Section~\ref{sec:count-levels}, the shelf life is two days, demand takes values $0,1,2$ with probabilities $(1,2,1)/4$, and $(h,p,w)=(1,50,65)$. For fixed base stock $s$ and usable carryover $I$ at the start of a day, the retailer orders $s-I\ge0$, so its available stock is $s$. Expiry is $(I-D)^+$, and tomorrow's carryover is $\min\{s-I,(s-D)^+\}$ because only today's fresh units can remain until tomorrow. At base stock $s=1+u$, $0<u<1$, the carryover states $0,u,1,1+u$ have stationary probabilities $(20,32,8,5)/65$.\footnote{Let $\nu_I$ denote the probability of carryover $I$. From carryover $0$, demands $0,1,2$ lead to carryovers $1+u,u,0$, from $u$ to $1,u,0$, from $1$ to $u,u,0$, and from $1+u$ always to $0$. Then $\nu_{1+u}=\nu_0/4$, $\nu_1=\nu_u/4$, and $\nu_0=(1-\nu_{1+u})/4+\nu_{1+u}$. These three balances and the normalization $\nu_0+\nu_u+\nu_1+\nu_{1+u}=1$ determine the four probabilities: the first and third give $\nu_0=4/13$ and $\nu_{1+u}=1/13$, and the second with the normalization gives $\nu_u=32/65$ and $\nu_1=8/65$.} Thus, mean expiry is $(13+47u)/260$ per day, since the expected expiry $\E(I-D)^+$ is $u/4$, $1/4$, and $(1+3u)/4$ at carryover $u$, $1$, and $1+u$, and zero at carryover zero, while the expected holding and lost-sales cost is $g(1+u)=(51-47u)/4$, as the expected leftover is $(1+3u)/4$ and the expected shortage is $(1-u)/4$. With $w=65$, the expiry cost is $(13+47u)/4$, so the base-stock cost is $(51-47u)/4+(13+47u)/4=16$ at every base stock strictly between one and two. As this cost is continuous and convex in the base stock (Section~\ref{sec:model}), it also equals $16$ at one and two and is at least $16$ elsewhere, so the best base-stock cost is $C_1=16$.

Under the one-unit order, the store moves from zero carryover to one on zero demand and from one to zero on demand of two, because with one carried unit it holds two units, and the fresh unit is sold only when demand is two. Each transition has probability $1/4$, so the store opens with either amount equally often. A unit expires only when the store opens with one unit and demand is zero, an event with probability $1/8$. Since $g(1)=51/4$ and $g(2)=1$, the average daily cost is $[g(1)+g(2)]/2+65/8=15$, one cost unit per day below the best base-stock cost of $16$.

To verify that the one-unit order attains the unrestricted optimum, define ${\phi(I)=9I+33(I-1)^+}$ for carryover $0\le I\le2$, a bounded function that we use to bound every policy's cost from below. As the model allows divisible orders, carryover and stock can be fractional even with integer demand, and since no policy needs stock above the newsvendor target $z^*=2$ (Section~\ref{sec:model}), it suffices to consider $0\le I\le y\le2$, where $y$ is the available stock. A day with carryover $I$ and stock $y$ has expected cost $g(y)+65\E(I-D)^+$, as only carried units can expire, and leaves carryover ${I'=\min\{y-I,(y-D)^+\}}$. The lines $I=1$, $y=1$ and $y=I+1$ cut this region into four triangles with corners among $(0,0),(0,1),(0,2),(1,1),(1,2),(2,2)$. On each triangle, the expression ${g(y)+65\E(I-D)^++\E\phi(I')-\phi(I)}$ is affine\footnote{Demand is integer-valued, so $g(y)$ and $\E(I-D)^+$ are affine between integers, and for each demand, the next carryover is affine on each triangle and on one side of the kink of $\phi$ at one, so $\E\phi(I')$ is affine there.} and hence smallest at a corner, and its values at these corners are $50,15,73/4,20,15,15$. As all are at least $15$, every feasible decision has expected cost $g(y)+65\E(I-D)^+$ at least $15+\phi(I)-\E\phi(I')$. Taking expectations and summing over dates, the $\phi$ terms cancel except those of the first and last dates, which are at most $\phi(2)=51$, so dividing by the number of dates and letting it grow gives $C^*\ge15$, the daily cost of the one-unit order.

\subsection{Choosing Among Targets Using On-Hand Inventory}\label{app:count-proof}

Throughout this proof, $s^*$ is a best fixed target, $F$ is the daily demand distribution function, $M$ bounds its density, and $I$ is the inventory on hand before ordering. Recall the score $\mathcal L_I(r)$ and demand quantity $T_I$ in~\eqref{eq:count-rule}. The menu starts at $s^*$ and its spacing is determined by $\mu=\beta/\mathcal H$, with $\beta=p-(p+h)F(s^*)$, $\bar w=w\Prb(D_1^{(m-1)}\le z^*)$, and $\mathcal H=(p+h+\bar w)M$. The comparison is between choosing the target with the lowest score on this menu and keeping $s^*$ every period.

\proof{Proof of Proposition~\ref{prop:count-levels}.} We first show that the cutoffs select the lowest score, and then bound the expiry from raising one day's target and sum over dates. A burst of demand then gives a savings bound, and evaluating it for each menu shows when two targets strictly improve on one.

\emph{Step 1. Show that the cutoffs select the lowest score.} Since $F(z^*)=p/(p+h)$ and $F$ has density bounded by $M$, we have $0\le\beta\le(p+h)M(z^*-s^*)$, because $\beta=(p+h)[F(z^*)-F(s^*)]$ and $s^*\le z^*$. Thus, $s^*+\mu\le z^*$, as $\mu=\beta/\mathcal H\le(p+h)M(z^*-s^*)/((p+h+\bar w)M)\le z^*-s^*$. For $s^*<z^*$, the fixed-target optimality condition $C'_+(s^*)=(p+h)F(s^*)-p+wW'_+(s^*)\ge0$ gives $\beta\le wW'_+(s^*)$, and the proof of Proposition~\ref{prop:calibrated-stock} gives $W'_+(s^*)\le\Prb(D_1^{(m)}\le s^*)$. At $s^*=z^*$ we have $\beta=0$. In either case $\beta\le w\Prb(D_1^{(m)}\le s^*)\le\bar w$, because $D_1^{(m)}\ge D_1^{(m-1)}$ for nonnegative demand and $s^*\le z^*$. At $I=0$, we have $T_0=D_1^{(m)}$, as $\max\{0,D_1^{(m-1)}\}=D_1^{(m-1)}$, so the right derivative of $\mathcal L_0$ at $s^*$ is $-\beta+w\Prb(D_1^{(m)}\le s^*)\ge0$,\footnote{Here, $-\beta=g'(s^*)$, and $w\Prb(T_0\le s^*)$ is the right derivative of $w\E(r-T_0)^+$ at $r=s^*$.} and hence the convex function $\mathcal L_0$ is nondecreasing on $[s^*,z^*]$, since its slopes increase.

Fix the total usable inventory $I$ on hand before ordering. Convexity of $\mathcal L_I$ and equal target spacing imply that the score differences $\mathcal L_I(r_j)-\mathcal L_I(r_{j-1})$ increase weakly with $j$. Each difference is nonnegative when $I=0$, because $\mathcal L_0$ is nondecreasing on $[s^*,z^*]$. As $I$ increases, $T_I$ increases weakly, so the extra expiry charge for the higher of the two targets decreases weakly and continuously.\footnote{This charge is $w\E[(r_j-T_I)^+-(r_{j-1}-T_I)^+]$, whose integrand is nonincreasing in $T_I$ and lies in $[0,r_j-r_{j-1}]$, and $T_I$ is continuous in $I$, so dominated convergence makes the charge continuous in $I$ as well.} The difference is therefore negative exactly for $I>\bar I_j$, with $\bar I_j=\infty$ if it is never negative, since a continuous nonincreasing function that is nonnegative at zero is nonnegative exactly on an interval starting at zero. The improving steps form an initial segment, because if the step to $r_j$ lowers the score at $I$, so does every earlier step, as the differences increase with $j$. Counting them selects the smallest minimizing target, even at zero inventory or coincident cutoffs, as the score falls strictly along the improving steps and rises weakly after them, so counting stops at a minimizer.

\emph{Step 2. Bound the cost of raising one day's target.} Fix a demand sequence over $n$ dates starting from an empty store. By Proposition~\ref{prop:packing}, total expiry depends only on the sequence of requests and equals the largest sum of surpluses over any collection of disjoint lifetime windows. Each selected window contributes its starting target minus demand over its $m$ dates, and disjoint windows count each expired unit at most once. We pass from the fixed requests to the rule's requests one date at a time, from first to last, so the rule's total expiry minus the fixed target's is the sum of the changes at these steps. When date $i$'s request changes, the old and new request sequences agree through date $i-1$, so both leave the rule's inventory $I_i$ on hand before ordering on date $i$.

Consider the window from $i$ through $i+m-1$. If we select it, every other selected window must end before $i$ or start after $i+m-1$. Let $P^{\rm out}$ be the largest total surplus obtainable from those outside windows. The selected window itself contributes $r-D_i^{(m)}$, so the largest total including it is $P^{\rm out}+r-D_i^{(m)}$. If we omit it, other windows may overlap its dates, provided they are disjoint from one another. Let $P^{\rm omit}$ be the largest total surplus obtainable in this case.

To bound $P^{\rm omit}$, choose disjoint windows that attain total expiry through date $i+m-2$, which exist by Proposition~\ref{prop:packing} applied to the first $i+m-2$ dates. They account for all expiry before $i$ and at least $(I_i-D_i^{(m-1)})^+$ additional units, because all $I_i$ units on hand before ordering on date $i$ arrived by date $i-1$, so they must sell or expire by $i+m-2$, and at most $D_i^{(m-1)}$ of them sell on dates $i,\ldots,i+m-2$. None is the window starting at $i$, which ends one day later. The windows before $i$ and after $i+m-1$ can be chosen independently. Adding the largest surplus attainable after $i+m-1$ therefore gives $P^{\rm omit}\ge P^{\rm out}+(I_i-D_i^{(m-1)})^+$.

Total expiry at request $r$ is consequently $P^{\rm omit}+(r-[D_i^{(m)}+P^{\rm omit}-P^{\rm out}])^+$, because by Proposition~\ref{prop:packing} it is the larger of $P^{\rm omit}$ and $P^{\rm out}+r-D_i^{(m)}$, and neither $P^{\rm omit}$ nor $P^{\rm out}$ depends on the request on date $i$. The quantity in square brackets is at least $D_{i+m-1}+\max\{I_i,D_i^{(m-1)}\}$.\footnote{Here, $D_i^{(m)}=D_i^{(m-1)}+D_{i+m-1}$ and $D_i^{(m-1)}+(I_i-D_i^{(m-1)})^+=\max\{I_i,D_i^{(m-1)}\}$.} Conditional on the history through the order on date $i$, this lower bound has the distribution of $T_{I_i}$, as $D_i,\ldots,D_{i+m-1}$ are independent of that history. An increase from $s^*$ to $r\ge s^*$ therefore adds at most $\E[(r-T_{I_i})^+-(s^*-T_{I_i})^+]$ to expected expiry, because the expiry added by this increase does not increase with the quantity in square brackets, so it is largest at the lower bound. 

A request in the final $m-1$ dates adds no expiry within the horizon. On every date, the rule's available stock lies between its request $r$ and $z^*$,\footnote{This stock is at most $z^*$, as the rule's requests and carryover never exceed $z^*$.} where $g$ is nonincreasing, so its expected holding and shortage cost is at most $g(r)$. The fixed target's carryover never exceeds $s^*$, so its available stock is exactly $s^*$ and its expected holding and shortage cost is $g(s^*)$. As $\mathcal L_{I_i}(r)=g(r)+w\E(r-T_{I_i})^+$, these bounds show that date $i$ contributes at least $g(s^*)-g(r)-w\E[(r-T_{I_i})^+-(s^*-T_{I_i})^+]=$ $\mathcal L_{I_i}(s^*)-\mathcal L_{I_i}(r)$ to the expected saving over the fixed target, given the history up to date $i$.

\emph{Step 3. Bound savings using demand alone.} Relative to the fixed target $s^*$, choosing among the targets $\mathcal S$ of $\pi_K$ or $\pi_\infty$ at on-hand inventory $I$ reduces the score by
\[
 \operatorname{gain}_{\mathcal S}(I)=\mathcal L_I(s^*)-\min_{r\in\mathcal S}\mathcal L_I(r).
\]
It is nonnegative as $s^*$ is available. It is nondecreasing in $I$ because the extra expiry charge of each $r\ge s^*$ falls as $I$ rises, as shown in Step~1. On date $i$, the rule's request minimizes $\mathcal L_{I_i}$ over $\mathcal S$, so date $i$ contributes at least $\operatorname{gain}_{\mathcal S}(I_i)$, and the rule saves at least $\sum_{i=1}^n\E\operatorname{gain}_{\mathcal S}(I_i)$ over the $n$ dates.

For $i>m$, consider the event $D_{i-m}^{(m-1)}\ge z^*$, whose probability is $q_{\rm reset}:=\Prb(D_1^{(m-1)}\ge z^*)$. Under FIFO, every unit present after ordering on date $i-m$ has sold or expired by the end of date $i-2$.\footnote{These at most $z^*$ units are the oldest on hand and sell first, and demand on dates $i-m,\ldots,i-2$ totals at least $z^*$.} All remaining units are too young to expire on date $i-1$, as they arrived on date $i-m+1$ or later, so they expire no earlier than the end of date $i$. The stock after ordering on date $i-1$ was at least $s^*$, the lowest target on the menu, so $I_i\ge(s^*-D_{i-1})^+$, as no unit expires on date $i-1$. The event is independent of $D_{i-1}$. Write $D'$ for an independent daily demand draw. As $\operatorname{gain}_{\mathcal S}$ is nondecreasing and nonnegative, each of these dates contributes at least $q_{\rm reset}\E\operatorname{gain}_{\mathcal S}((s^*-D')^+)$. Averaging as $n$ grows gives a per-period bound that uses demand alone, without computing the distribution of on-hand inventory $I_i$ under the rule, which would require tracking inventory ages.

\emph{Step 4. Calculate the saving for each menu.} Suppose $\beta>0$, so $\bar w>0$. For $y\le z^*$, independence gives $w\Prb(T_I\le y)\le\bar w F(y-I)$, because $T_I\le y$ requires $D_m\le y-I$ and $D_1^{(m-1)}\le y\le z^*$. At $I=(s^*-D')^+$, $s^*-I\le D'$, so the density bound gives $F(s^*+u-I)\le F(D')+Mu$. Using also $F(s^*+u)\le F(s^*)+Mu$, we bound the marginal saving at $s^*+u$ below by $\beta-\bar w F(D')-\mathcal Hu$.\footnote{The marginal saving at $r=s^*+u$ is $p-(p+h)F(r)-w\Prb(T_I\le r)\ge p-(p+h)[F(s^*)+Mu]-\bar w[F(D')+Mu]$.} Integrating over $0\le u\le v$ yields
\[
 \mathcal L_I(s^*)-\mathcal L_I(s^*+v)\ge v\bigl(\beta-\bar w F(D')\bigr)-\mathcal Hv^2/2,\qquad 0\le v\le\mu.
\]
Since $F(D')$ is uniform on $[0,1]$, as $F$ is continuous, the event $F(D')\le\beta/\bar w$ has probability $\beta/\bar w$, which is at most one by Step~1. Conditional on this event, $\xi=1-\bar w F(D')/\beta$ is uniform on $[0,1]$, and the right side equals $\beta^2[\xi^2-(\xi-v/\mu)^2]/(2\mathcal H)$, because $\beta-\bar w F(D')=\beta\xi$ and $\beta/\mu=\mathcal H$. For the continuous menu, take $v=\xi\mu$, which gives $\beta^2\xi^2/(2\mathcal H)$. For the finite menu, take the available $v/\mu$ closest to $\xi$. At $I=(s^*-D')^+$, the rule's gain is at least that of the candidate from its menu. Outside the event, the gain is at least zero because the fixed target is available.

The normalized grid points are $2j/(2K-1)$ for $0\le j<K$. The cell nearest zero has width $1/(2K-1)$, and the other $K-1$ cells have twice that width and are centered on their grid points. Integrating the squared distance to the nearest point gives $1/[3(2K-1)^2]$, since the cell nearest zero contributes $\int_0^{1/(2K-1)}y^2\,dy$ and each other cell contributes twice as much. The continuous menu has zero distance and $\int_0^1\xi^2\,d\xi=1/3$. Hence, at $I=(s^*-D')^+$, the expected gain is at least $(\beta/\bar w)\beta^2/(2\mathcal H)$ times $1/3$ for the continuous menu and times $1/3-1/[3(2K-1)^2]$ for the menu with $K$ preset targets. Multiplying by $q_{\rm reset}$, as in Step~3, gives $G$ for the continuous menu and $(1-(2K-1)^{-2})G$ for the menu with $K$ preset targets, as claimed in~\eqref{eq:count-savings}.

\emph{Step 5. Identify when two targets strictly improve on one.} If $\bar w=0$, either $w=0$ or demand over $m-1$ dates exceeds $z^*$ almost surely. The fixed target $z^*$ then attains $B$, as then either expiry is free or no unit expires under $z^*$. If $\beta=0$, then $F(s^*)=p/(p+h)$, so $s^*\ge z^*$ by the definition of $z^*$ as the smallest such stock. Hence, $s^*=z^*$, which is positive as $F(0)=0$ for continuous demand, and $g'(s^*)=(p+h)F(s^*)-p=0$. Optimality from the left gives $wW'_-(s^*)\le0$, since $s^*$ minimizes $C$, so $C'_-(s^*)=g'(s^*)+wW'_-(s^*)\le0$. Convexity and $W(0)=0$ then yield $wW(s^*)=0$, as for $w>0$ the convex nondecreasing function $W$ then has zero slope on $[0,s^*]$, so both menus attain $B$.

Now take $w>0$. If~\eqref{eq:count-test} fails, every lifetime window has demand at least $z^*$, as each of its $m$ demands is at least $z^*/m$ almost surely, so the fixed target $z^*$ incurs no expiry and $C_1=C^*=B$. If the test holds, independence gives positive probability that all $m$ daily draws fall below $z^*/m$, in which case lifetime demand is below $z^*$. Keeping the positive surpluses among consecutive disjoint lifetime windows gives $W(z^*)\ge\E(z^*-D^{(m)})^+/m>0$, as the windows starting on dates $1,m+1,2m+1,\ldots$ are disjoint. As $W(z^*)>0$, the preceding paragraph rules out $\beta=0$, so $\beta>0$ and hence $\bar w\ge\beta>0$. Also $q_{\rm reset}\ge\Prb(D_1\ge z^*)>0$, as $D_1^{(m-1)}\ge D_1$ for $m\ge2$, so $G>0$ and~\eqref{eq:count-savings} with $K=2$ gives a strict saving of at least $(1-1/3^2)G=8G/9>0$ per period with the two-target rule. Hence, two targets strictly improve on the best fixed target exactly when~\eqref{eq:count-test} holds. \Halmos\endproof

\section{Base-Stock Menus with Inventory Age Information}\label{app:age-proofs}

\subsection{The Fourteen-Day Example}\label{app:fourteen-day}

The example in Section~\ref{sec:menus} has $m=14$, $(h,p,w)=(10^{-6},6.8322,1)$, and demand $0,1,2,3,14$ with probabilities $(88,1217,56,33,6)/1400$. The age-dependent rule requests 14 whenever, for some $j\in\{4,\ldots,13\}$, at least $j$ units on hand have at most $j$ selling days left, including today. It requests 13 otherwise. We compare its average cost with that of the best fixed target.

With integer demand, the cost of a fixed stock is affine between consecutive integers.\footnote{Write $s=i+u$ with integer $i$ and $0\le u\le1$, and compute the total expiry $P_n(s)$ as the sum of the increments $R_t$ in the backward recursion~\eqref{eq:increments}, starting from $R_t=0$ for $t>n-m+1$. We show by backward induction over $t$ that each $R_t$ is affine in $u$, with slope zero or one and integer values at $u=0$ and $u=1$, and that any two increments with slope one lie at least $m$ dates apart. The zero increments for $t>n-m+1$ have these properties. At date $t$, consider the expression $s-D_t^{(m)}-\sum_{j=t+1}^{t+m-1}R_j$ inside the positive part. Here $s$ has slope one in $u$, $D_t^{(m)}$ does not depend on $u$, and at most one term of the sum has slope one, because its $m-1$ terms belong to consecutive dates and, by the induction hypothesis, slope-one increments lie at least $m$ dates apart. The expression also takes integer values at $u=0$ and $u=1$, as $s$, $D_t^{(m)}$, and each $R_j$ do. If a term of the sum has slope one, the expression has slope $1-1=0$, so it and its positive part $R_t$ are constant integers. Otherwise, the expression has slope one, so it is nonnegative throughout if its value at $u=0$ is nonnegative and nonpositive throughout otherwise. Then $R_t$ is either the expression or zero. Thus, $R_t$ has slope one only when none of the next $m-1$ increments does, so slope-one increments stay at least $m$ dates apart, which completes the induction. Summing over $t$ shows that $P_n(s)$ is affine in $u$, and so are its mean, the mean expiry $W(s)$, and $g(s)$, whose kinks lie at integers, so the cost $g(s)+wW(s)$ is affine too.} Some integer stock is therefore a best fixed stock, as a function that is affine between consecutive integers attains its minimum over each such interval at an endpoint, and since this cost is convex and no stock above $z^*=14$ helps, stock 14 is best if it costs less than stock 13, as convexity then rules out lower stocks. Here $z^*=14$ because $\Prb(D\le3)=1394/1400<p/(p+h)$ and $\Prb(D\le14)=1$.

To compare costs, note that under a fixed rule, the inventory by age, which is the state in the dynamic programs of \citet{fries1975EC} and \citet{nahmias1975EC}, follows a Markov chain, with finitely many states because demand and targets are integers and stock is at most 14. Let $\mathbf c$ be the vector of expected one-day costs in its states and $\mathbf P$ its transition matrix. For any vector $\mathbf v$, the rule's average cost lies between the smallest and largest entries of $\mathbf c+\mathbf P\mathbf v-\mathbf v$ \citep{odoni1969EC,hastings1971EC}.\footnote{Let $\nu$ give the long-run fraction of days in each state, so $\nu \mathbf P=\nu$ and the entries of $\nu$ sum to one. The average cost is $\nu \mathbf c$, which equals $\nu(\mathbf c+\mathbf P\mathbf v-\mathbf v)$ because $\nu \mathbf P\mathbf v=\nu \mathbf v$. It is therefore an average of the entries of $\mathbf c+\mathbf P\mathbf v-\mathbf v$ with weights $\nu$, so it lies between their smallest and largest values, whichever vector $\mathbf v$ is used.} Choosing $\mathbf v$ so that the entries of $\mathbf c+\mathbf P\mathbf v-\mathbf v$ are nearly equal makes the two bounds close. We compute these entries in exact integer arithmetic and round the resulting bounds outward. For the fixed stocks 12, 13, and 14, the resulting intervals of cost per period are $[0.06476607,0.06476609]$, $[0.04944556,0.04944557]$, and $[0.04944548,0.04944550]$. The intervals do not overlap and show that stock 14 costs the least of the three, so it is the best fixed stock by the preceding paragraph. Dividing the lower bound for stock 14 by the upper bound $0.04352224$ for the two-target rule gives $C_1/C_2>1.136$, as $0.04944548/0.04352224=1.13609\ldots$. This bound compares two implementable policies, and since $C^*\le C_2$, it also bounds $C_1/C^*$ below by $1.136$, as stated in Section~\ref{sec:menus}.

\textbf{A limit of the proof of Theorem~\ref{thm:fixed}.} Steps~3 and~4 of that proof use only~\eqref{eq:joint-charge} and the properties of $A$ and $S$ in its Step~2, which cannot give a factor below $\Rfix$, as some functions that satisfy them attain equality in Step~4.\footnote{With $\theta=-\log(\xfix)/(1-\xfix)$, take $A(u)=e^{\theta u-1}/\theta$, $S(v)=\min\{1,e^{-\theta(v-\xfix)}\}$, and $Q=A(\xfix)$, which need not arise from a demand distribution. For $\xfix\le u\le v$, both sides of~\eqref{eq:joint-charge} equal $Q$, as $A'=\theta A$ and $\theta\int_u^vS(y)\,dy=S(u)-S(v)$ make the right side $A(u)S(u)=A(\xfix)$. For $u<\xfix$, the right side is $A(u)[1+\theta(\min\{v,\xfix\}-u)]\le A(\min\{v,\xfix\})\le Q$, as $1+y\le e^y$. Also, $A(u)\ge u$ as $e^{\theta u-1}\ge\theta u$, and $\int_0^1S(v)\,dv=\xfix+(1-\xfix)/\theta=\xfix+Q$, as $e^{-\theta(1-\xfix)}=\xfix$ and $\psi(\xfix)=1$ give $1-\xfix=e^{\theta\xfix-1}$. This is equality in the limit of the bound on $\E X$ in Step~4 as $L$ grows.} A smaller factor would therefore need more than~\eqref{eq:joint-charge}, such as the expiry that~\eqref{eq:reverse-charge} counts on days when the retailer holds fewer than $s$ units.

\subsection{Placement of the Levels and the Cost of Rounding}\label{app:age-menu}

\proof{Proof of Theorem~\ref{thm:menu}.} We first place the $K$ levels at equal spacing on a scale that compares today's mismatch cost with the expected cost of units that even a full shelf life of demand cannot sell. We then take a nearly optimal reference policy, use its cost as a daily budget, and round its stock each day to a neighboring level. Finally, we average over the position of the levels and fix one position that works on every date, because the reference policy is stationary.

\emph{Step 1. Measure the two costs and place the levels.} Recall that $D^{(m)}$ is lifetime demand. At stock $0\le y\le z^*$, the two costs used to place the levels are
\[
 g_0(y)=g(y)-B,\qquad \ell_m(y)=w\E[(y-D^{(m)})^+],
\]
where $\ell_m(y)$ is the expected cost of the units for which even $m$ periods of demand are insufficient. Additional stock reduces today's expected mismatch $g_0(y)$ and raises $\ell_m(y)$. If $z^*=0$ or $\ell_m(z^*)=0$, the base stock $z^*$ incurs cost $B$ and is optimal, because $\ell_m(z^*)=0$ means that $w=0$ or that lifetime demand is at least $z^*$ almost surely, so the fixed target $z^*$ has no expiry cost. Otherwise, to space the levels, set
\[
 \sigma(y)=\frac{\ell_m(y)}{mg_0(y)+\ell_m(y)},\qquad \kappa(y)=1+(m-1)\sigma(y).
\]
As $y$ increases from zero to $z^*$, $\log\kappa(y)$ increases weakly and continuously from zero to $\log m$.\footnote{The function $\sigma$ is nondecreasing because $\ell_m$ is nondecreasing and $g_0$ is nonincreasing on $[0,z^*]$, and it is continuous because its denominator is positive there, as $g_0(y)>0$ for $y<z^*$ and $\ell_m(z^*)>0$. Its endpoint values are $\sigma(0)=0$ and $\sigma(z^*)=1$ because $\ell_m(0)=0$ and $g_0(z^*)=0$, so $\log\kappa$ runs continuously from $\log1=0$ to $\log m$.} Draw $U_{\rm age}$ uniformly on $(0,\omega_K)$ before the first order. For $j=0,\ldots,K-1$, choose the smallest base stock $s_j^{\rm age}$ satisfying $\log\kappa(s_j^{\rm age})=U_{\rm age}+j\omega_K$, which exists by continuity, as $0<U_{\rm age}+j\omega_K<\log m$. Keep these levels fixed on every date, as Theorem~\ref{thm:menu} requires levels set before operations.

\emph{Step 2. Set a daily budget from a reference policy.} Take a stationary policy with stock capped at $z^*$ and cost arbitrarily close to $C^*$, as in Lemma~\ref{lem:cycles}. Let $Y_0$ denote its available stock and $V$ its mean units expired per period. At least $(Y_0-D^{(m)})^+$ units must expire over the next $m$ dates, by Step~1 of the proof of Proposition~\ref{prop:packing}. Expected expiry over those dates is $mV$, and their demands are independent of today's stock. Thus,
\[
 \E\big[g_0(Y_0)+\ell_m(Y_0)/m\big]\le \E g_0(Y_0)+wV,
\]
where the inequality holds because $\E\ell_m(Y_0)=w\E(Y_0-D^{(m)})^+\le mwV$, and the right-hand side is the reference policy's cost above $B$, as its average cost is $\E g(Y_0)+wV$. We use the left-hand side as a daily budget to pay for rounding the reference policy's stock to one of the $K$ levels.

\emph{Step 3. Round the reference stock to a neighboring level.} Given reference stock level $y$, rounding down to the next level $s$ can increase expected mismatch by at most $g_0(s)-g_0(y)$. It can only reduce the surplus of the lifetime window that starts today. Rounding up can only reduce mismatch, and it raises the expected cost of that window's positive surplus by $\ell_m(s)-\ell_m(y)$, as the window's demand is independent of today's stock. Choose the neighbor with the smaller of these two allowances, or the only neighbor at an end. Request the chosen base stock, ordering its shortfall when carryover is below it. Excess carryover can only reduce mismatch because stock never exceeds $z^*$, as the requests, and hence the carryover, never exceed $z^*$, and $g$ is nonincreasing on $[0,z^*]$. By Proposition~\ref{prop:packing}, the expiry cost over all dates can increase by at most the sum of positive increases on individual windows.\footnote{Let $\tilde Y_i$ and $y_i$ be the reference stock and requested level on date $i$. By Proposition~\ref{prop:packing}, the retailer's expiry through date $n$ is the largest total of $(y_i-D_i^{(m)})^+$ over disjoint windows, and by Step~1 of its proof, the reference policy's expiry is at least the largest total of $(\tilde Y_i-D_i^{(m)})^+$, as dropping windows with negative surplus changes neither maximum. Two maxima over the same collections differ by at most the largest gap between their totals, so the retailer's expiry exceeds the reference expiry by at most $\sum_{i=1}^n[(y_i-D_i^{(m)})^+-(\tilde Y_i-D_i^{(m)})^+]^+$. A term is zero when rounding down, and when rounding up, $w$ times its expectation given the past before date $i$'s demand is $\ell_m(y_i)-\ell_m(\tilde Y_i)$.} Thus, summing the daily allowances bounds the total additional expected cost of rounding, and we now bound each daily allowance by a multiple of the daily budget.

\emph{Step 4. Bound today's allowance.} Fix $y$ and a budget $\zeta[g_0(y)+\ell_m(y)/m]$, where $\zeta\ge0$. Rounding down to the nearest level $s$ below $y$ stays within budget if $\log\kappa(s)$ is at least the left endpoint of
\[
 \left[\log\frac{\kappa(y)+\zeta}{1+\zeta},\
       \log\frac{m(\kappa(y)+\zeta)}{m+\zeta}\right],
\]
and rounding up to the next level $s$ above $y$ does so if $\log\kappa(s)$ is at most its right endpoint.

By the definition of $\sigma$, $g_0(y)=(1-\sigma(y))[g_0(y)+\ell_m(y)/m]$ and $\ell_m(y)=m\sigma(y)[g_0(y)+\ell_m(y)/m]$, and every level $s$ has $0<\sigma(s)<1$, as $0<\log\kappa(s)<\log m$. Below $y$, the monotonicity of $\ell_m$ bounds the allowance by $[\sigma(y)/\sigma(s)-1][g_0(y)+\ell_m(y)/m]$, and above $y$, the monotonicity of $g_0$ bounds it by $m[\sigma(s)-\sigma(y)][g_0(y)+\ell_m(y)/m]/(1-\sigma(s))$.\footnote{These bounds use $g_0(s)=\ell_m(s)(1-\sigma(s))/(m\sigma(s))$ below $y$ and $\ell_m(s)=m\sigma(s)g_0(s)/(1-\sigma(s))$ above $y$.} These bounds are within the budget if $\sigma(s)\ge\sigma(y)/(1+\zeta)$ when rounding down and if ${\sigma(s)\le[m\sigma(y)+\zeta]/(m+\zeta)}$ when rounding up.

Because $\kappa(s)=1+(m-1)\sigma(s)$, these conditions say that $\log\kappa(s)$ is at least the left endpoint of the interval when rounding down and at most its right endpoint when rounding up.\footnote{Multiplying $\sigma(s)\ge \sigma(y)/(1+\zeta)$ by $m-1$ and adding one gives $\kappa(s)\ge[1+\zeta+(m-1)\sigma(y)]/(1+\zeta)$, where the right-hand side equals ${(\kappa(y)+\zeta)/(1+\zeta)}$. Doing the same with ${\sigma(s)\le[m\sigma(y)+\zeta]/(m+\zeta)}$ gives $\kappa(s)\le[m+\zeta+(m-1)(m\sigma(y)+\zeta)]/(m+\zeta)$, whose numerator equals ${m+m\zeta+m(m-1)\sigma(y)=m(\kappa(y)+\zeta)}$. Taking logarithms of the lower and upper bounds for $\kappa(s)$ gives the left and right endpoints of the interval, respectively.} Since the interval contains $\log\kappa(y)$ and $\kappa(\cdot)$ is nondecreasing, if $\log\kappa(s_j^{\rm age})$ lies in the interval for some level $s_j^{\rm age}$, then so does $\log\kappa(s)$ for the next level $s$ on the same side of $y$, which lies between $s_j^{\rm age}$ and $y$. Thus, the smaller allowance stays within budget whenever some $\log\kappa(s_j^{\rm age})$ lies in the interval.

\emph{Step 5. Average over the random position of the levels.} Fix $y$ and $\zeta\ge0$. The interval of Step~4 lies in $[0,\log m]$ because $1\le\kappa(y)\le m$, and its length ${\log[m(1+\zeta)/(m+\zeta)]}$ does not depend on $y$, as the factor $\kappa(y)+\zeta$ cancels. We show that all $K$ levels miss this interval with probability $(1-\log[m(1+\zeta)/(m+\zeta)]/\omega_K)^+$ over $U_{\rm age}$. On this scale, the levels sit at $U_{\rm age}+j\omega_K$ for $j=0,\ldots,K-1$, and since $0<U_{\rm age}<\omega_K$ and $K\omega_K=\log m$, these are all the points $U_{\rm age}+j\omega_K$ in $[0,\log m]$ with integer $j$. These points are $\omega_K$ apart, so an interval of length at least $\omega_K$ always contains one, while a shorter interval contains one with probability equal to its length divided by $\omega_K$, because its translates by multiples of $\omega_K$ meet $(0,\omega_K)$ in a set of exactly that length. By Step~4, today's allowance exceeds $\zeta[g_0(y)+\ell_m(y)/m]$ only if all $K$ levels miss the interval, an event with this probability. As the mean of a nonnegative quantity is the integral of its tail probabilities, the expected allowance over $U_{\rm age}$, divided by $g_0(y)+\ell_m(y)/m$, is at most
\[
 \int_0^\infty\Bigl(1-\frac{1}{\omega_K}\log\frac{m(1+\zeta)}{m+\zeta}\Bigr)^{\!+}\,d\zeta=\frac{1}{\omega_K}\int_0^{\omega_K} f(\omega)\,d\omega=\Gamma_K(m)-1,
\]
where ${f(\omega)=m(e^\omega-1)/(m-e^\omega)}$ is the value of $\zeta$ at which the length equals $\omega$, the first equality holds because the integrand is the fraction of values $\omega\in(0,\omega_K)$ that exceed the length, that is, with $\zeta<f(\omega)$ as the length increases with $\zeta$, so exchanging the order of integration gives the average of $f$ over $(0,\omega_K)$, and the second follows by integrating $f$.\footnote{Solving $\omega=\log[m(1+\zeta)/(m+\zeta)]$ for $\zeta$ gives $f(\omega)$, which also equals ${(m-1)e^\omega/(m-e^\omega)-1}$, as writing both over the denominator $m-e^\omega$ shows. Since the integral of $e^\omega/(m-e^\omega)$ over $(0,\omega_K)$ is $\log\{(m-1)/(m-e^{\omega_K})\}$, the integral of $f$ over $(0,\omega_K)$ is ${(m-1)\log\{(m-1)/(m-e^{\omega_K})\}-\omega_K}$, and dividing it by $\omega_K$ gives $\Gamma_K(m)-1$, as claimed.} The reference stock $Y_0$ does not depend on $U_{\rm age}$, so averaging over $Y_0$ and applying the budget inequality of Step~2 bounds the expected daily allowance, and hence the extra cost per period, by
\[
 (\Gamma_K(m)-1)\,\E\big[g_0(Y_0)+\ell_m(Y_0)/m\big]\le(\Gamma_K(m)-1)\big(\E g_0(Y_0)+wV\big).
\]

\emph{Step 6. Fix one offset for the long-run cost.} The bound of Step~5 averages over the offset $U_{\rm age}$. The reference policy is stationary, so for each fixed offset, the expected daily allowance is the same on every date, and some offset has an expected daily allowance of at most $(\Gamma_K(m)-1)(\E g_0(Y_0)+wV)$. Fix such an offset. Let the reference policy start in a simulated stationary state and face the same demands as the retailer's store from date one on, while the retailer's store starts empty. Over dates $1,\ldots,n$, the retailer's expiry is the greatest total surplus of its requests over disjoint windows, by Proposition~\ref{prop:packing}, and the reference policy's expiry is at least the greatest total surplus of its stocks over such windows, by Step~1 of the proof of that proposition, which also applies to a store that starts with inventory. As in Step~3, the retailer's expected cost over these dates therefore exceeds the reference policy's by at most $n$ times the expected daily allowance, where the allowances of the last $m-1$ dates, on which no window starts within the horizon, are nonnegative and keep the bound valid. Dividing by $n$ and letting $n\to\infty$ show that the long-run cost per period of the $K$-level policy is at most $B$ plus $\Gamma_K(m)$ times the reference policy's cost above $B$. Letting the reference cost decrease to $C^*$ gives $C_K-B\le\Gamma_K(m)(C^*-B)$, which is the guarantee of Theorem~\ref{thm:menu}. \Halmos\endproof

\textbf{Effect of the number of levels on the guarantee.} How much does doubling the number of available levels improve the guarantee? The function $f$ is increasing and convex with $f(0)=0$, so halving $\omega_K$ at least halves its average height on $[0,\omega_K]$.\footnote{We have $f(\omega/2)\le f(\omega)/2$ for each $\omega$, and the average of $f$ over $[0,\omega_K/2]$ is the average of $f(\omega/2)$ over $\omega\in[0,\omega_K]$.} Thus, $\Gamma_{2K}(m)-1\le [\Gamma_K(m)-1]/2$. Moreover, $\Gamma_K(m)-1=\int_0^1 f(u\log(m)/K)\,du$, which is the average of $f$ over $[0,\omega_K]$ after the substitution $\omega=u\omega_K$, is convex in $K$, because $f$ is convex and increasing and $u\log(m)/K$ is convex in $K$, so the successive reductions $\Gamma_K(m)-\Gamma_{K+1}(m)$ decrease weakly. For fixed $m$, convexity makes $f(\omega)/\omega$ increase in $\omega$, with limit $f'(0)=m/(m-1)$ as $\omega\downarrow0$, which follows from $f(\omega)=m(e^\omega-1)/(m-e^\omega)$, so $Kf(u\log(m)/K)$ decreases to $u\log(m)\,m/(m-1)$ as $K$ grows, because $Kf(u\log(m)/K)=u\log(m)f(\omega)/\omega$ at $\omega=u\log(m)/K$, and monotone convergence in the integral above, which applies because the integrand is at most the finite bound $2f((\log m)/2)$ for $K\ge2$, together with $\int_0^1u\,du=1/2$, gives $\lim_{K\to\infty}K[\Gamma_K(m)-1]=m\log(m)/[2(m-1)]$, the limit stated in Section~\ref{sec:menus}. These comparisons concern the upper bound, whereas the savings $C_K-C_{K+1}$ for a particular item depend on how often its inventory state calls for the extra level.

We show that, for a desired factor $1+\epsilon_{\rm rel}$, the retailer needs a number of levels that grows at most logarithmically with shelf life. The convexity of $f$ gives $\Gamma_K(m)-1\le f(\omega_K)/2$ by bounding $f$ with the chord from zero to $\omega_K$.\footnote{We have $f(\omega)\le \omega f(\omega_K)/\omega_K$ for $0\le \omega\le\omega_K$, as $f(0)=0$, and the chord has average $f(\omega_K)/2$ over $[0,\omega_K]$.} Since $f$ is increasing and $f(\omega)=2\epsilon_{\rm rel}$ at $\omega=\log\{m(1+2\epsilon_{\rm rel})/(m+2\epsilon_{\rm rel})\}$, the bound $f(\omega_K)\le2\epsilon_{\rm rel}$ holds when $\omega_K=\log(m)/K$ is at most this value of $\omega$, which gives the sufficient condition
\[
 K\ge\frac{\log m}{\log\{m(1+2\epsilon_{\rm rel})/(m+2\epsilon_{\rm rel})\}}.
\]
For $m\ge2$ and $0<\epsilon_{\rm rel}\le1$, the denominator is at least $\log[(1+2\epsilon_{\rm rel})/(1+\epsilon_{\rm rel})]\ge\epsilon_{\rm rel}/(1+2\epsilon_{\rm rel})\ge\epsilon_{\rm rel}/3$, where the first inequality holds because $m(1+2\epsilon_{\rm rel})/(m+2\epsilon_{\rm rel})$ increases with $m$, the second because $\log(1+t)\ge t/(1+t)$ at $t=\epsilon_{\rm rel}/(1+\epsilon_{\rm rel})$, and the last because $\epsilon_{\rm rel}\le1$. Hence, as $\log m$ over this bound is $3\log(m)/\epsilon_{\rm rel}$, the condition on $K$ holds for $K\ge3\log(m)/\epsilon_{\rm rel}$, so $\lceil3\log(m)/\epsilon_{\rm rel}\rceil$ levels suffice for all demand distributions and costs in the theorem, as stated in Section~\ref{sec:menus}.

\textbf{A smaller factor for a given cost ratio.} For the stationary reference policy of Step~2, the windows selected in Step~1 of the proof of Theorem~\ref{thm:sharp-rate} give $(n+m-1)V\ge n\lambda_m\E(Y_0-D^{(m)})^+$ for every $n$, so $wV\ge\lambda_m\E\ell_m(Y_0)$. The budget inequality of Step~2 therefore holds with $\lambda_m\ell_m(Y_0)$ in place of $\ell_m(Y_0)/m$, and also with $\ell_m(Y_0)h/(p+h)$, as $1/\lambda_m=1+\rho+\cdots+\rho^{m-1}<(p+h)/h$. The proof uses the factor $1/m$ only through this budget, so with $1/\lambda_m$ or $(p+h)/h$ in place of $m$ in $\sigma$, $\kappa$, $\omega_K$, $f$, and the interval of Step~4, it gives $C_K-B\le\Gamma_K(1/\lambda_m)(C^*-B)$ and $C_K-B\le\Gamma_K((p+h)/h)(C^*-B)$, where the second factor does not depend on the shelf life.

\section{Computing the Numerical Benchmarks}\label{app:grid-methods}

The unrestricted optimum for each discretized demand distribution admits divisible orders. We show that the grid calculation recovers it. In grid units and under any capped policy, let $\Sigma_t^{\rm ord}$ count cumulative orders and let $\Sigma_t^{\rm pre}$ and $\Sigma_t^{\rm post}$ count cumulative departures just before and just after expiry on date $t$. With zero initial history, FIFO gives $\Sigma_t^{\rm pre}=\min\{\Sigma_t^{\rm ord},\Sigma_{t-1}^{\rm post}+D_t\}$ and $\Sigma_t^{\rm post}=\max\{\Sigma_t^{\rm pre},\Sigma_{t-m+1}^{\rm ord}\}$. Draw $U_{\rm unit}$ uniformly on $[0,1)$ independently of the policy and demands. Rounding each cumulative quantity $x$ to $\lfloor x+U_{\rm unit}\rfloor$ preserves minima, maxima and addition of integer demand. Ordering the increments of $\lfloor\Sigma_t^{\rm ord}+U_{\rm unit}\rfloor$ therefore rounds both departure counts consistently. Since $\E\lfloor x+U_{\rm unit}\rfloor=x$ for each $x$, the rounding preserves expected sales, holding and expiry costs on every date. Running the original policy on the observed past makes the rounded policy feasible. Hence, integer actions attain the same infimum as divisible orders. For the menu comparisons, the search covers menus of integer targets between $0$ and $z^*$, whether equally spaced or not, with the stopping rule below. However, a menu of $K$ targets that may take any real values, integer or not, could still cost less than the best menu of $K$ integer targets.

\subsection{Cost Computations and Numerical Accuracy}\label{app:retail-computation}

For the fixed-target experiments of Section~\ref{sec:num-fixed}, we enumerate integer targets through the newsvendor cap and compute the adjusted target in~\eqref{eq:weighted-target} using the probability of each total demand over one shelf life when each day's demand follows the fitted distribution. We use the same probabilities for $s_0$. For $L=4m$, we compute expected expiry in~\eqref{eq:fixed-block-objective} by backward recursion from zero terminal cost and evaluate it at the empty state. The cost is affine between consecutive integers by Online Appendix~\ref{app:fourteen-day}, so no fractional target can improve on all integer targets. For each fixed target, we iterate the policy evaluation equation for mean expiry over FIFO inventory states. For unrestricted ordering, we minimize over all feasible integer stock levels up to the cap. We use the midpoint of the smallest and largest Bellman residuals once their difference falls below $2\times10^{-13}$ for mean expiry and $10^{-11}$ for optimal cost. We treat fixed-target costs within $10^{-10}$ as ties. An independent check in integer arithmetic confirms the count of 935 at $(h,p,w)=(1,8,3)$ and $m=3$: condition~\eqref{eq:inventory-screen} establishes 908 of them, the exact condition of Theorem~\ref{thm:exact-target} the other 27, and Bellman residual bounds show that every fixed target costs strictly more than the optimum in the remaining 65.

\enlargethispage{\baselineskip}{\looseness=-1 For the integer-grid menu comparisons in Section~\ref{sec:num-ages}, we compute the average-cost Bellman residuals to a span below $10^{-10}$. We search upward in the number of targets, retaining a smaller menu if its cost exceeds the unrestricted optimum by at most $10^{-8}$ daily cost units, the tolerance for reporting a match. Otherwise, we enumerate menus with one more target until they are exhausted or one reaches that tolerance. Ties among targets go to the smallest, among menus to the lexicographically first, and among stocks in a state to the lowest. An independent calculation using stationary state-action probabilities reproduces fixed, two-target and unrestricted costs for three of the 72 baseline series to within $3\times10^{-11}$. The real-valued spacing rule instead chooses the offset using the stationary probabilities of the reference stock. The 32 candidate offsets are the midpoints of equal subintervals of $(0,\omega_K)$. We use the smaller of the adjacent targets when their allowances tie, and use $z^*$ throughout if $\ell_m(z^*)=0$. The simulation runs the reference shelf continuously. It estimates the long-run cost by adding the simulated paired cost difference to the reference policy's computed stationary cost.\par}

As a check on Proposition~\ref{prop:packing}, we computed the maximum surplus over disjoint windows at each of the 27 held-out dates under the fixed target and all three on-hand inventory rules. For all 324,000 comparisons across series and shelf lives at $w=24$, cumulative expiry from the surplus recursion agreed with the FIFO inventory records within $10^{-8}$ units. For the on-hand inventory rule, we evaluate the score using the distribution of $D_m+\max\{I,D_1^{(m-1)}\}$ from~\eqref{eq:count-rule}, which we compute from the fitted density, uniform within each rounding interval, and we find the two finite menus' inventory cutoffs before replay. For the rule allowing any level, we locate the smallest minimizer of the score by bisection on its derivative, to within $10^{-9}$. Numerical calibration of $s^*$ can make a higher level score better at zero inventory, where the rules then use it. Using the lower level instead changes each finite menu's mean held-out saving by less than $0.0004$ percentage points across all twelve settings. Across the 1,000 series at a five-day life, the positive-saving test holds for 775 fitted densities, although the calibration with 65,536 draws resolves a positive target spacing for only 500. Thus, very rare expiry can affect the test even when calibration cannot resolve its cost.

We round the fitted density of Section~\ref{sec:num-count} to grids of $1/2,1/4,\ldots,1/32$ unit, giving each grid point the probability within half a step of it, and solve the dynamic programs above. Whole units recover the fitted distribution. At the benchmark costs and a three-day life, the mean extra cost of the best fixed target is $0.014\%$ for whole units and $0.020\%$ to $0.022\%$ on the finer grids, $0.022\%$ on the two finest, while the series in which it attains the unrestricted optimum fall from 935 to 320.

\subsection{Grocery Demand and Sensitivity Checks}\label{app:retail-details}

We take a reproducible sample of 72 store-product series from the 50,000 series in Dingdong's FreshRetailNet-50K training release \citep{wang2025freshEC}. Before examining demand or costs, we sort the series by a random-looking number that the \mbox{SHA-256} hash function computes from their store and product identifiers, and we take the first 72. The sample covers 68 stores, 59 products, and 12 cities. Each series has normalized hourly sales and stockout flags for 90 consecutive days from March 28 to June 25, 2024. Stockouts are flagged in $20.7\%$ of the sampled hours between 06:00 and 22:00. The data do not record shelf lives, inventory ages, lost sales, or operating costs. Every series uses the three-day shelf life and costs $(h,p,w)=(1,8,3)$ of the published benchmark in Section~\ref{sec:scaled-retail}, so differences across series reflect only the calibrated demand distributions.

We use the first 63 days to fit each distribution and hold out the last 27 days, which we call the held-out dates, to test the chosen policies in sequence. Recorded sales understate demand in hours when the item is out of stock, so we estimate demand in those hours. For each hour, we estimate sales from in-stock observations in the first 63 days for that store and product, distinguishing weekends and promotion days. Within each group, we shrink its mean toward the corresponding hour's mean with the weight of seven observations. For a flagged hour, we take the larger of recorded sales and this estimate. We then sum over all 24 hours. For a check using observable sales, we hide hours on held-out days with no daytime stockouts, using patterns of missing hours taken from the training period. Across 1,095 such blocks, the method predicts $14.6\%$ more sales in total than were observed. Table~\ref{tab:retail} compares alternative stockout estimates, finer grids, and a higher expiry cost.

\begin{table}[htbp]
\SingleSpaced
\centering
\caption{Cost of one and two targets for 72 grocery series under seven specifications}
\label{tab:retail}
\footnotesize\setlength{\tabcolsep}{5pt}
\begin{tabular}{@{}lrrrrr@{}}
\toprule
 & Proved & One-target & Two-target & \multicolumn{2}{c}{Saving from second target}\\
\cmidrule(l){5-6}
Specification & optimal & gap & gap & Fitted & Held out\\
\midrule
Baseline & 68 & 0.0062\% & 0.0000\% & 0.0062\% & $-0.002\%$\\
Observed sales & 59 & 0.0262\% & 0.0000\% & 0.0261\% & $-0.226\%$\\
Higher missing demand & 63 & 0.0102\% & 0.0000\% & 0.0102\% & $-0.114\%$\\
Similar-day demand & 57 & 0.0143\% & 0.0000\% & 0.0143\% & 0.065\%\\
Half grid spacing & 65 & 0.0097\% & 0.0009\% & 0.0088\% & 0.059\%\\
Quarter grid spacing & 63 & 0.0129\% & 0.0014\% & 0.0115\% & 0.134\%\\
Higher expiry cost ($w=8$) & 60 & 0.0511\% & 0.0003\% & 0.0506\% & $-0.482\%$\\
\bottomrule
\end{tabular}\par\vspace{6pt}
\begin{minipage}{.98\linewidth}
\footnotesize\emph{Notes.} The first column of numbers counts distributions for which~\eqref{eq:inventory-screen} establishes optimality of the newsvendor target. Each gap is the percentage extra cost over the unrestricted optimum under the fitted distribution. Each saving is the percentage reduction from the one-target cost on the same evaluation. Entries are averages of 72 series-level percentages with equal weights. Held-out savings run the same policies over the last 27 days.
\end{minipage}
\end{table}

\textbf{Sensitivity and chronological evaluation.} The observed-sales row uses recorded sales on every date. The higher-demand row multiplies the estimated sales for flagged hours by $1.5$ before applying the recorded-sales floor. The similar-day row fills all flagged hours of a date from one training day, preferring days that were in stock at those hours and have the same calendar and promotion status. Ten completions of each training day keep variation that replacing missing demand by its expected value would remove. Exact optimality can depend on the probability mass at the newsvendor quantile, which no grid removes. With one quarter of the baseline grid spacing, condition~\eqref{eq:inventory-screen} still establishes optimality for 63 of 72 series. Mean savings on that grid are $0.0115\%$ and the two-target gap above unrestricted ordering is $0.0014\%$. Raising the expiry cost from three to eight raises mean savings to $0.0506\%$. Four series then save at least $0.5\%$. All gains at the higher expiry cost occur in the most variable third of the baseline series. Treating all recorded sales as demand changes that pattern, with gains also appearing among the least variable third.

For the final column in Table~\ref{tab:retail}, we keep the chosen policies unchanged and run each from empty over the demands of the same 27 held-out days in their observed sequence. We charge daily costs through the last date without a terminal liquidation. On the baseline replay, two targets cost less for two series, more for one, and the same for 69. Mean savings are $-0.002\%$, with a descriptive store-resampling interval of $[-0.116\%,0.100\%]$ (95\%, 5,000 resamples). Thus, this study finds no discernible average saving on the held-out dates. The chronological costs depend on the recovery of censored demand as well as the assumed shelf life and costs, which Section~\ref{sec:scaled-retail} varies.

For the 1,000-series cohort, Table~\ref{tab:scaled-retail} reports the two-target grid results at all twelve cost and shelf-life settings. Both policies start empty and face the same 27 subsequent dates. The intervals resample stores jointly across settings. They show how much the results vary across stores over these 27 days. However, all series share the same test dates, so the intervals do not show how the results would vary over other 27-day periods. They also treat our estimates of the demand lost during stockouts as exact, because that demand is not observed in the data.

\begin{table}[htbp]
\SingleSpaced
\centering
\caption{Mean held-out savings from a second stock target on 1,000 additional series}
\label{tab:scaled-retail}
\footnotesize\setlength{\tabcolsep}{5pt}
\begin{tabular}{@{}lccc@{}}
\toprule
Expiry cost & Two-day shelf life & Three-day shelf life & Five-day shelf life\\
\midrule
1 & $-0.669\%\ [-1.186\%,\,-0.152\%]$ & $-0.027\%\ [-0.127\%,\,0.074\%]$ & $0.000\%\ [0.000\%,\,0.000\%]$\\
3 & $-1.080\%\ [-1.648\%,\,-0.511\%]$ & $-0.066\%\ [-0.196\%,\,0.063\%]$ & $0.005\%\ [-0.024\%,\,0.035\%]$\\
8 & $-0.862\%\ [-1.426\%,\,-0.298\%]$ & $-0.528\%\ [-0.833\%,\,-0.223\%]$ & $-0.051\%\ [-0.126\%,\,0.024\%]$\\
24 & $-0.960\%\ [-1.656\%,\,-0.263\%]$ & $-0.708\%\ [-1.209\%,\,-0.207\%]$ & $-0.056\%\ [-0.136\%,\,0.024\%]$\\
\bottomrule
\end{tabular}\par\vspace{6pt}
\begin{minipage}{.98\linewidth}
\footnotesize\emph{Notes.} Brackets give simultaneous 95\% intervals across the twelve means, using 5,000 paired store-cluster bootstrap draws and the maximum absolute standardized deviation. At $m=5$, $w=1$, the two policies had identical held-out costs for every series, so that cell's interval has zero width and the cell is left out of the maximum.
\end{minipage}
\end{table}


\begin{thebibliography}{}

\bibitem[{Bu et~al.(2023)}]{bu2023}
Bu, J., X. Gong, X. Chao. 2023. Asymptotic optimality of base-stock policies for perishable inventory systems. \emph{Management Sci.} 69(2) 846--864.

\bibitem[{Bu et~al.(2024)}]{bu2024}
Bu, J., X. Gong, X. Chao. 2024. Asymptotic scaling of optimal cost and asymptotic optimality of base-stock policy in several multidimensional inventory systems. \emph{Oper. Res.} 72(5) 1765--1774.

\bibitem[{Bu et~al.(2026)}]{bu2026lead}
Bu, J., X. Gong, H. Yin. 2026. Managing perishable inventory systems with positive lead times: Inventory position vs.\ projected inventory level. \emph{Management Sci.}, ePub ahead of print August 26, https://doi.org/10.1287/mnsc.2023.03801.

\bibitem[{Chao et~al.(2015)}]{chao2015}
Chao, X., X. Gong, C. Shi, H. Zhang. 2015. Approximation algorithms for perishable inventory systems. \emph{Oper. Res.} 63(3) 585--601.

\bibitem[{Chao et~al.(2018)}]{chao2018}
Chao, X., X. Gong, C. Shi, C. Yang, H. Zhang, S. X. Zhou. 2018. Approximation algorithms for capacitated perishable inventory systems with positive lead times. \emph{Management Sci.} 64(11) 5038--5061.

\bibitem[{Chazan and Gal(1977)}]{chazan1977}
Chazan, D., S. Gal. 1977. A Markovian model for a perishable product inventory. \emph{Management Sci.} 23(5) 512--521.

\bibitem[{Chen and Sapra(2013)}]{chensapra2013}
Chen, L.-M., A. Sapra. 2013. Joint inventory and pricing decisions for perishable products with two-period lifetime. \emph{Naval Res. Logist.} 60(5) 343--366.

\bibitem[{Chen et~al.(2026)}]{chen2026agentic}
Chen, X., Y. Chen, B. Mo, J. Ying, Y. Zhou. 2026. Agentic discovery of simple symbolic inventory policies. Working paper, arXiv:2611.29440.

\bibitem[{Cooper(2001)}]{cooper2001}
Cooper, W. L. 2001. Pathwise properties and performance bounds for a perishable inventory system. \emph{Oper. Res.} 49(3) 455--466.

\bibitem[{Fries(1975)}]{fries1975}
Fries, B. E. 1975. Optimal ordering policy for a perishable commodity with fixed lifetime. \emph{Oper. Res.} 23(1) 46--61.

\bibitem[{Goldberg et~al.(2016)}]{goldberg2016}
Goldberg, D., D. Katz-Rogozhnikov, Y. Lu, M. Sharma, M. Squillante. 2016. Asymptotic optimality of constant-order policies for lost sales inventory models with large lead times. \emph{Math. Oper. Res.} 41(3) 898--913.

\bibitem[{Hu(2026)}]{hu2026}
Hu, M. 2026. A 1.932 guarantee for $(r,Q)$ policies in continuous-review lost-sales inventory systems. Working paper, arXiv:2610.34576.

\bibitem[{Huh et~al.(2009)}]{huh2009}
Huh, W. T., G. Janakiraman, J. A. Muckstadt, P. Rusmevichientong. 2009. Asymptotic optimality of order-up-to policies in lost sales inventory systems. \emph{Management Sci.} 55(3) 404--420.

\bibitem[{Levi et~al.(2008)}]{levi2008}
Levi, R., G. Janakiraman, M. Nagarajan. 2008. A 2-approximation algorithm for stochastic inventory control models with lost sales. \emph{Math. Oper. Res.} 33(2) 351--374.

\bibitem[{Nahmias(1975)}]{nahmias1975}
Nahmias, S. 1975. Optimal ordering policies for perishable inventory--II. \emph{Oper. Res.} 23(4) 735--749.

\bibitem[{Nahmias(1976)}]{nahmias1976}
Nahmias, S. 1976. Myopic approximations for the perishable inventory problem. \emph{Management Sci.} 22(9) 1002--1008.

\bibitem[{Nahmias and Pierskalla(1973)}]{nahmiaspierskalla1973}
Nahmias, S., W. P. Pierskalla. 1973. Optimal ordering policies for a product that perishes in two periods subject to stochastic demand. \emph{Naval Res. Logist. Quart.} 20(2) 207--229.

\bibitem[{Wang et~al.(2025)}]{wang2025fresh}
Wang, Y., J. Gu, L. Long, X. Li, L. Shen, Z. Fu, X. Zhou, X. Jiang. 2025. FreshRetailNet-50K: A stockout-annotated censored demand dataset for latent demand recovery and forecasting in fresh retail. Working paper, arXiv:2505.16319.

\bibitem[{Xin(2021)}]{xin2021}
Xin, L. 2021. Technical note: Understanding the performance of capped base-stock policies in lost-sales inventory models. \emph{Oper. Res.} 69(1) 61--70.

\bibitem[{Xin(2022)}]{xin2022}
Xin, L. 2022. 1.79-approximation algorithms for continuous review single-sourcing lost-sales and dual-sourcing inventory models. \emph{Oper. Res.} 70(1) 111--128.

\bibitem[{Xin and Goldberg(2016)}]{xin2016}
Xin, L., D. A. Goldberg. 2016. Optimality gap of constant-order policies decays exponentially in the lead time for lost sales models. \emph{Oper. Res.} 64(6) 1556--1565.

\bibitem[{Zhang et~al.(2023)}]{zhang2023}
Zhang, C., T. Ayer, C. C. White III. 2023. Truncated balancing policy for perishable inventory management: Combating high shortage penalties. \emph{Manufacturing Service Oper. Management} 25(6) 2352--2370.

\bibitem[{Zhang et~al.(2018)}]{zhang2018}
Zhang, H., X. Chao, C. Shi. 2018. Technical note: Perishable inventory systems: Convexity results for base-stock policies and learning algorithms under censored demand. \emph{Oper. Res.} 66(5) 1276--1286.

\end{thebibliography}

\begin{thebibliography}{}

\bibitem[{Bu et~al.(2023)}]{bu2023EC}
Bu, J., X. Gong, X. Chao. 2023. Asymptotic optimality of base-stock policies for perishable inventory systems. \emph{Management Sci.} 69(2) 846--864.

\bibitem[{Cooper and Tweedie(2002)}]{cooper2002EC}
Cooper, W. L., R. L. Tweedie. 2002. Perfect simulation of an inventory model for perishable products. \emph{Stochastic Models} 18(2) 229--243.

\bibitem[{Fries(1975)}]{fries1975EC}
Fries, B. E. 1975. Optimal ordering policy for a perishable commodity with fixed lifetime. \emph{Oper. Res.} 23(1) 46--61.

\bibitem[{Hastings(1971)}]{hastings1971EC}
Hastings, N. A. J. 1971. Technical note: Bounds on the gain of a Markov decision process. \emph{Oper. Res.} 19(1) 240--244.

\bibitem[{Nahmias(1975)}]{nahmias1975EC}
Nahmias, S. 1975. Optimal ordering policies for perishable inventory--II. \emph{Oper. Res.} 23(4) 735--749.

\bibitem[{Odoni(1969)}]{odoni1969EC}
Odoni, A. R. 1969. On finding the maximal gain for Markov decision processes. \emph{Oper. Res.} 17(5) 857--860.

\bibitem[{Wang et~al.(2025)}]{wang2025freshEC}
Wang, Y., J. Gu, L. Long, X. Li, L. Shen, Z. Fu, X. Zhou, X. Jiang. 2025. FreshRetailNet-50K: A stockout-annotated censored demand dataset for latent demand recovery and forecasting in fresh retail. Working paper, arXiv:2505.16319.

\end{thebibliography}
\end{document}